\documentclass[11pt,reqno,a4paper]{amsart}
\usepackage[margin=26mm]{geometry}
\usepackage{amsmath,amssymb,amsthm}
\usepackage{xcolor}
\usepackage[hidelinks]{hyperref}
\newif\ifblueedits
\blueeditstrue
\newcommand{\editblue}{\ifblueedits\color{black}\fi}
\newcommand{\bedit}[1]{{\editblue #1}}

\allowdisplaybreaks
\numberwithin{equation}{section}

\newtheorem{theorem}{Theorem}[section]
\newtheorem{corollary}[theorem]{Corollary}
\newtheorem{lemma}[theorem]{Lemma}
\newtheorem{proposition}[theorem]{Proposition}
\theoremstyle{remark}
\newtheorem{remark}[theorem]{Remark}
\newtheorem{example}[theorem]{Example}

\newcommand{\D}{\mathbb{D}}
\newcommand{\T}{\mathbb{T}}
\newcommand{\R}{\mathbb{R}}
\newcommand{\C}{\mathbb{C}}
\newcommand{\Z}{\mathbb{Z}}
\newcommand{\E}{\mathbb{E}}
\newcommand{\one}{\mathbf{1}}
\newcommand{\dist}{\operatorname{dist}}
\newcommand{\osc}{\operatorname{osc}}

\newcommand{\RePart}{\operatorname{Re}}

\title[Two-Weight Inequality for the Bergman Projection]{The Two-Weight Inequality for the Bergman Projection}

\author{Wujun Cao, Songxiao Li  and Mengmeng Zhou }
	
 \address{Wujun Cao: Department of Mathematics, Shantou University, 515063, Shantou, Guangdong, P.R. China.}
\email{24wjcao@stu.edu.cn}

\address{Songxiao Li\\   Department of Mathematics, Shantou University, Shantou 515063, Guangdong, P.R. China.  }
\email{jyulsx@163.com}

 \thanks{Corresponding author: Songxiao Li.}

\address{Mengmeng Zhou\\   Department of Mathematics, Shantou University, Shantou 515063, Guangdong, P.R. China.  }
\email{25mmzhou@stu.edu.cn}


\begin{document}

\begin{abstract}
Let $\sigma$ and $\omega$ be finite positive Borel measures on the unit disc $\mathbb{D}$.   We prove that the Bergman integral operator $P_\sigma : L^2(\sigma) \to L^2(\omega)$ is bounded if and only if
\[
\|P_\sigma \mathbf{1}_S\|_{L^2(\omega)}^2 \lesssim \sigma(S), \qquad
\|P_\omega \mathbf{1}_S\|_{L^2(\sigma)}^2 \lesssim \omega(S)
\]
hold for all narrow Carleson boxes $S \subset \mathbb{D}$ with a uniform constant. Equivalently, $P_\sigma : L^2(\sigma) \to L^2(\omega)$ is bounded if and only if the two local testing inequalities hold on ordinary Carleson boxes together with the Berezin product condition, or with two punctured Berezin $B_2$-conditions. 
\end{abstract}

\maketitle

\section{Introduction}\label{sec:intro}

Let $\D = \{z \in \C : |z| < 1\}$ be the unit disc and $\T = \partial\D = \{z \in \C : |z| = 1\}$ be the unit circle. Let $dA(z) = \pi^{-1}\,dx\,dy$ be the normalized area measure on $\D$. The Bergman space $A^2(\D)$ is the space of all analytic functions in $L^2(\D, dA)$. The orthogonal projection from $L^2(\D, dA)$ onto $A^2(\D)$ is the Bergman projection
\[
P_B g(z) = \int_{\D} K(z, w) g(w)\,dA(w), \qquad z \in \D,
\]
where
$K(z, w) = \frac{1}{(1 - z\overline{w})^2},  z, w \in \D,$ is the reproducing kernel of $A^2(\D)$.

In this paper, we consider the two-weight $L^2$ problem for the Bergman projection. Let $\sigma$ and $\omega$ be finite positive Borel measures on $\D$. For $f \in L^2(\sigma)$, we define
\begin{equation}\label{eq:Psigma}
P_\sigma f(z) = \int_{\D} K(z, w) f(w)\,d\sigma(w), \qquad z \in \D.
\end{equation}
Since $|1 - z\overline{w}| \ge 1 - |z| > 0$ for all $z, w \in \D$, Cauchy--Schwarz gives
\begin{equation}\label{eq:absolute}
|P_\sigma f(z)|
\le \frac{1}{(1 - |z|)^2} \int_{\D} |f(w)|\,d\sigma(w)
\le \frac{\sqrt{\sigma(\D)}}{(1 - |z|)^2}\,\|f\|_{L^2(\sigma)}.
\end{equation}
Thus the integral in \eqref{eq:Psigma} converges absolutely for every $z \in \D$, and $P_\sigma f$ is analytic on $\D$. We do not need any assumption that $\sigma$ and $\omega$ have no common point masses. Our goal is to characterize the inequality
\[
\int_{\D} |P_\sigma f(z)|^2\,d\omega(z) \le N^2 \int_{\D} |f(w)|^2\,d\sigma(w), \qquad f \in L^2(\sigma),
\]
where $N \in [0, \infty]$ is the best constant.

Estimates for the weighted Bergman projection are commonly formulated using Carleson boxes. Given a half-open arc $I \subset \T$ of normalized arc length $|I| = \frac{1}{2\pi}\int_I |d\zeta| \in (0, 1]$, the Carleson box $I$ is 
\[
Q(I) = \left\{ z \in \D : 1 - |z| \le |I|\bedit{,\;}\frac{z}{|z|} \in I \right\},
\]
which has side length $\ell(Q(I)) = |I|$. We adopt the convention that the origin has direction $1$. For $I = \T$, we have $|I| = 1$ and set $0 \in Q(\T)$, so $Q(\T) = \D$. The use of half-open arcs ensures that the dyadic partitions of $\T$ and $\D$ remain disjoint even if $\sigma$ or $\omega$ has atoms on boundary rays.

In the one-weight case, B\'ekoll\'e and Bonami \cite{BB78,Bek82} showed that for a positive locally integrable weight $u$ on $\D$ and $1 < p < \infty$, $P_B : L^p(u\,dA) \to L^p(u\,dA)$ is bounded if and only if $u$ satisfies the $B_p$-condition. When $p = 2$, this condition is
\[
[u]_{B_2} = \sup_{Q} \left(\frac{1}{A(Q)} \int_Q u\,dA\right)
\left(\frac{1}{A(Q)} \int_Q u^{-1}\,dA\right) < \infty,
\]
where the supremum is over all Carleson boxes $Q \subset \D$. Later, Pott and Reguera \cite{PR13} used dyadic Carleson box models to get the sharp bound $$\|P_B\|_{L^p(u\,dA) \to L^p(u\,dA)} \lesssim [u]_{B_p}^{\max\{1, 1/(p-1)\}}.$$
   Rahm, Tchoundja, and Wick \cite{RTW17} extended this to the unit ball in $\C^n$.

When the two weights are different, the problem is much harder and the B\'ekoll\'e--Bonami condition is not sufficient. In complex analysis, a main motivation for the two-weight Bergman projection is Sarason's problem on Toeplitz products \cite{Sar94}. For $f, g \in A^2(\D)$, the boundedness of the Toeplitz product $T_f T_g^*$ on $A^2(\D)$ is closely linked to the boundedness of $P_\sigma : L^2(\sigma) \to L^2(\omega)$ for $d\sigma = |g|^2\,dA$ and $d\omega = |f|^2\,dA$. Sarason asked whether $\sup_{a \in \D} B(|f|^2)(a) B(|g|^2)(a) < \infty$ is necessary and sufficient. In \cite{APR17}, Aleman, Pott, and Reguera disproved Sarason's conjecture on $A^2(\D)$. They also stated the general two-weight problem for the Bergman projection and proved a testing characterization for analytic-symbol weights.

Several partial results are known under extra assumptions on the weights or for the positive operator $P_\sigma^+$ with kernel $|K(z, w)|$. Fang and Wang \cite{FW15} characterized the two-weight boundedness for doubling measures on $\D$. For radial weights, Pel\'aez and R\"atty\"a \cite{PR16} studied two-weight estimates for induced Bergman projections, and Pel\'aez, R\"atty\"a, and Wick \cite{PRW19} proved $L^p$, weak-type $(1, 1)$, and positive-operator bounds for Bergman projections induced by radial weights whose kernels have an integral representation. Brocchi \cite{Bro25} obtained sufficient bump conditions for the two-weight Bergman projection. On spaces of homogeneous type, Duong, Li, Sawyer, Vempati, Wick, and Yang \cite{DLSVWY21} proved a sufficient two-weight testing condition for Calder\'on--Zygmund operators, with a remark applying it to the Bergman projection, under the assumptions of no common point masses and an extra pivotal side condition.

In harmonic analysis, a related problem is the two-weight $L^2$ inequality for the Hilbert transform
\[
H_\sigma f(x) = \int_{\R} \frac{f(y)}{x - y}\,d\sigma(y)
\]
on $\R$. For locally finite positive Borel measures $\sigma$ and $\omega$ on $\R$ with no common point masses, Lacey, Sawyer, Shen, and Uriarte-Tuero \cite{LSSU14} and Lacey \cite{Lacey14} proved that $H_\sigma : L^2(\sigma) \to L^2(\omega)$ is bounded if and only if the two-weight Poisson $A_2$-condition
\[
\sup_{I \subset \R} \left(\int_{\R} \frac{|I|}{|I|^2 + \dist(x, I)^2}\,d\sigma(x)\right)
\left(\int_{\R} \frac{|I|}{|I|^2 + \dist(x, I)^2}\,d\omega(x)\right) < \infty
\]
and the two local interval testing conditions
\[
\int_I |H_\sigma \one_I|^2\,d\omega \lesssim \sigma(I), \qquad
\int_I |H_\omega \one_I|^2\,d\sigma \lesssim \omega(I)
\]
hold for all finite intervals $I \subset \R$ (uniformly over truncations). Later, Hyt\"onen \cite{Hyt18} removed the no-common-point-mass condition and proved the result for arbitrary positive Radon measures on $\R$. He replaced the full Poisson $A_2$-condition with two punctured $A_2$-conditions:
\[
\sup_{I \subset \R} \sigma(I) \int_{\R \setminus I} \frac{d\omega(x)}{(x - c_I)^2} < \infty, \qquad
\sup_{I \subset \R} \omega(I) \int_{\R \setminus I} \frac{d\sigma(x)}{(x - c_I)^2} < \infty,
\]
where $c_I$ is the center of $I$. Hyt\"onen also showed that $H_\sigma : L^2(\sigma) \to L^2(\omega)$ is bounded if and only if the two global testing conditions $\|H_\sigma \one_I\|_{L^2(\omega)}^2 \lesssim \sigma(I)$ and $\|H_\omega \one_I\|_{L^2(\sigma)}^2 \lesssim \omega(I)$ hold for all intervals $I \subset \R$.

\bedit{We seek a two-weight $L^2$ criterion for arbitrary finite positive Borel measures on $\D$, allowing common atoms and imposing neither doubling nor a pivotal condition.}

When we try to use the real-variable methods for the Hilbert transform on the Bergman kernel $K(z, w) = (1 - z\overline{w})^{-2}$, there are two main differences. First, the derivative
\[
\partial_z K(z, w) = \frac{2\overline{w}}{(1 - z\overline{w})^3}
\]
is complex-valued, so it does not have the real monotonicity property used in the energy and stopping-form estimates in \cite{LSSU14,Lacey14}. Second, the singularity of $K(z, w)$ lies on the boundary $\partial\D$ rather than on the interior diagonal of $\D \times \D$, since $K(z, z) = (1 - |z|^2)^{-2}$ is finite for each $z \in \D$. For example, if $\sigma = m\delta_a$ and $\omega = n\delta_a$ are point masses at the same $a \in \D$ with $m, n > 0$, then $P_\sigma$ has rank one and
\[
\|P_\sigma\|_{L^2(\sigma) \to L^2(\omega)} = \frac{\sqrt{mn}}{(1 - |a|^2)^2}.
\]

\bedit{We characterize boundedness in this generality by testing $P_\sigma$ and its adjoint on narrow Carleson boxes. In particular, the criterion applies to the analytic-symbol weights $d\sigma=|g|^2\,dA$ and $d\omega=|f|^2\,dA$ considered in \cite{APR17}.}

Below, $\one_E$ is the characteristic function of a Borel set $E \subset \D$. We write $X \lesssim Y$ if $X \le c Y$ for an absolute constant $c > 0$ independent of $\sigma$, $\omega$, and any scale or function, and $X \asymp Y$ if $X \lesssim Y$ and $Y \lesssim X$. We use the convention that any quotient with denominator $0$ is $0$.

For a half-open arc $I \subset \T$ with $0 < |I| \le 1/16$, we define the narrow Carleson box over $I$ by
\begin{equation}\label{eq:window}
S(I) = \left\{ z \in \D : 1 - |z| \le 16|I|\bedit{,\;}\frac{z}{|z|} \in I \right\},
\qquad
s(S(I)) = 16|I|.
\end{equation}
Then $S(I)$ has angular width $|I|$ and radial height $s(S(I)) = 16|I| \in (0, 1]$. Every ordinary Carleson box $Q = Q(J)$ of side length $\ell(Q) = |J| \in (0, 1]$ is the disjoint union of sixteen narrow Carleson boxes of height $\ell(Q)$, obtained by cutting $J$ into sixteen equal half-open subarcs.

Our first main theorem gives the boundedness and operator norm of $P_\sigma$ using only global testing on narrow Carleson boxes, with no separate Berezin or $B_2$-condition.

\begin{theorem}\label{thm:L2-global}
Let $\sigma$ and $\omega$ be finite positive Borel measures on $\D$. Then $P_\sigma : L^2(\sigma) \to L^2(\omega)$ is bounded if and only if there is a finite constant $C \ge 0$ such that
\begin{equation}\label{eq:L2-tests}
\int_{\D} |P_\sigma \one_S(z)|^2\,d\omega(z) \le C^2 \sigma(S), \qquad
\int_{\D} |P_\omega \one_S(w)|^2\,d\sigma(w) \le C^2 \omega(S)
\end{equation}
for all narrow Carleson boxes $S$ in \eqref{eq:window}.

For $0 < t \le 1$, let $C(t) \in [0, \infty]$ be the smallest constant $C$ such that \eqref{eq:L2-tests} holds for all narrow Carleson boxes $S$ with $s(S) \le t$. Then
\[
\|P_\sigma\|_{L^2(\sigma) \to L^2(\omega)} \asymp C(1).
\]
\end{theorem}

For $0 < t \le 1$, let $D_\sigma(t)$ and $D_\omega(t)$ be the smallest constants in the first and second inequalities of \eqref{eq:L2-tests}, respectively, over all narrow Carleson boxes $S$ with $s(S) \le t$, so $C(t) = \max\{D_\sigma(t), D_\omega(t)\}$.

When $\sigma$ and $\omega$ are given by area weights, Theorem~\ref{thm:L2-global} gives the weighted result for $P_B$. Let $u$ and $v$ be locally integrable weights on $\D$ with $0 < u < \infty$ almost everywhere, $v \ge 0$, and $v \not\equiv 0$. We say $P_B : L^2(u\,dA) \to L^2(v\,dA)$ is bounded if there is $N < \infty$ such that
\[
\int_{\D} |P_B g(z)|^2 v(z)\,dA(z) \le N^2 \int_{\D} |g(w)|^2 u(w)\,dA(w)
\]
for all bounded measurable functions $g$ with compact support in $\D$, so $P_B$ extends uniquely to a bounded operator from $L^2(u\,dA)$ to $L^2(v\,dA)$. Setting
\begin{equation}\label{eq:weights-to-measures}
d\sigma = u^{-1}\,dA, \qquad d\omega = v\,dA,
\end{equation}
we get the next corollary.

\begin{corollary}\label{cor:L2-weights}
Let $u$ and $v$ be locally integrable weights on $\D$ with $0 < u < \infty$ almost everywhere, $v \ge 0$, and $v \not\equiv 0$. Then $P_B : L^2(u\,dA) \to L^2(v\,dA)$ is bounded if and only if $u^{-1}, v \in L^1(\D, dA)$ and there is a finite constant $C \ge 0$ such that
\begin{align*}
\int_{\D} |P_B(u^{-1}\one_S)|^2 v\,dA &\le C^2 \int_S u^{-1}\,dA, \\
\int_{\D} |P_B(v\one_S)|^2 u^{-1}\,dA &\le C^2 \int_S v\,dA
\end{align*}
for all narrow Carleson boxes $S$. In addition, the norm equivalence of Theorem~\ref{thm:L2-global} holds for $P_B$ with the constant given by these two inequalities.
\end{corollary}

Next, we localize the testing conditions to ordinary Carleson boxes $Q$ by adding the Berezin transform. For $a \in \D$, let
\[
k_a(z) = \frac{1 - |a|^2}{(1 - \overline{a}z)^2}, \qquad z \in \D,
\]
be the normalized reproducing kernel of $A^2(\D)$ at $a$. For a finite positive Borel measure $\mu$ on $\D$, its Berezin transform is
\[
B\mu(a) = \int_{\D} |k_a(z)|^2\,d\mu(z) = \int_{\D} \frac{(1 - |a|^2)^2}{|1 - \overline{a}z|^4}\,d\mu(z), \qquad a \in \D.
\]
For $0 < t \le 1$, we define the Berezin product constant
\[
\mathcal{B}(t) = \sup_{1 - |a| \le t} \sqrt{B\sigma(a) B\omega(a)},
\]
and the two local Carleson box testing constants
\[
\mathcal{L}_\sigma(t) = \sup_{\ell(Q) \le t} \frac{\|\one_Q P_\sigma \one_Q\|_{L^2(\omega)}}{\sqrt{\sigma(Q)}},
\qquad
\mathcal{L}_\omega(t) = \sup_{\ell(Q) \le t} \frac{\|\one_Q P_\omega \one_Q\|_{L^2(\sigma)}}{\sqrt{\omega(Q)}},
\]
where the suprema run over all ordinary Carleson boxes $Q = Q(I)$ with $\ell(Q) \le t$.

\begin{theorem}\label{thm:L2-local}
Let $\sigma$ and $\omega$ be finite positive Borel measures on $\D$. Then
\begin{equation}\label{eq:local-equiv}
C(1) \asymp \mathcal{B}(1) + \mathcal{L}_\sigma(1) + \mathcal{L}_\omega(1),
\end{equation}
allowing infinite values. Therefore,
\[
\|P_\sigma\|_{L^2(\sigma) \to L^2(\omega)} \asymp \mathcal{B}(1) + \mathcal{L}_\sigma(1) + \mathcal{L}_\omega(1).
\]
\end{theorem}

We can also remove the diagonal part $Q \times Q$ from the Berezin product. This gives a Bergman-space version of Hyt\"onen's punctured $A_2$-theorem \cite{Hyt18}. For an ordinary Carleson box $Q = Q(I)$ with $0 < |I| \le 1$, let $\zeta_I \in \T$ be the midpoint of $I$, and let
\[
a_Q = (1 - \ell(Q))\zeta_I \in \D
\]
be the top-center point of $Q$ (when $Q = \D$, we have $\ell(\D) = 1$, $a_{\D} = 0$, and $\D \setminus \D = \emptyset$). For $0 < t \le 1$, we define the two punctured Berezin $B_2$-constants
\begin{align*}
[\sigma, \omega]_{B_2}^*(t) &= \sup_{\ell(Q) \le t} \left(\sigma(Q) \int_{\D \setminus Q} \frac{d\omega(z)}{|1 - \overline{a_Q}z|^4}\right)^{1/2}, \\
[\omega, \sigma]_{B_2}^*(t) &= \sup_{\ell(Q) \le t} \left(\omega(Q) \int_{\D \setminus Q} \frac{d\sigma(z)}{|1 - \overline{a_Q}z|^4}\right)^{1/2},
\end{align*}
\begin{theorem}\label{thm:L2-punctured}
Let $\sigma$ and $\omega$ be finite positive Borel measures on $\D$. Then
\begin{equation}\label{eq:punctured-equiv}
C(1) \asymp \mathcal{L}_\sigma(1) + \mathcal{L}_\omega(1) + [\sigma, \omega]_{B_2}^*(1) + [\omega, \sigma]_{B_2}^*(1),
\end{equation}
allowing infinite values. Therefore,
\[
\|P_\sigma\|_{L^2(\sigma) \to L^2(\omega)} \asymp \mathcal{L}_\sigma(1) + \mathcal{L}_\omega(1) + [\sigma, \omega]_{B_2}^*(1) + [\omega, \sigma]_{B_2}^*(1).
\]
\end{theorem}

\begin{remark}
In Theorem~\ref{thm:L2-global}, we use global testing on narrow Carleson boxes $S$, and no Berezin or $B_2$-condition is needed. In Theorems~\ref{thm:L2-local} and~\ref{thm:L2-punctured}, the testing is local on ordinary Carleson boxes $Q$, while $\mathcal{B}(1)$ (or $[\sigma, \omega]_{B_2}^*(1)$ and $[\omega, \sigma]_{B_2}^*(1)$) plays the role of the Poisson $A_2$-condition in \cite{Hyt18,Lacey14,LSSU14}.
\end{remark}

\section{Preliminaries and Basic Estimates}\label{sec:prelim}

We keep the notation of Section~\ref{sec:intro}. Since $\sigma$ and $\omega$ are finite positive Borel measures on $\D$, the operator $P_\sigma$ and all testing constants are zero if either measure is identically zero. Throughout the proofs, we may assume that $\sigma(\D) > 0$ and $\omega(\D) > 0$.

For any finite positive Borel measure $\mu$ on $\D$, we write the inner product on $L^2(\mu)$ as
\[
\langle f, g \rangle_{L^2(\mu)} := \int_{\D} f(z)\overline{g(z)}\,d\mu(z),
\]
which is linear in the first argument and conjugate-linear in the second.

For $z \in \D \setminus \{0\}$, we write $z/|z| = e^{2\pi i x(z)}$ with $x(z) \in [0, 1)$, and at the origin we set $x(0) := 0$ and $z/|z| := 1$. We identify $\T$ with $\R / \Z$ by $x \mapsto e^{2\pi i x}$, and we let $\dist_{\T}(\zeta, \eta) \in [0, 1/2]$ be the normalized length of the shorter arc between $\zeta, \eta \in \T$.

For $z, w \in \D$, define
\[
d(z, w) := \max\{ 1 - |z|,\, 1 - |w|,\, \dist_{\T}(z/|z|, w/|w|) \},
\quad
\rho(z, w) := |1 - z\overline{w}|.
\]
Note that $d(z, z) = 1 - |z|$. For any Carleson box $Q = Q(I)$ and any $\lambda \ge 1$, let $\lambda Q$ be the Carleson box with the same angular center as $Q$ and side length $\ell(\lambda Q) = \min\{1, \lambda\ell(Q)\}$. In polar coordinates $dA(r e^{2\pi i x}) = 2r\,dr\,dx$, the normalized area of $Q$ is
\[
A(Q)
= \ell(Q) \int_{1 - \ell(Q)}^{1} 2r\,dr
= \ell(Q)\bigl(1 - (1 - \ell(Q))^2\bigr)
= \ell(Q)^2(2 - \ell(Q)).
\]

\begin{lemma}\label{lem:disc-geom}
For all $y, z, w \in \D$, we have
\begin{equation}\label{eq:d-rho}
d(z, w) \le \rho(z, w) \le (2 + 2\pi)\,d(z, w),
\end{equation}
and
\begin{equation}\label{eq:scale-change}
|d(z, w) - d(y, w)| \le \max\{ |\,|z| - |y|\,|,\, \dist_{\T}(z/|z|, y/|y|) \}.
\end{equation}
\end{lemma}

\begin{proof}
Set $\delta := \dist_{\T}(z/|z|, w/|w|) \in [0, 1/2]$. The shorter angle between $z/|z|$ and $w/|w|$ on $\T$ is $2\pi\delta \in [0, \pi]$, so
\[
\left|\frac{z}{|z|} - \frac{w}{|w|}\right|
= \left|1 - e^{2\pi i \delta}\right|
= \left|e^{\pi i \delta}(e^{-\pi i \delta} - e^{\pi i \delta})\right|
= 2\sin(\pi\delta).
\]
Since $\sin t \le t$ for $t \ge 0$, we have
\[
\left|\frac{z}{|z|} - \frac{w}{|w|}\right| = 2\sin(\pi\delta) \le 2\pi\delta.
\]
Also, since $|z| < 1$ and $1 - |w| > 0$,
\[
1 - |z||w| = (1 - |z|) + |z|(1 - |w|) \le (1 - |z|) + (1 - |w|).
\]
Note that $z\overline{w} = |z||w|\,\frac{z}{|z|}\overline{\frac{w}{|w|}}$ holds for all $z, w \in \D$, including $z = 0$ or $w = 0$. Since $|w/|w|| = 1$, we also have
\[
\left|1 - \frac{z}{|z|}\,\overline{\frac{w}{|w|}}\right|
= \left|\frac{w}{|w|}\,\overline{\frac{w}{|w|}} - \frac{z}{|z|}\,\overline{\frac{w}{|w|}}\right|
= \left|\frac{z}{|z|} - \frac{w}{|w|}\right|.
\]
Using the triangle inequality and $|z||w| < 1$, we obtain
\begin{align*}
\rho(z, w)
&= \left| (1 - |z||w|) + |z||w|\left(1 - \frac{z}{|z|}\,\overline{\frac{w}{|w|}}\right) \right| \\
&\le (1 - |z||w|) + |z||w|\left|1 - \frac{z}{|z|}\,\overline{\frac{w}{|w|}}\right| \\
&\le (1 - |z|) + (1 - |w|) + \left|\frac{z}{|z|} - \frac{w}{|w|}\right| \\
&\le (1 - |z|) + (1 - |w|) + 2\pi\delta \\
&\le d(z, w) + d(z, w) + 2\pi\,d(z, w)
= (2 + 2\pi)\,d(z, w).
\end{align*}
This proves the upper bound in \eqref{eq:d-rho}.

For the lower bound in \eqref{eq:d-rho}, the triangle inequality gives
\[
\rho(z, w) = |1 - z\overline{w}| \ge 1 - |z\overline{w}| = 1 - |z||w|.
\]
Since $|z| < 1$ and $|w| < 1$, we have $\rho(z, w) \ge \max\{1 - |z|,\, 1 - |w|\}$.
It remains to show that $\rho(z, w) \ge \delta$. We split into two cases.
If $|z||w| < 1/4$, then
\[
\rho(z, w) \ge 1 - |z||w| > 1 - \frac{1}{4} = \frac{3}{4} > \frac{1}{2} \ge \delta.
\]
If $|z||w| \ge 1/4$, then $\operatorname{Re}(z\overline{w}) = |z||w|\cos(2\pi\delta)$. Using $\cos(2\pi\delta) = 1 - 2\sin^2(\pi\delta)$, we expand
\begin{align*}
\rho(z, w)^2
&= (1 - z\overline{w})(1 - \overline{z}w) \\
&= 1 - 2\operatorname{Re}(z\overline{w}) + |z|^2|w|^2 \\
&= 1 - 2|z||w|\cos(2\pi\delta) + |z|^2|w|^2 \\
&= 1 - 2|z||w|\bigl(1 - 2\sin^2(\pi\delta)\bigr) + |z|^2|w|^2 \\
&= (1 - |z||w|)^2 + 4|z||w|\sin^2(\pi\delta).
\end{align*}
Since $\pi\delta \in [0, \pi/2]$, we have $\sin(\pi\delta) \ge \frac{2}{\pi}(\pi\delta) = 2\delta$. Dropping $(1 - |z||w|)^2 \ge 0$ and using $|z||w| \ge 1/4$, we get
\[
\rho(z, w)^2
\ge 4|z||w|\sin^2(\pi\delta)
\ge 4 \cdot \frac{1}{4} \cdot (2\delta)^2
= 4\delta^2,
\]
so $\rho(z, w) \ge 2\delta \ge \delta$. Combining the bounds for $1 - |z|$, $1 - |w|$, and $\delta$ gives $d(z, w) \le \rho(z, w)$, which completes the proof of \eqref{eq:d-rho}.

To prove \eqref{eq:scale-change}, let $a_1, a_2, a_3$ and $b_1, b_2, b_3$ be real numbers, and set
\[
M := \max\{|a_1 - b_1|,\, |a_2 - b_2|,\, |a_3 - b_3|\}.
\]
For each $j \in \{1, 2, 3\}$, we have
\[
a_j \le b_j + |a_j - b_j| \le \max\{b_1, b_2, b_3\} + M,
\]
so taking the maximum over $j \in \{1, 2, 3\}$ gives
\[
\max\{a_1, a_2, a_3\} - \max\{b_1, b_2, b_3\} \le M.
\]
Interchanging $a_j$ and $b_j$ gives $\max\{b_1, b_2, b_3\} - \max\{a_1, a_2, a_3\} \le M$, so
\[
|\max\{a_1, a_2, a_3\} - \max\{b_1, b_2, b_3\}|
\le \max\{|a_1 - b_1|,\, |a_2 - b_2|,\, |a_3 - b_3|\}.
\]
We apply this inequality to the three entries of $d(z, w)$ and $d(y, w)$. For the first entry,
\[
|(1 - |z|) - (1 - |y|)| = |\,|y| - |z|\,| = |\,|z| - |y|\,|.
\]
For the second entry, $|(1 - |w|) - (1 - |w|)| = 0$. For the third entry, the triangle inequality for $\dist_{\T}$ on $\T$ gives
\[
|\dist_{\T}(z/|z|, w/|w|) - \dist_{\T}(y/|y|, w/|w|)|
\le \dist_{\T}(z/|z|, y/|y|).
\]
Since $0 \le |\,|z| - |y|\,|$, we conclude that
\[
|d(z, w) - d(y, w)|
\le \max\{|\,|z| - |y|\,|,\, 0,\, \dist_{\T}(z/|z|, y/|y|)\}
= \max\{|\,|z| - |y|\,|,\, \dist_{\T}(z/|z|, y/|y|)\}.
\]
This proves \eqref{eq:scale-change}.
\end{proof}

\begin{lemma}\label{lem:necessity}
Assume that $\sigma(\D) < \infty$ and $\omega(\D) < \infty$. If $P_\sigma : L^2(\sigma) \to L^2(\omega)$ is bounded, then its Hilbert space adjoint is $P_\sigma^* = P_\omega : L^2(\omega) \to L^2(\sigma)$. Also, for every $0 < t \le 1$,
\begin{equation}\label{eq:necessity}
C(t) \le \|P_\sigma\|_{L^2(\sigma) \to L^2(\omega)}.
\end{equation}
\end{lemma}

\begin{proof}
We first prove that $P_\sigma^* g = P_\omega g$ for bounded measurable functions $g$ with compact support in $\D$. Let $f \in L^2(\sigma)$ and $g \in L^2(\omega)$ be bounded measurable functions with compact supports in $\D$. Then there exist $R_1, R_2 \in (0, 1)$ such that $f(w) = 0$ for $|w| > R_1$ and $g(z) = 0$ for $|z| > R_2$. For all $|w| \le R_1$ and $|z| \le R_2$, we have $|1 - z\overline{w}| \ge 1 - R_1 R_2 > 0$, so
\[
|K(z, w)| \le \frac{1}{(1 - R_1 R_2)^2}.
\]
Since $f$ and $g$ are bounded and $\sigma(\D), \omega(\D) < \infty$, it follows that
\[
\int_{\D} \int_{\D} |K(z, w) f(w) \overline{g(z)}|\,d\sigma(w)\,d\omega(z)
\le \frac{\|f\|_\infty \|g\|_\infty}{(1 - R_1 R_2)^2}\,\sigma(\D)\omega(\D) < \infty.
\]
Hence we can apply Fubini's theorem. Using the symmetry $K(w, z) = \overline{K(z, w)}$, we obtain
\begin{align*}
\langle P_\sigma f, g \rangle_{L^2(\omega)}
&= \int_{\D} \left(\int_{\D} K(z, w) f(w)\,d\sigma(w)\right) \overline{g(z)}\,d\omega(z) \\
&= \int_{\D} f(w) \left(\int_{\D} K(z, w) \overline{g(z)}\,d\omega(z)\right) d\sigma(w) \\
&= \int_{\D} f(w)\,\overline{\int_{\D} K(w, z) g(z)\,d\omega(z)}\,d\sigma(w)
= \langle f, P_\omega g \rangle_{L^2(\sigma)}.
\end{align*}
Moreover, for every $w \in \D$ and every $|z| \le R_2$, we have $|1 - w\overline{z}| \ge 1 - R_2 > 0$, so $|K(w, z)| \le (1 - R_2)^{-2}$. Thus
\[
|P_\omega g(w)|
\le \int_{\{|z| \le R_2\}} |K(w, z)|\,|g(z)|\,d\omega(z)
\le \frac{\|g\|_\infty \omega(\D)}{(1 - R_2)^2}
\]
for all $w \in \D$. Therefore $P_\omega g$ is bounded on $\D$. Since $\sigma(\D) < \infty$, we have $P_\omega g \in L^2(\sigma)$.

On the other hand, by the definition of the adjoint operator,
\[
\langle f, P_\sigma^* g \rangle_{L^2(\sigma)}
= \langle P_\sigma f, g \rangle_{L^2(\omega)}
= \langle f, P_\omega g \rangle_{L^2(\sigma)}
\]
for all bounded measurable functions $f$ with compact support in $\D$. For any $h \in L^2(\sigma)$, the truncated functions $h_n = h\,\one_{\{|w| \le 1 - 1/n,\; |h(w)| \le n\}}$ are bounded, have compact support in $\D$, and satisfy $\|h_n - h\|_{L^2(\sigma)} \to 0$ by the dominated convergence theorem. Hence bounded compactly supported functions are dense in $L^2(\sigma)$, and it follows that $P_\sigma^* g = P_\omega g$ in $L^2(\sigma)$.

Next, let $g \in L^2(\omega)$ be arbitrary. Since $\omega(\D) < \infty$, the Cauchy--Schwarz inequality gives
\[
\|g\|_{L^1(\omega)} \le \sqrt{\omega(\D)}\,\|g\|_{L^2(\omega)} < \infty.
\]
For any fixed $r \in (0, 1)$, all $|w| \le r$, and all $z \in \D$, we have $|1 - w\overline{z}| \ge 1 - r$ and thus $|K(w, z)| \le (1 - r)^{-2}$. In particular, $P_\omega g(w)$ is well defined for every $w \in \D$. Choose a sequence of bounded measurable functions $g_n$ with compact support in $\D$ such that $\|g_n - g\|_{L^2(\omega)} \to 0$ as $n \to \infty$. By the Cauchy--Schwarz inequality again,
\[
\|g_n - g\|_{L^1(\omega)} \le \sqrt{\omega(\D)}\,\|g_n - g\|_{L^2(\omega)} \to 0.
\]
Therefore, for each $r \in (0, 1)$,
\[
\sup_{|w| \le r} |P_\omega g_n(w) - P_\omega g(w)|
\le \frac{1}{(1 - r)^2}\,\|g_n - g\|_{L^1(\omega)} \to 0
\]
as $n \to \infty$. In particular, $P_\omega g_n(w) \to P_\omega g(w)$ for every $w \in \D$.

On the other hand, since $P_\sigma : L^2(\sigma) \to L^2(\omega)$ is bounded, its adjoint $P_\sigma^* : L^2(\omega) \to L^2(\sigma)$ is also bounded with $\|P_\sigma^*\|_{L^2(\omega) \to L^2(\sigma)} = \|P_\sigma\|_{L^2(\sigma) \to L^2(\omega)}$. Using the first part of the proof, we have $P_\omega g_n = P_\sigma^* g_n$ in $L^2(\sigma)$, and hence
\[
P_\omega g_n = P_\sigma^* g_n \xrightarrow{L^2(\sigma)} P_\sigma^* g.
\]
Passing to a subsequence $\{g_{n_k}\}$ such that $P_\omega g_{n_k}(w) \to (P_\sigma^* g)(w)$ for $\sigma$-almost every $w \in \D$, and comparing this with the pointwise limit $P_\omega g_{n_k}(w) \to P_\omega g(w)$, we conclude that $P_\sigma^* g = P_\omega g$ for $\sigma$-almost every $w \in \D$, that is, $P_\sigma^* g = P_\omega g$ in $L^2(\sigma)$. Thus $P_\sigma^* = P_\omega$.

Finally, let $S$ be any narrow Carleson box with $s(S) \le t$. Since $\|\one_S\|_{L^2(\sigma)} = \sqrt{\sigma(S)}$ and $\|\one_S\|_{L^2(\omega)} = \sqrt{\omega(S)}$, the boundedness of $P_\sigma$ and $P_\omega$ gives
\begin{equation*}
\|P_\sigma \one_S\|_{L^2(\omega)}
\le \|P_\sigma\|_{L^2(\sigma) \to L^2(\omega)} \|\one_S\|_{L^2(\sigma)}
= \|P_\sigma\|_{L^2(\sigma) \to L^2(\omega)} \sqrt{\sigma(S)}, 
\end{equation*}
and
\begin{equation*}
\|P_\omega \one_S\|_{L^2(\sigma)}
\le \|P_\omega\|_{L^2(\omega) \to L^2(\sigma)} \|\one_S\|_{L^2(\omega)}
= \|P_\omega\|_{L^2(\omega) \to L^2(\sigma)} \sqrt{\omega(S)}.
\end{equation*}
Since 
$$
\|P_\omega\|_{L^2(\omega) \to L^2(\sigma)} = \|P_\sigma^*\|_{L^2(\omega) \to L^2(\sigma)} = \|P_\sigma\|_{L^2(\sigma) \to L^2(\omega)},
$$ 
taking the supremum over all narrow Carleson boxes $S$ with $s(S) \le t$ yields \eqref{eq:necessity}.
\end{proof}
The next lemma shows that global testing on narrow Carleson boxes gives both a $B_2$-type mass bound and global testing on ordinary Carleson boxes.

\begin{lemma}\label{lem:mass-recovery}
Let $0 < t \le 1$, and let $Q$ be an ordinary Carleson box with $\ell(Q) \le t$. Then
\begin{align}
\frac{\sqrt{\sigma(Q)\omega(Q)}}{\ell(Q)^2} &\lesssim D_\sigma(t), \label{eq:mass-size} \\
\|P_\sigma \one_Q\|_{L^2(\omega)} &\le 4\,D_\sigma(t)\sqrt{\sigma(Q)}. \label{eq:square-test}
\end{align}
The same inequalities hold with $\sigma$ and $\omega$ interchanged and $D_\omega(t)$ in place of $D_\sigma(t)$.
\end{lemma}

\begin{proof}
If $D_\sigma(t) = \infty$ or $\sigma(Q) = 0$, both inequalities hold trivially. Assume therefore that $D_\sigma(t) < \infty$ and $\sigma(Q) > 0$.

First we prove \eqref{eq:square-test}. Divide the base arc of $Q$ into $16$ equal half-open subarcs. Since each subarc has length $\ell(Q)/16$, this writes $Q$ as the disjoint union
\[
Q = \bigcup_{m=1}^{16} S_m
\]
of $16$ narrow Carleson boxes $S_m$ of height $s(S_m) = 16 \cdot (\ell(Q)/16) = \ell(Q) \le t$. Hence $\one_Q = \sum_{m=1}^{16} \one_{S_m}$ and $P_\sigma \one_Q = \sum_{m=1}^{16} P_\sigma \one_{S_m}$. By the Cauchy--Schwarz inequality,
\[
|P_\sigma \one_Q(z)|^2
= \left| \sum_{m=1}^{16} P_\sigma \one_{S_m}(z) \right|^2
\le 16 \sum_{m=1}^{16} |P_\sigma \one_{S_m}(z)|^2
\]
for every $z \in \D$. Integrating over $\D$ with respect to $\omega$ and using the definition of $D_\sigma(t)$ on each narrow box $S_m$, we get
\begin{align*}
\|P_\sigma \one_Q\|_{L^2(\omega)}^2
&\le 16 \sum_{m=1}^{16} \|P_\sigma \one_{S_m}\|_{L^2(\omega)}^2 \\
&\le 16\,D_\sigma(t)^2 \sum_{m=1}^{16} \sigma(S_m)
= 16\,D_\sigma(t)^2 \sigma(Q).
\end{align*}
Taking square roots gives \eqref{eq:square-test}.

We now prove \eqref{eq:mass-size}. Let $R = S(J)$ be any narrow Carleson box of height $r = 16|J|$, and let $\xi \in \T$ be the midpoint of the arc $J$. Define its center point and top half by
\[
w_R := \left(1 - \frac{3r}{4}\right)\xi,
\qquad
W_R := \left\{ w \in R : 1 - |w| > \frac{r}{2} \right\}.
\]
Bisecting $J$ into two equal half-open subarcs $J_-$ and $J_+$ of length $|J|/2$ gives two disjoint child narrow Carleson boxes $R_- = S(J_-)$ and $R_+ = S(J_+)$ of height $r/2$. Since $R_- \cup R_+ = \{w \in R : 1 - |w| \le r/2\}$, we have the pointwise identity
\begin{equation}\label{eq:WR-sub}
\one_{W_R} = \one_R - \one_{R_-} - \one_{R_+}.
\end{equation}
Because points on the arc $\{1 - |w| = r/2\}$ belong to $R_- \cup R_+$, \eqref{eq:WR-sub} holds at every point of $\D$, including on atoms along $\{1 - |w| = r/2\}$.

We next bound $|w - w_R|$ for $w \in R$. Let $\Delta\theta$ be the angle between $w/|w|$ and $\xi$. Since $|J|$ is the normalized arc length of $J$, the angle of $J$ is $2\pi|J|$, so
\[
|\Delta\theta| \le \pi|J| = \frac{\pi r}{16},
\qquad
\left|\sin\left(\frac{\Delta\theta}{2}\right)\right| \le \frac{|\Delta\theta|}{2} \le \frac{\pi r}{32}.
\]
Using $|w - w_R|^2 = |w|^2 + |w_R|^2 - 2|w||w_R|\cos(\Delta\theta)$, $1 - \cos(\Delta\theta) = 2\sin^2(\Delta\theta/2)$, $|w_R| = 1 - 3r/4$, and $|w||w_R| < 1$, we obtain
\begin{align*}
|w - w_R|^2
&= (|w| - |w_R|)^2 + 4|w||w_R|\sin^2\left(\frac{\Delta\theta}{2}\right) \\
&\le \left((1 - |w|) - \frac{3r}{4}\right)^2 + 4 \cdot \left(\frac{\pi r}{32}\right)^2
= \left((1 - |w|) - \frac{3r}{4}\right)^2 + \frac{\pi^2 r^2}{256}.
\end{align*}
If $w \in W_R$, then $r/2 < 1 - |w| \le r$, so $|(1 - |w|) - 3r/4| \le r/4$. If $w \in R$, then $0 < 1 - |w| \le r$, so $|(1 - |w|) - 3r/4| \le 3r/4$. Since
\[
\frac{1}{16} + \frac{\pi^2}{256} < \frac{1}{9}
\bedit{,}\qquad
\frac{9}{16} + \frac{\pi^2}{256} < 1,
\]
it follows that
\[
|w - w_R| < \frac{r}{3} \quad (w \in W_R),
\qquad
|w - w_R| < r \quad (w \in R).
\]

Fix $z \in \D$ and put $\rho_R := |1 - z\overline{w_R}|$. Since $|z| < 1$, the triangle inequality gives $\rho_R \ge 1 - |z||w_R| > 1 - |w_R| = 3r/4$. Therefore,
\[
\left|\frac{1 - z\overline{w}}{1 - z\overline{w_R}} - 1\right|
= \frac{|z(\overline{w_R} - \overline{w})|}{|1 - z\overline{w_R}|}
= \frac{|z|\,|w - w_R|}{\rho_R}
< \begin{cases}
\dfrac{r/3}{3r/4} = \dfrac{4}{9} & \bedit{\text{if }}w \in W_R, \\[10pt]
\dfrac{r}{2r} = \dfrac{1}{2} & \bedit{\text{if }}w\in R,\;\rho_R\ge 2r.
\end{cases}
\]
Whenever a complex number $\zeta$ satisfies $|\zeta - 1| \le 1/2$, we have $|\zeta| \le 1 + |\zeta - 1| \le 3/2$ and $|\arg\zeta| \le \arcsin(1/2) = \pi/6$. Hence $|2\arg\zeta| \le \pi/3$, $\cos(2\arg\zeta) \ge \cos(\pi/3) = 1/2$, and
\[
\RePart(\zeta^{-2})
= \frac{\cos(2\arg\zeta)}{|\zeta|^2}
\ge \left(\frac{2}{3}\right)^2 \cdot \frac{1}{2}
= \frac{2}{9}.
\]
Applying this to $\zeta = (1 - z\overline{w})/(1 - z\overline{w_R})$ and using the fact that $|Z| \ge \RePart(Z)$ for every $Z \in \C$, we get for $E = W_R$, and also for $E = R$ whenever $\rho_R \ge 2r$,
\begin{equation}\label{eq:phase-lower}
\begin{aligned}
|P_\sigma \one_E(z)|
&= \left|\int_E \frac{1}{(1 - z\overline{w})^2}\,d\sigma(w)\right|
= \frac{1}{\rho_R^2}\left|\int_E \left(\frac{1 - z\overline{w_R}}{1 - z\overline{w}}\right)^2 d\sigma(w)\right| \\
&\ge \frac{1}{\rho_R^2} \int_E \RePart\left(\left(\frac{1 - z\overline{w_R}}{1 - z\overline{w}}\right)^2\right) d\sigma(w)
\ge \frac{2}{9}\,\frac{\sigma(E)}{\rho_R^2}.
\end{aligned}
\end{equation}

Now fix $z \in Q$. Starting from the $16$ narrow Carleson boxes $S_1, \dots, S_{16}$ of height $\ell(Q)$ that partition $Q$, we apply the following stopping rule recursively to each visited box $R$ of height $r$:
\begin{itemize}
\item if $\rho_R \ge 2r$, keep the piece $E = R$ and stop subdividing $R$;
\item if $\rho_R < 2r$, keep the piece $E = W_R$ and pass to the two children $R_-$ and $R_+$.
\end{itemize}
Every $w \in Q$ satisfies $1 - |w| > 0$. Along the nested chain of boxes containing $w$, the height $r$ halves at each step, so either some box stops and $w$ is kept in $E = R$, or $r$ drops below $2(1 - |w|)$, in which case $1 - |w| > r/2$, so $w$ is kept in $E = W_R$. Since $W_R = R \setminus (R_- \cup R_+)$ is disjoint from $R_- \cup R_+$, the kept pieces $E$ partition $Q$ into pairwise disjoint sets.

We next show that every visited box $R$ of height $r$ satisfies $\rho_R \le (2 + 2\pi)r$. At the initial generation $r = \ell(Q)$, both $z$ and $w_R$ lie in $Q$, so \eqref{eq:d-rho} gives
\[
\rho_R \le (2 + 2\pi)\,d(z, w_R) \le (2 + 2\pi)r.
\]
At any later generation, the parent box $\widehat{R}$ has height $2r$ and did not stop, so $\rho_{\widehat{R}} < 2(2r) = 4r$. Since $w_R \in R \subset \widehat{R}$, our distance bound on $\widehat{R}$ gives $|w_R - w_{\widehat{R}}| < 2r$. By the triangle inequality,
\[
\rho_R
= |1 - z\overline{w_R}|
\le |1 - z\overline{w_{\widehat{R}}}| + |z|\,|w_R - w_{\widehat{R}}|
< 4r + 2r = 6r < (2 + 2\pi)r.
\]
Now let $E$ be the piece kept at a visited box $R$ of height $r$. When $E = R$, we have $|P_\sigma \one_E(z)| = |P_\sigma \one_R(z)|$. When $E = W_R$, \eqref{eq:WR-sub} and the triangle inequality give
\[
|P_\sigma \one_{W_R}(z)|
= |P_\sigma \one_R(z) - P_\sigma \one_{R_-}(z) - P_\sigma \one_{R_+}(z)|
\le |P_\sigma \one_R(z)| + |P_\sigma \one_{R_-}(z)| + |P_\sigma \one_{R_+}(z)|.
\]
Combining this with \eqref{eq:phase-lower} and $\rho_R \le (2 + 2\pi)r$, we get in both cases
\[
\sigma(E)
\le \frac{9}{2}\,\rho_R^2 |P_\sigma \one_E(z)|
\le \frac{9}{2}(2 + 2\pi)^2 r^2
\big(|P_\sigma \one_R(z)| + |P_\sigma \one_{R_-}(z)| + |P_\sigma \one_{R_+}(z)|\big).
\]

For each integer $k \ge 0$, let $\mathcal{W}_k(Q)$ be the family of all $16 \cdot 2^k$ narrow Carleson boxes of height $r = 2^{-k}\ell(Q)$ obtained by $k$ subdivisions of $S_1, \dots, S_{16}$. Since the kept pieces $E$ partition $Q$, summing $\sigma(E)$ over all kept pieces $E$, dividing by $\ell(Q)^2$ (using $r^2 / \ell(Q)^2 = 4^{-k}$), and adding the nonnegative terms from unvisited boxes gives
\[
\frac{\sigma(Q)}{\ell(Q)^2}\,\one_Q(z)
\lesssim \sum_{k=0}^{\infty} 4^{-k} \sum_{R \in \mathcal{W}_k(Q)}
\big(|P_\sigma \one_R(z)| + |P_\sigma \one_{R_-}(z)| + |P_\sigma \one_{R_+}(z)|\big).
\]
Notice that
\begin{align*}
\sum_{k=0}^{\infty} 4^{-k} \sum_{R \in \mathcal{W}_k(Q)}
\big(|P_\sigma \one_{R_-}(z)| + |P_\sigma \one_{R_+}(z)|\big)
&= \sum_{k=0}^{\infty} 4^{-k} \sum_{R' \in \mathcal{W}_{k+1}(Q)} |P_\sigma \one_{R'}(z)|\\
&= 4 \sum_{m=1}^{\infty} 4^{-m} \sum_{R' \in \mathcal{W}_m(Q)} |P_\sigma \one_{R'}(z)|.
\end{align*}
Adding this to the first sum yields
\begin{equation}\label{eq:pointwise-mass}
\frac{\sigma(Q)}{\ell(Q)^2}\,\one_Q(z)
\lesssim \sum_{k=0}^{\infty} 4^{-k} \sum_{R \in \mathcal{W}_k(Q)} |P_\sigma \one_R(z)|.
\end{equation}

For each $k \ge 0$, the $16 \cdot 2^k$ boxes in $\mathcal{W}_k(Q)$ are pairwise disjoint, have union \bedit{$Q\cap\{z:1-|z|\le 2^{-k}\ell(Q)\}$}, and satisfy $s(R) = 2^{-k}\ell(Q) \le \ell(Q) \le t$. By the Cauchy--Schwarz inequality and the definition of $D_\sigma(t)$,
\begin{align*}
\left\| \sum_{R \in \mathcal{W}_k(Q)} |P_\sigma \one_R| \right\|_{L^2(\omega)}^2
&\le 16 \cdot 2^k \sum_{R \in \mathcal{W}_k(Q)} \|P_\sigma \one_R\|_{L^2(\omega)}^2 \\
&\le 16 \cdot 2^k D_\sigma(t)^2 \sum_{R \in \mathcal{W}_k(Q)} \sigma(R)
\le 16 \cdot 2^k D_\sigma(t)^2 \sigma(Q).
\end{align*}
Taking square roots gives
\[
\left\| \sum_{R \in \mathcal{W}_k(Q)} |P_\sigma \one_R| \right\|_{L^2(\omega)}
\le 4 \cdot 2^{k/2} D_\sigma(t)\sqrt{\sigma(Q)}.
\]
Taking the $L^2(\omega)$ norm on both sides of \eqref{eq:pointwise-mass} and applying Minkowski's inequality, we obtain
\begin{align*}
\frac{\sigma(Q)\sqrt{\omega(Q)}}{\ell(Q)^2}
&\lesssim \sum_{k=0}^{\infty} 4^{-k} \left\| \sum_{R \in \mathcal{W}_k(Q)} |P_\sigma \one_R| \right\|_{L^2(\omega)} \\
&\le \sum_{k=0}^{\infty} 4^{-k} \cdot 4 \cdot 2^{k/2} D_\sigma(t)\sqrt{\sigma(Q)}
= 4 \left(\sum_{k=0}^{\infty} 2^{-3k/2}\right) D_\sigma(t)\sqrt{\sigma(Q)}\\
&= \frac{4}{1 - 2^{-3/2}}\,D_\sigma(t)\sqrt{\sigma(Q)}.
\end{align*}
Since $\sigma(Q) > 0$, dividing both sides by $\sqrt{\sigma(Q)}$ gives \eqref{eq:mass-size}. Interchanging $\sigma$ and $\omega$ gives the dual bounds with $D_\omega(t)$ in place of $D_\sigma(t)$.
\end{proof}

As in the dyadic Carleson box construction on the unit disc (see \cite{PR13,HH21}), we define a family of shifted dyadic systems indexed by $\theta \in [0, 1)$. For a fixed shift $\theta \in [0, 1)$ and each generation $k \ge 0$, we divide $\T$ into the $2^k$ half-open dyadic arcs
\[
I_{k,j}^\theta := \{ e^{2\pi i x} : x \in \theta + [j 2^{-k}, (j + 1)2^{-k}) \bmod 1 \},
\quad 0 \le j < 2^k,
\]
and we divide the radial height interval $(0, 1]$ into the $2^k$ half-open intervals $(m 2^{-k}, (m + 1)2^{-k}]$ with $0 \le m < 2^k$. The dyadic cells of generation $k$ are
\[
I_{k,j,m}^\theta := \left\{ z \in \D : \frac{z}{|z|} \in I_{k,j}^\theta\bedit{,\;}1 - |z| \in (m 2^{-k}, (m + 1)2^{-k}] \right\},
\]
where the cell containing $0$ has $m=2^k-1$ and the unique index $j$ with $1\in I_{k,j}^\theta$, in accordance with $x(0)=0$. These cells partition $\D$ at each generation and each partition refines the preceding one. Write
\[
 \mathcal D_k^\theta:=\{I_{k,j,m}^\theta:0\le j,m<2^k\},\qquad
 \kappa(I):=k,\qquad \ell(I):=2^{-k}\quad (I\in\mathcal D_k^\theta).
\]

Set $\mathcal D^\theta=\bigcup_{k\ge0}\mathcal D_k^\theta$. The dyadic Carleson boxes are the cells with $m=0$. For $0<L,t\le1$, write
\begin{align*}
\mathcal Q^\theta &:= \{I_{k,j,0}^\theta:k\ge0,\ 0\le j<2^k\},\\
\mathcal Q^\theta(L)&:=\{Q\in\mathcal Q^\theta:\ell(Q)=L\},\qquad
\mathcal Q^\theta_{\le t}:=\{Q\in\mathcal Q^\theta:\ell(Q)\le t\}.
\end{align*}
At generation $k = 0$, the only cell is the root $\D = Q(\T)$. Each $I\in\mathcal D_k^\theta$ with $k\ge1$ has a unique parent $\widehat I\in\mathcal D_{k-1}^\theta$. For $k\ge0$, the four children of $I\in\mathcal D_k^\theta$ form the family
\[
 \mathcal C(I):=\{J\in\mathcal D_{k+1}^\theta:J\subset I\},\qquad
 I=\bigcup_{J\in\mathcal C(I)}J.
\]
When $I$ is a dyadic Carleson box ($m = 0$), two of its four children are dyadic Carleson boxes touching $\T$, while the other two form the top half $\{w \in I : \ell(I)/2 < 1 - |w| \le \ell(I)\}$.

For any finite positive Borel measure $\mu$ on $\D$ and any cell $I \in \mathcal{D}^\theta$, define the $\mu$-average of $f \in L^2(\mu)$ by
\begingroup
\[
\langle f\rangle_I^\mu:=
\begin{cases}
\displaystyle\frac{1}{\mu(I)}\int_I f\,d\mu,&\mu(I)>0,\\[4pt]
0,&\mu(I)=0.
\end{cases}
\]
\par\endgroup

For each generation $k \ge 0$, define the conditional expectation $E_k^\mu f$ and the martingale difference $\Delta_k^\mu f$ on each cell $I \in \mathcal D_k^\theta$ by
\[
E_k^\mu f := \langle f \rangle_I^\mu,
\quad
\Delta_k^\mu f := E_{k+1}^\mu f - E_k^\mu f,
\quad
\Delta_I^\mu f := \one_I\,\Delta_k^\mu f.
\]
For each child $J \in \mathcal C(I)$, the function $\Delta_I^\mu f$ equals $\langle f \rangle_J^\mu - \langle f \rangle_I^\mu$. Even if $\mu(J) = 0$, this value is $-\langle f \rangle_I^\mu$, which we keep because the other measure may charge $J$. In all cases, $\int_I \Delta_I^\mu f\,d\mu = 0$ for every cell $I \in \mathcal{D}^\theta$. If $\mu(I) = 0$, this is clear. If $\mu(I) > 0$, then
\begin{align*}
\int_I \Delta_I^\mu f\,d\mu
&= \sum_{J \in \mathcal{C}(I)}
\int_J \bigl(\langle f \rangle_J^\mu
- \langle f \rangle_I^\mu\bigr)\,d\mu \\
&= \sum_{\substack{J \in \mathcal{C}(I) \\ \mu(J)>0}}
\int_J f\,d\mu
- \langle f \rangle_I^\mu
\sum_{J \in \mathcal{C}(I)} \mu(J) \\
&= \int_I f\,d\mu - \int_I f\,d\mu = 0.
\end{align*}

\begin{lemma}\label{lem:mart}
Let $\mu$ be a finite positive Borel measure on $\D$. For every $f \in L^2(\mu)$,
\begin{align}
\left\| \sup_{k \ge 0} |E_k^\mu f| \right\|_{L^2(\mu)} &\le 2\|f\|_{L^2(\mu)}, \label{eq:doob} \\
\sum_{k=0}^{\infty} \|\Delta_k^\mu f\|_{L^2(\mu)}^2 &\le \|f\|_{L^2(\mu)}^2, \label{eq:orthog}
\end{align}
and $E_M^\mu f \to f$ in $L^2(\mu)$ as $M \to \infty$. Also, for any finite or countable family of functions $u_j \in L^2(\mu)$ and indices $k_j \ge 0$,
\begin{align}
\sum_j \|E_{k_j}^\mu u_j\|_{L^2(\mu)}^2 &\le \sum_j \|u_j\|_{L^2(\mu)}^2, \label{eq:contract-list} \\
\sum_j \sum_{k=0}^{\infty} \|\Delta_k^\mu u_j\|_{L^2(\mu)}^2 &\le \sum_j \|u_j\|_{L^2(\mu)}^2. \label{eq:orthog-list}
\end{align}
\end{lemma}

\begin{proof}
For each cell $I \in \mathcal{D}^\theta$ with $\mu(I) > 0$, the Cauchy--Schwarz inequality gives
\[
|\langle f \rangle_I^\mu|^2 \mu(I)
= \frac{1}{\mu(I)} \left|\int_I f \cdot 1\,d\mu\right|^2
\le \frac{1}{\mu(I)} \left(\int_I |f|^2\,d\mu\right)\left(\int_I 1\,d\mu\right)
= \int_I |f|^2\,d\mu.
\]
If $\mu(I) = 0$, both sides are $0$. Summing over all cells $I \in \mathcal{D}^\theta$ of generation $k$, we obtain
\begin{equation*}
\|E_k^\mu f\|_{L^2(\mu)}^2
= \sum_{\bedit{I\in\mathcal D_k^\theta}} |\langle f \rangle_I^\mu|^2 \mu(I)
\le \sum_{\bedit{I\in\mathcal D_k^\theta}} \int_I |f|^2\,d\mu
= \|f\|_{L^2(\mu)}^2.
\end{equation*}

Let $V_k \subset L^2(\mu)$ be the subspace of functions that are constant on each cell of generation $k$. Then $E_k^\mu f \in V_k$. For any $h \in V_k$ taking the constant value $c_I$ on each cell $I$ of generation $k$, we have
\[
\langle f - E_k^\mu f, h \rangle_{L^2(\mu)}
= \sum_{\bedit{I\in\mathcal D_k^\theta}} \overline{c_I} \int_I \bigl(f - \langle f \rangle_I^\mu\bigr)\,d\mu
= 0.
\]
Thus $E_k^\mu$ is the orthogonal projection in $L^2(\mu)$ onto $V_k$, and in particular $(E_k^\mu)^* = E_k^\mu$. Since each cell of generation $k$ is the union of four cells of generation $k + 1$, we have $V_0 \subset V_1 \subset V_2 \subset \cdots$. Hence for $0 \le j \le k$, we have $E_k^\mu E_j^\mu = E_j^\mu$, and taking adjoints gives $E_j^\mu E_k^\mu = E_j^\mu$. Therefore,
\[
E_k^\mu E_j^\mu = E_{\min\{k, j\}}^\mu \quad (j, k \ge 0).
\]
For any $0 \le j < k$, it follows that
\[
\Delta_k^\mu \Delta_j^\mu
= (E_{k+1}^\mu - E_k^\mu)(E_{j+1}^\mu - E_j^\mu)
= E_{j+1}^\mu - E_j^\mu - E_{j+1}^\mu + E_j^\mu
= 0,
\]
and similarly $\Delta_k^\mu E_0^\mu = E_0^\mu - E_0^\mu = 0$. Since each $\Delta_k^\mu$ is self-adjoint, the functions $E_0^\mu f$ and $\Delta_k^\mu f$ ($k \ge 0$) are pairwise orthogonal in $L^2(\mu)$. Since
\[
E_M^\mu f = E_0^\mu f + \sum_{k=0}^{M-1} (E_{k+1}^\mu f - E_k^\mu f) = E_0^\mu f + \sum_{k=0}^{M-1} \Delta_k^\mu f,
\]
orthogonality gives, for every $M \ge 1$,
\[
\|E_0^\mu f\|_{L^2(\mu)}^2 + \sum_{k=0}^{M-1} \|\Delta_k^\mu f\|_{L^2(\mu)}^2
= \|E_M^\mu f\|_{L^2(\mu)}^2
\le \|f\|_{L^2(\mu)}^2.
\]
Dropping $\|E_0^\mu f\|_{L^2(\mu)}^2 \ge 0$ and letting $M \to \infty$ gives \eqref{eq:orthog}. Summing $\|E_{k_j}^\mu u_j\|_{L^2(\mu)}^2 \le \|u_j\|_{L^2(\mu)}^2$ and \eqref{eq:orthog} over $j$ gives \eqref{eq:contract-list} and \eqref{eq:orthog-list}.
\bedit{For $I\in\mathcal D_k^\theta$, multiplication by $\one_I$ commutes with $E_k^\mu$ and $E_{k+1}^\mu$. Thus $\Delta_I^\mu=\one_I\Delta_k^\mu$ is an orthogonal projection. Distinct cell projections are orthogonal by disjointness within each generation and orthogonality across generations.}

To prove Doob's maximal inequality \eqref{eq:doob}, set
\[
X_M := \max_{0 \le k \le M} |E_k^\mu f|.
\]
Note that $X_M \le \sum_{k=0}^M |E_k^\mu f|$, thus
\[
\|X_M\|_{L^2(\mu)}
\le \sum_{k=0}^M \|E_k^\mu f\|_{L^2(\mu)}
\le (M + 1)\|f\|_{L^2(\mu)} < \infty.
\]
Fix $\lambda > 0$. Let $\mathcal{M}_\lambda$ be the collection of maximal (earliest-generation) cells $I \in \mathcal{D}^\theta$ with $\bedit{\kappa(I)} \le M$ such that $|\langle f \rangle_I^\mu| > \lambda$. Since any two cells in $\mathcal{D}^\theta$ are either disjoint or nested, the cells in $\mathcal{M}_\lambda$ are pairwise disjoint. Also, $z \in \{X_M > \lambda\}$ if and only if there is a least $k \in \{0, \dots, M\}$ with $|E_k^\mu f(z)| > \lambda$, which holds if and only if $z$ lies in some cell $I \in \mathcal{M}_\lambda$. Hence
\[
\{X_M > \lambda\} = \bigcup_{I \in \mathcal{M}_\lambda} I.
\]
For every $I \in \mathcal{M}_\lambda$, since $\lambda > 0$ and $\langle f \rangle_I^\mu = 0$ when $\mu(I) = 0$, we have $\mu(I) > 0$ and
\[
\lambda\,\mu(I)
< |\langle f \rangle_I^\mu|\,\mu(I)
= \left|\int_I f\,d\mu\right|
\le \int_I |f|\,d\mu.
\]
Summing over $I \in \mathcal{M}_\lambda$ gives
\[
\lambda\,\mu(\{X_M > \lambda\})
= \sum_{I \in \mathcal{M}_\lambda} \lambda\,\mu(I)
\le \sum_{I \in \mathcal{M}_\lambda} \int_I |f|\,d\mu
= \int_{\{X_M > \lambda\}} |f|\,d\mu.
\]
Using $X_M(z)^2 = \int_0^{X_M(z)} 2\lambda\,d\lambda$, Fubini's theorem, the estimate above and the Cauchy--Schwarz inequality, we obtain
\begin{align*}
\|X_M\|_{L^2(\mu)}^2
&= \int_{\D} \left(\int_0^{X_M(z)} 2\lambda\,d\lambda\right) d\mu(z) \\
&= 2 \int_0^\infty \lambda\,\mu(\{X_M > \lambda\})\,d\lambda \\
&\le 2 \int_0^\infty \left(\int_{\{X_M > \lambda\}} |f(z)|\,d\mu(z)\right) d\lambda \\
&= 2 \int_{\D} |f(z)| \left(\int_0^{X_M(z)} d\lambda\right) d\mu(z) \\
&= 2 \int_{\D} |f|\,X_M\,d\mu
\le 2\|f\|_{L^2(\mu)} \|X_M\|_{L^2(\mu)}.
\end{align*}
Since $\|X_M\|_{L^2(\mu)} < \infty$, dividing by $\|X_M\|_{L^2(\mu)}$ gives $\|X_M\|_{L^2(\mu)} \le 2\|f\|_{L^2(\mu)}$. Since $X_M$ increases pointwise to $\sup_{k \ge 0} |E_k^\mu f|$ as $M \to \infty$, the monotone convergence theorem gives \eqref{eq:doob}.

Finally, we check that every cell $I$ of generation $M$ has Euclidean diameter at most $(1 + 2\pi)2^{-M}$. Take $z, w \in I$. If neither $z$ nor $w$ is $0$, then $||z| - |w|| \le 2^{-M}$ and $\dist_{\T}(z/|z|, w/|w|) \le 2^{-M}$, so
\begin{align*}
|z - w|
&= \left| (|z| - |w|)\frac{z}{|z|} + |w|\left(\frac{z}{|z|} - \frac{w}{|w|}\right) \right| \\
&\le |\,|z| - |w|\,| + |w|\left|\frac{z}{|z|} - \frac{w}{|w|}\right|
\le 2^{-M} + 2\pi \cdot 2^{-M}
= (1 + 2\pi)2^{-M}.
\end{align*}
\bedit{If either point is $0$, then $\max\{|z|,|w|\}<2^{-M}$ by the radial partition. Hence $|z-w|<2^{-M}$.}

Now let $U \subset \D$ be open. For each $z \in U$, pick $r_z > 0$ so that the ball $B(z, r_z) \subset U$, and pick $M$ with $(1 + 2\pi)2^{-M} < r_z$. The generation-$M$ cell $I_z$ containing $z$ satisfies $I_z \subset B(z, r_z) \subset U$. Since $\mathcal{D}^\theta$ is countable, $U = \bigcup_{z \in U} I_z$ is a countable union of dyadic cells. Thus the dyadic cells generate the Borel $\sigma$-algebra on $\D$. It follows that finite linear combinations of indicator functions $\one_I$ ($I \in \mathcal{D}^\theta$) are dense in $L^2(\mu)$. Given $f \in L^2(\mu)$ and $\varepsilon > 0$, choose such a finite linear combination $g = \sum_{n=1}^N c_n \one_{I_n}$ with $\|f - g\|_{L^2(\mu)} < \varepsilon / 2$. For every $M \ge \max_{1 \le n \le N} \bedit{\kappa(I_n)}$, we have $g \in V_M$, and hence $E_M^\mu g = g$. Using $\|E_M^\mu\| \le 1$, we get
\begin{align*}
\|E_M^\mu f - f\|_{L^2(\mu)}
&\le \|E_M^\mu f - E_M^\mu g\|_{L^2(\mu)} + \|g - f\|_{L^2(\mu)} \\
&\le \|f - g\|_{L^2(\mu)} + \|g - f\|_{L^2(\mu)}
< \varepsilon.
\end{align*}
Hence $E_M^\mu f \to f$ in $L^2(\mu)$ as $M \to \infty$.
\end{proof}

For any scale $s > 0$ and any measurable function $u$ on $\D$, define the single-scale averaging operator
\[
U_s u(z) := s^{-2} \int_{\{w \in \D : d(z, w) \le s\}} |u(w)|\,d\sigma(w), \quad z \in \D.
\]

\begin{lemma}\label{lem:av}
Let $0 < t \le 1$.
\begin{enumerate}
\item[(1)] For every ordinary Carleson box $Q$ with $\ell(Q) \le t$ and every $u \in L^2(\sigma)$,
\begin{equation}\label{eq:avg-grid}
\left\| \frac{\one_Q}{\ell(Q)^2} \int_Q |u|\,d\sigma \right\|_{L^2(\omega)}
\lesssim D_\sigma(t)\,\|\one_Q u\|_{L^2(\sigma)}.
\end{equation}
\item[(2)] For every scale $s > 0$ satisfying $\min\{1, 32s\} \le t$ and every $u \in L^2(\sigma)$,
\begin{equation}\label{eq:Us-bound}
\|U_s u\|_{L^2(\omega)} \lesssim D_\sigma(t)\,\|u\|_{L^2(\sigma)}.
\end{equation}
\end{enumerate}
\end{lemma}

\begin{proof}
\textit{(1).} Since $\int_Q |u|\,d\sigma$ does not depend on $z$, we have
\[
\left\| \frac{\one_Q}{\ell(Q)^2} \int_Q |u|\,d\sigma \right\|_{L^2(\omega)}^2
= \int_{\D} \frac{\one_Q(z)}{\ell(Q)^4} \left(\int_Q |u|\,d\sigma\right)^2 d\omega(z)
= \frac{\omega(Q)}{\ell(Q)^4} \left(\int_Q |u|\,d\sigma\right)^2.
\]
By the Cauchy--Schwarz inequality in $L^2(\sigma)$,
\[
\left(\int_Q |u| \cdot 1\,d\sigma\right)^2
\le \left(\int_Q |u|^2\,d\sigma\right)\left(\int_Q 1\,d\sigma\right)
= \sigma(Q)\,\|\one_Q u\|_{L^2(\sigma)}^2.
\]
Since $\ell(Q) \le t$, \eqref{eq:mass-size} of Lemma~\ref{lem:mass-recovery} gives
\[
\left\| \frac{\one_Q}{\ell(Q)^2} \int_Q |u|\,d\sigma \right\|_{L^2(\omega)}^2
\le \frac{\sigma(Q)\omega(Q)}{\ell(Q)^4} \|\one_Q u\|_{L^2(\sigma)}^2
\lesssim D_\sigma(t)^2 \|\one_Q u\|_{L^2(\sigma)}^2.
\]
Taking square roots proves \eqref{eq:avg-grid}.

\textit{(2).} Using the two shifted dyadic grids $\mathcal{D}^0$ and $\mathcal{D}^{1/3}$. If $6s < 1$, let $L = 2^{-k} \le 1$ be the smallest dyadic number satisfying $L > 6s$, which means $k \ge 0$ is the largest integer with $2^{-k} > 6s$. If $k = 0$, then $2^{-1} \le 6s < 1$, so $L = 1 \le 12s$; if $k \ge 1$, then $L/2 = 2^{-(k+1)} \le 6s$, so again $L \le 12s$. Thus $6s < L \le 12s$. If $6s \ge 1$, set $L := 1$, which satisfies $L = 1 \le 6s \le 12s$. In both cases, since $L \le 1$ and $L \le 12s < 32s$, we have $L \le \min\{1, 32s\} \le t$ and $s^{-2} \le 32^2 L^{-2}$.

We claim that for every $z \in \D$ with $1 - |z| \le s$, there is a dyadic Carleson box $Q \in \mathcal{D}^0 \cup \mathcal{D}^{1/3}$ of side length $L$ that contains both $z$ and $\{w \in \D : d(z, w) \le s\}$. When $L = 1$, we take $Q = \D$. Suppose now that $L = 2^{-k} < 1$, so $k \ge 1$ and $6s < L < 1$. The arc endpoints of generation $k$ in $\mathcal{D}^0$ and $\mathcal{D}^{1/3}$ are
\[
j 2^{-k} \pmod 1 \quad \bedit{(\theta=0),}\qquad
\left(m + \frac{2^k}{3}\right)2^{-k} \pmod 1 \quad \bedit{(\theta=1/3)},
\]
where $j, m \in \Z$. For any $j, m, N \in \Z$, the difference between an endpoint of $\mathcal{D}^0$ and an endpoint of $\mathcal{D}^{1/3}$ is
\[
\left(j - m - \frac{2^k}{3}\right)2^{-k} - N
= \left(j - m - N 2^k - \frac{2^k}{3}\right)2^{-k}.
\]
Since $2^k$ is not divisible by $3$, the fractional part of $2^k/3$ is either $1/3$ or $2/3$. Hence any integer $p \in \Z$ satisfies $|p - 2^k/3| \ge 1/3$, so every endpoint of $\mathcal{D}^0$ has distance at least $L/3$ from every endpoint of $\mathcal{D}^{1/3}$ on $\T$. Thus,
\[
\dist_{\T}\!\left(e^{2\pi i j 2^{-k}},\, e^{2\pi i (m + 2^k/3)2^{-k}}\right) \ge \frac{2^{-k}}{3} = \frac{L}{3}.
\]
On the other hand, consider the closed arc of radius $s$ centered at $z/|z|$, defined by
\[
A := \{\zeta \in \T : \dist_{\T}(\zeta, z/|z|) \le s\}.
\]
For any two points $\zeta_1, \zeta_2 \in A$, the triangle inequality on $\T$ gives
\[
\dist_{\T}(\zeta_1, \zeta_2)
\le \dist_{\T}(\zeta_1, z/|z|) + \dist_{\T}(z/|z|, \zeta_2)
\le 2s < \frac{L}{3},
\]
since $L > 6s$. Therefore $A$ cannot contain endpoints from both $\mathcal{D}^0$ and $\mathcal{D}^{1/3}$. It follows that for some $\theta \in \{0, 1/3\}$, the connected closed arc $A$ contains no generation-$k$ endpoints of $\mathcal{D}^\theta$, and hence $A$ lies inside a single generation-$k$ arc $I_{k,j}^\theta$ of $\mathcal{D}^\theta$.

Every $w \in \D$ with $d(z, w) \le s$ satisfies
\[
1 - |w| \le d(z, w) \le s < L
\bedit{,}\qquad
\dist_{\T}(z/|z|, w/|w|) \le d(z, w) \le s,
\]
so $1 - |w| \in (0, L]$ and $w/|w| \in A \subset I_{k,j}^\theta$. Since $1 - |z| \le s < L$ and $z/|z| \in A \subset I_{k,j}^\theta$ as well, the dyadic Carleson box $Q := Q(I_{k,j}^\theta) \in \mathcal{D}^\theta$ of side length $L$ contains both $z$ and $\{w \in \D : d(z, w) \le s\}$. This proves the claim.

Now, if $1 - |z| > s$, then $d(z, w) \ge 1 - |z| > s$ for all $w \in \D$, so $\{w \in \D : d(z, w) \le s\} = \emptyset$ and $U_s u(z) = 0$. If $1 - |z| \le s$, let $Q_z \in \mathcal{D}^0 \cup \mathcal{D}^{1/3}$ be a dyadic Carleson box of side length $L$ given by the claim. Using $s^{-2} \le 32^2 L^{-2}$ and $|u| \ge 0$, we obtain
\begin{align*}
U_s u(z)
&\le s^{-2} \int_{Q_z} |u(w)|\,d\sigma(w) \\
&\le 32^2 \frac{\one_{Q_z}(z)}{\ell(Q_z)^2} \int_{Q_z} |u|\,d\sigma \\
&\le 32^2 \sum_{\theta \in \{0, 1/3\}}
\sum_{\bedit{Q\in\mathcal Q^\theta(L)}}
\frac{\one_Q(z)}{\ell(Q)^2} \int_Q |u|\,d\sigma.
\end{align*}
This bound also holds when $1 - |z| > s$, since the left-hand side is $0$ and the right-hand side is nonnegative.

Fix $\theta \in \{0, 1/3\}$. The dyadic Carleson boxes $Q \in \mathcal{D}^\theta$ of side length $L$ are pairwise disjoint, so their indicators $\one_Q$ have pairwise disjoint supports and $\bedit{\sum_{Q\in\mathcal Q^\theta(L)}} \one_Q \le 1$. Applying \eqref{eq:avg-grid} to each box $Q$, which satisfies $\ell(Q) = L \le t$, we get
\begin{align*}
\left\| \sum_{\bedit{Q\in\mathcal Q^\theta(L)}}
\frac{\one_Q}{L^2} \int_Q |u|\,d\sigma \right\|_{L^2(\omega)}^2
&= \bedit{\sum_{Q\in\mathcal Q^\theta(L)}} \left\| \frac{\one_Q}{L^2} \int_Q |u|\,d\sigma \right\|_{L^2(\omega)}^2 \\
&\lesssim D_\sigma(t)^2 \bedit{\sum_{Q\in\mathcal Q^\theta(L)}} \|\one_Q u\|_{L^2(\sigma)}^2 \\
&= D_\sigma(t)^2 \int_{\D} \left(\bedit{\sum_{Q\in\mathcal Q^\theta(L)}} \one_Q\right) |u|^2\,d\sigma \\
&\le D_\sigma(t)^2 \|u\|_{L^2(\sigma)}^2.
\end{align*}
Taking square roots for $\theta = 0$ and $\theta = 1/3$ and applying the triangle inequality in $L^2(\omega)$ gives \eqref{eq:Us-bound}.
\end{proof}

Fix $0 < t \le 1$, a parameter $0 < \gamma < 1$, and a shifted dyadic grid $\mathcal{D}^\theta$. For each dyadic Carleson box $Q \in \mathcal{D}^\theta$, define its horizontal layer
\[
W_Q := \{ w \in Q : \gamma\ell(Q) \le 1 - |w| \le \ell(Q) \}.
\]
A point $w \in \D$ belongs to $W_Q$ only when $1 - |w| \le \ell(Q) \le (1 - |w|)/\gamma$. Taking $\log_2$, the integer $-\log_2 \ell(Q)$ must lie in an interval of length $\log_2(1/\gamma)$, which contains at most $1 + \lfloor \log_2(1/\gamma) \rfloor$ integers. Since at most one dyadic Carleson box in $\mathcal{D}^\theta$ of a given side length contains $w$, every point $w \in \D$ belongs to at most $M_\gamma := 2 + \lfloor \log_2(1/\gamma) \rfloor$ layers $W_Q$. In particular, for any Borel set $F \subset \D$,
\begin{equation}\label{eq:layer-overlap}
\sum_Q \sigma(W_Q \cap F)
= \int_F \left(\sum_Q \one_{W_Q}(w)\right) d\sigma(w)
\le M_\gamma \sigma(F).
\end{equation}

\begin{lemma}\label{lem:packing}
For any Borel set $F \subset \D$, define
\[
a_{Q,F} := \frac{\sigma(W_Q \cap F)}{\ell(Q)^2},
\qquad
R_F := \sum_{\bedit{Q\in\mathcal Q^\theta_{\le t}}} a_{Q,F}\,\one_Q.
\]
Then
\begin{equation}\label{eq:layer-single}
\|R_F\|_{L^2(\omega)}^2 \lesssim_\gamma D_\sigma(t)^2 \sigma(F).
\end{equation}
\end{lemma}

\begin{proof}
Fix a Borel set $F \subset \D$, abbreviate $a_Q := a_{Q,F}$, and put $A := D_\sigma(t)$. If $A = \infty$ or $\sigma(F) = 0$, then \eqref{eq:layer-single} holds trivially. When $\sigma(F) = 0$, we have $a_Q = 0$ for all $Q$, so $R_F \equiv 0$. Assume therefore that $A < \infty$ and $\sigma(F) > 0$. Assume also at first that the sum defining $R_F$ is restricted to finitely many generations, which ensures that all sums below are finite. Since every term $a_Q \one_Q$ is nonnegative, the general case follows by the monotone convergence theorem. \bedit{In the following sums, $Q$ and $R$ range over the retained boxes in $\mathcal Q^\theta_{\le t}$.}

For every dyadic Carleson box $Q$ with $\ell(Q) \le t$, if $\sigma(Q) > 0$, then squaring estimate \eqref{eq:mass-size} of Lemma~\ref{lem:mass-recovery} gives $\omega(Q)/\ell(Q)^4 \lesssim A^2/\sigma(Q)$. Since $W_Q \cap F \subset Q$, we have $\sigma(W_Q \cap F) \le \sigma(Q)$, and therefore
\begin{equation}\label{eq:layer-diagonal-bound}
a_Q^2 \omega(Q)
= \frac{\sigma(W_Q \cap F)^2\,\omega(Q)}{\ell(Q)^4}
\lesssim A^2\,\frac{\sigma(W_Q \cap F)^2}{\sigma(Q)}
\le A^2 \sigma(W_Q \cap F).
\end{equation}
If $\sigma(Q) = 0$, then $\sigma(W_Q \cap F) = 0$, so both sides of \eqref{eq:layer-diagonal-bound} vanish. Setting $D_F := \sum_Q a_Q^2 \omega(Q)$ and using \eqref{eq:layer-overlap}, we get
\begin{equation}\label{eq:DF-bound}
D_F
= \sum_Q a_Q^2 \omega(Q)
\lesssim A^2 \sum_Q \sigma(W_Q \cap F)
\le M_\gamma A^2 \sigma(F).
\end{equation}

Next, we expand the square of $R_F$:
\[
\|R_F\|_{L^2(\omega)}^2
= \int_{\D} \left(\sum_Q a_Q \one_Q\right)^2 d\omega
= \sum_{Q, R} a_Q a_R\,\omega(Q \cap R).
\]
In the dyadic grid $\mathcal{D}^\theta$, any two dyadic Carleson boxes $Q$ and $R$ are either disjoint, equal, or strictly nested. Grouping the diagonal terms $Q = R$ into $D_F$ and using symmetry between $R \subsetneq Q$ and $Q \subsetneq R$, where $\omega(Q \cap R) = \omega(R)$ when $R \subset Q$, we obtain
\begin{equation}\label{eq:layer-square-expand}
\|R_F\|_{L^2(\omega)}^2
= D_F + 2 \sum_{k=1}^{\infty} \sum_Q \sum_{\substack{R \subset Q \\ \ell(R) = 2^{-k}\ell(Q)}} a_Q a_R\,\omega(R).
\end{equation}

\begingroup\editblue
Fix $\eta=1/4$. For $k\ge1$, let
\[
\begin{aligned}
 \mathcal P_k&:=\{(Q,R): R\subsetneq Q,\ \ell(R)=2^{-k}\ell(Q)\},\\
 \mathcal P_k^+&:=\{(Q,R)\in\mathcal P_k:2^{-\eta k}a_Q\le a_R\le2^{\eta k}a_Q\},\\
 \mathcal P_k^-&:=\mathcal P_k\setminus\mathcal P_k^+.
\end{aligned}
\]
The pairs in $\mathcal P_k^+$ have comparable coefficients, and those in $\mathcal P_k^-$ have non-comparable coefficients. For fixed $Q$ we write
\[
 \mathcal P_k^+(Q):=\{R:(Q,R)\in\mathcal P_k^+\}.
\]
We estimate the two contributions to \eqref{eq:layer-square-expand} separately.
\par\endgroup

First, suppose \bedit{$(Q,R)\in\mathcal P_k^-$}. Then either $a_R < 2^{-\eta k} a_Q$, which gives $a_Q a_R \le 2^{-\eta k} a_Q^2$, or $a_R > 2^{\eta k} a_Q$, that is, $a_Q < 2^{-\eta k} a_R$, which yields $a_Q a_R \le 2^{-\eta k} a_R^2$. In both cases,
\[
a_Q a_R \le 2^{-\eta k}(a_Q^2 + a_R^2).
\]
For each fixed $Q$, the descendant boxes $R \subset Q$ of side length $2^{-k}\ell(Q)$ are pairwise disjoint subsets of $Q$, so $\sum_R \omega(R) \le \omega(Q)$. For each fixed $R$, there is at most one ancestor box $Q \in \mathcal{D}^\theta$ of side length $2^k \ell(R)$. Summing over all non-comparable pairs at gap $k$ and using \eqref{eq:DF-bound}, we get
\begin{align*}
\sum_{\bedit{(Q,R)\in\mathcal P_k^-}} a_Q a_R\,\omega(R)
&\le 2^{-\eta k} \sum_Q a_Q^2 \sum_{\substack{R \subset Q \\ \ell(R) = 2^{-k}\ell(Q)}} \omega(R)
+ 2^{-\eta k} \sum_R a_R^2 \omega(R) \\
&\le 2^{-\eta k} \sum_Q a_Q^2 \omega(Q) + 2^{-\eta k} \sum_R a_R^2 \omega(R) \\
&= 2 \cdot 2^{-\eta k} D_F
\lesssim M_\gamma A^2 2^{-k/4} \sigma(F).
\end{align*}

Second, suppose \bedit{$(Q,R)\in\mathcal P_k^+$}. Then $a_Q \le 2^{\eta k} a_R$ and $a_R \le 2^{\eta k} a_Q$, so in particular
\[
a_Q a_R \le 2^{\eta k} a_R^2.
\]
For each fixed $Q$, the base arc of $Q$ is divided into $2^k$ equal subarcs of length $2^{-k}\ell(Q)$, so $Q$ contains at most $2^k$ descendant dyadic Carleson boxes $R$ of side length $2^{-k}\ell(Q)$. Since $\sigma(W_R \cap F) = a_R \ell(R)^2$, $\ell(R)^2 = 2^{-2k}\ell(Q)^2$, and $a_Q \ell(Q)^2 = \sigma(W_Q \cap F)$, we have
\begin{align*}
\sum_{\bedit{R\in\mathcal P_k^+(Q)}} \sigma(W_R \cap F)
&= \sum_{\bedit{R\in\mathcal P_k^+(Q)}} a_R \ell(R)^2 \\
&\le 2^k \cdot (2^{\eta k} a_Q) \cdot (2^{-2k}\ell(Q)^2)
= 2^{-(1 - \eta)k} \sigma(W_Q \cap F).
\end{align*}
Applying \eqref{eq:layer-diagonal-bound} to each $R$, summing over all comparable pairs at gap $k$, and using \eqref{eq:layer-overlap} together with $1 - 2\eta = 1/2$, we obtain
\begin{align*}
\sum_{\bedit{(Q,R)\in\mathcal P_k^+}} a_Q a_R\,\omega(R)
&\le 2^{\eta k} \sum_{\bedit{(Q,R)\in\mathcal P_k^+}} a_R^2 \omega(R) \\
&\lesssim A^2 2^{\eta k} \sum_Q \sum_{\bedit{R\in\mathcal P_k^+(Q)}} \sigma(W_R \cap F) \\
&\le A^2 2^{\eta k} \cdot 2^{-(1 - \eta)k} \sum_Q \sigma(W_Q \cap F) \\
&= A^2 2^{-(1 - 2\eta)k} \sum_Q \sigma(W_Q \cap F)
\le M_\gamma A^2 2^{-k/2} \sigma(F).
\end{align*}

Substituting \eqref{eq:DF-bound} and both off-diagonal bounds into \eqref{eq:layer-square-expand}, we obtain
\[
\|R_F\|_{L^2(\omega)}^2
\lesssim M_\gamma A^2 \sigma(F) \left(1 + \sum_{k=1}^{\infty} 2^{-k/4} + \sum_{k=1}^{\infty} 2^{-k/2}\right)
\lesssim_\gamma A^2 \sigma(F),
\]
where the two geometric series converge and the implied constant depends only on $\gamma$ through $M_\gamma$. Letting the number of generations tend to infinity and applying the monotone convergence theorem proves \eqref{eq:layer-single}.
\end{proof}

\bedit{Fix $c,B>0$ and a Borel set $F\subset\D$. For $z\in\D$, put}
\[
\bedit{E_z:=\{w\in F:d(z,w)\le B,\ 1-|w|\ge c\,d(z,w)\}.}
\]
\bedit{Define the layer integral by}
\[
 V_{B,F}(z):=\int_{\bedit{E_z}}\frac{d\sigma(w)}{d(z,w)^2},\qquad z\in\D.
\]

\begin{corollary}\label{cor:layer-V}
Assume that $\min\{1, 64B\} \le t$. Then
\begin{equation}\label{eq:VBF-bound}
\|V_{B, F}\|_{L^2(\omega)} \lesssim_c D_\sigma(t)\sqrt{\sigma(F)}.
\end{equation}
\end{corollary}

\begin{proof}
\bedit{Fix $z\in\D$.} Take any $w \in E_z$ and set $s := d(z, w) > 0$. Then $1 - |z| \le s$ and $s = d(z, w) \le 1$. By the two-grid covering claim in the proof of Lemma~\ref{lem:av} applied at scale $s$, there exists a dyadic Carleson box $Q \in \mathcal{D}^0 \cup \mathcal{D}^{1/3}$ with side length $L = \ell(Q)$ containing both $z$ and $\{w' \in \D : d(z, w') \le s\}$, so $z, w \in Q$.

We check the size of $\ell(Q)$. If $6s < 1$, then $6s < \ell(Q) \le 12s < 32s$ and $\ell(Q) \le 1$, so $s < \ell(Q) \le \min\{1, 32s\}$. If $6s \ge 1$, then $\ell(Q) = 1$, and since $s \le 1$ and $32s \ge 32/6 > 1$, we again have $s \le \ell(Q) = \min\{1, 32s\}$. Using $s = d(z, w) \le B$ and $\min\{1, 64B\} \le t$, we get
\[
d(z, w) \le \ell(Q) \le \min\{1, 32\,d(z, w)\} \le \min\{1, 32B\} \le \min\{1, 64B\} \le t.
\]

Set $\gamma := \min\{c/32, 1/2\} \in (0, 1/2]$. Since $d(z, w) \ge \ell(Q)/32$, we have
\[
1 - |w| \ge c\,d(z, w) \ge \frac{c}{32}\,\ell(Q) \ge \gamma\ell(Q)
\bedit{,}\qquad
\frac{1}{d(z, w)^2} \le \frac{32^2}{\ell(Q)^2}.
\]
Thus $z \in Q$ and $w \in W_Q \cap F$. Since every term in the sum below is nonnegative, it follows that for all $w \in \D$,
\[
\frac{\one_{E_z}(w)}{d(z, w)^2}
\le 32^2 \sum_{\theta \in \{0, 1/3\}}
\sum_{\bedit{Q\in\mathcal Q^\theta_{\le t}}}
\frac{\one_Q(z)}{\ell(Q)^2}\,\one_{W_Q \cap F}(w).
\]
Integrating both sides in $w$ with respect to $d\sigma(w)$ and using Tonelli's theorem, we obtain
\begin{align*}
V_{B, F}(z)
&= \int_{\D} \frac{\one_{E_z}(w)}{d(z, w)^2}\,d\sigma(w) \\
&\le 32^2 \sum_{\theta \in \{0, 1/3\}}
\sum_{\bedit{Q\in\mathcal Q^\theta_{\le t}}}
\frac{\one_Q(z)}{\ell(Q)^2} \int_{\D} \one_{W_Q \cap F}(w)\,d\sigma(w) \\
&= 32^2 \sum_{\theta \in \{0, 1/3\}} R_F^\theta(z),
\end{align*}
where
\[
R_F^\theta := \sum_{\bedit{Q\in\mathcal Q^\theta_{\le t}}}
\frac{\sigma(W_Q \cap F)}{\ell(Q)^2}\,\one_Q.
\]

Using $(a + b)^2 \le 2(a^2 + b^2)$, we have
\[
V_{B, F}(z)^2
\le 32^4 \bigl(R_F^0(z) + R_F^{1/3}(z)\bigr)^2
\le 2 \cdot 32^4 \bigl(R_F^0(z)^2 + R_F^{1/3}(z)^2\bigr).
\]
Integrating with respect to $d\omega(z)$ and applying Lemma~\ref{lem:packing} for $\theta = 0$ and $\theta = 1/3$, we get
\[
\|V_{B, F}\|_{L^2(\omega)}^2
\le 2 \cdot 32^4 \sum_{\theta \in \{0, 1/3\}} \|R_F^\theta\|_{L^2(\omega)}^2
\lesssim_\gamma D_\sigma(t)^2 \sigma(F)
\lesssim_c D_\sigma(t)^2 \sigma(F),
\]
since $\gamma$ depends only on $c$. Taking square roots proves \eqref{eq:VBF-bound}.
\end{proof}

Fix a nonincreasing $C^1$ cutoff function $\chi : [0, \infty) \to [0, 1]$ satisfying $\chi = 1$ on $[0, 1]$ and $\chi = 0$ on $[2, \infty)$. For $0 < a < b \le 2$, define the smoothly truncated kernel and operator
\begin{equation}\label{eq:Kab}
K_{a,b}(z, w) := \frac{\chi(\rho(z, w)/b) - \chi(\rho(z, w)/a)}{(1 - z\overline{w})^2},
\qquad
Tf(z) := \int_{\D} K_{a,b}(z, w) f(w)\,d\sigma(w).
\end{equation}
Let $m(z, w) := \chi(\rho(z, w)/b) - \chi(\rho(z, w)/a)$. Then $0 \le m(z, w) \le 1$, and $m(z, w) = 0$ unless $a < \rho(z, w) < 2b$. In particular, $|K_{a,b}(z, w)| \le a^{-2}$, which implies that $T : L^2(\sigma) \to L^2(\omega)$ is a bounded Hilbert--Schmidt operator. Its adjoint $T^* : L^2(\omega) \to L^2(\sigma)$ has the same kernel with $\sigma$ and $\omega$ interchanged.

Set
\[
t_b := \min\{1, 2^{16} b\}, \qquad C_b := C(t_b).
\]
Throughout this subsection and Section~\ref{sec:trunc}, we assume $C_b < \infty$. All implicit constants depend only on the fixed function $\chi$ and are independent of $a$, $b$, $\sigma$, and $\omega$.

\begin{lemma}\label{lem:trunc-test}
For every ordinary Carleson box $Q \subset \D$ of arbitrary side length,
\begin{equation}\label{eq:trunc-test}
\|\one_{16Q} T \one_Q\|_{L^2(\omega)} \lesssim C_b \sqrt{\sigma(Q)}.
\end{equation}
The same bound holds for $T^*$ with $\sigma$ and $\omega$ interchanged.
\end{lemma}

\begin{proof}
For $0<s\le b$, define
\[
S_sf(z)
:=
\int_{\D}
\frac{\chi(\rho(z,w)/s)}
     {(1-z\overline w)^2}
f(w)\,d\sigma(w).
\]
For every fixed $z\in\D$, the integral defining
$S_s\one_Q(z)$ is absolutely convergent, since
\[
\rho(z,w)=|1-z\overline w|
\ge1-|z|>0
\]
and hence
\[
|S_s\one_Q(z)|
\le (1-|z|)^{-2}\sigma(Q)<\infty.
\]
Since $T=S_b-S_a$, it is enough to prove
\[
\|\one_{16Q}S_s\one_Q\|_{L^2(\omega)}
\lesssim C_b\sqrt{\sigma(Q)}
\qquad (0<s\le b),
\]
with a constant independent of $s$.
If $\sigma(Q)=0$, then $S_s\one_Q=0$, so the estimate
is immediate. We may therefore assume that
$\sigma(Q)>0$.

Suppose first that $\ell(Q)\le 8s$. Fix $z\in16Q$ and $w\in Q$.
By the definitions of $Q$ and $16Q$, we have
\[
1-|z|
\le\min\{1,16\ell(Q)\}
\le16\ell(Q),
\qquad
1-|w|\le\ell(Q).
\]
If $16\ell(Q)<1$, the base arcs of $Q$ and $16Q$
have the same center. Thus the triangle inequality
for $\dist_{\T}$ gives
\[
\dist_{\T}(z/|z|,w/|w|)
\le8\ell(Q)+\frac{\ell(Q)}2
\le9\ell(Q).
\]
If $16\ell(Q)\ge1$, then
\[
\dist_{\T}(z/|z|,w/|w|)
\le\frac12
\le8\ell(Q)
\le9\ell(Q).
\]
Therefore, 
\[
d(z,w)
=
\max\left\{
1-|z|,\,
1-|w|,\,
\dist_{\T}(z/|z|,w/|w|)
\right\}
\le16\ell(Q)
\le128s.
\]
Since $0\le\chi\le1$ and $\chi=1$ on $[0,1]$, whenever $\rho(z,w)\le s$, we obtain
\[
1-\chi(\rho(z,w)/s)=0.
\]
When $\rho(z,w)>s$, we have
\[
0\le1-\chi(\rho(z,w)/s)\le1,
\qquad
\rho(z,w)^{-2}\le s^{-2}.
\]
Hence, for every $z\in16Q$,
\begin{align*}
|S_s\one_Q(z)-P_\sigma\one_Q(z)|
&=
\left|
\int_Q
\frac{\chi(\rho(z,w)/s)-1}
     {(1-z\overline w)^2}
\,d\sigma(w)
\right|
\\
&\le
\int_Q
\frac{1-\chi(\rho(z,w)/s)}
     {\rho(z,w)^2}
\,d\sigma(w)
\\
&\le
s^{-2}
\int_{Q\cap\{\rho(z,w)>s\}}d\sigma(w)
\\
&\le
s^{-2}
\int_{\{w\in\D:\,d(z,w)\le128s\}}
\one_Q(w)\,d\sigma(w)
\\
&=
128^2U_{128s}\one_Q(z).
\end{align*}
The last equality follows from
\[
U_{128s}\one_Q(z)
=
(128s)^{-2}
\int_{\{w\in\D:\,d(z,w)\le128s\}}
\one_Q(w)\,d\sigma(w).
\]
Since $s\le b$,
\[
\ell(Q)
\le\min\{1,8s\}
\le\min\{1,2^{16}b\}
=t_b.
\]
Thus Lemma~\ref{lem:mass-recovery},
estimate~\eqref{eq:square-test}, gives
\[
\|P_\sigma\one_Q\|_{L^2(\omega)}
\le4D_\sigma(t_b)\sqrt{\sigma(Q)}
\le4C_b\sqrt{\sigma(Q)}.
\]
Also,
\[
\min\{1,32\cdot128s\}
=
\min\{1,2^{12}s\}
\le\min\{1,2^{16}b\}
=t_b.
\]
Therefore Lemma~\ref{lem:av},
estimate~\eqref{eq:Us-bound}, gives
\begin{equation*}
\|U_{128s}\one_Q\|_{L^2(\omega)}
\lesssim D_\sigma(t_b)\|\one_Q\|_{L^2(\sigma)}\le C_b\sqrt{\sigma(Q)}.
\end{equation*}
Combining these bounds with the triangle inequality, we obtain
\begin{align*}
\|\one_{16Q}S_s\one_Q\|_{L^2(\omega)}
&\le
\|\one_{16Q}P_\sigma\one_Q\|_{L^2(\omega)}
 +
\|\one_{16Q}(S_s\one_Q-P_\sigma\one_Q)\|_{L^2(\omega)}
\\
&\le
\|P_\sigma\one_Q\|_{L^2(\omega)}
+
128^2\|U_{128s}\one_Q\|_{L^2(\omega)}
\\
&\lesssim C_b\sqrt{\sigma(Q)}.
\end{align*}
This proves the estimate when $\ell(Q)\le8s$.

Suppose that $\ell(Q)>8s$. Set $m_Q:=\left\lfloor\ell(Q)/4s\right\rfloor \ge2$, and
divide the base arc of $Q$ into $m_Q$ equal
half-open subarcs. Let $\mathcal R(Q)$ be the
collection of ordinary Carleson boxes over these
subarcs. All boxes $R\in\mathcal R(Q)$ have the same side length, which is equal to $\ell(R)=\ell(Q)/m_Q$. Since $x/2 \le\lfloor x\rfloor\le x$ for $x\ge2$, we have
\[
\frac{\ell(Q)}{8s}
\le m_Q
\le\frac{\ell(Q)}{4s},
\]
and hence
\[
4s\le\ell(R)\le8s.
\]
The boxes in $\mathcal R(Q)$ are pairwise disjoint
and are contained in $Q$. In particular,
\[
\sum_{R\in\mathcal R(Q)}\sigma(R)\le\sigma(Q).
\]
These boxes need not cover all of $Q$.
However, the part they do not cover makes no
contribution to $S_s\one_Q$.
Indeed, if
\[
w\in Q\setminus\bigcup_{R\in\mathcal R(Q)}R,
\]
then the direction of $w$ belongs to a unique
subarc, but $w$ lies outside its corresponding box.
Thus
\[
1-|w|>\ell(R)\ge4s.
\]
For every $z\in\D$, it follows that
\[
\rho(z,w)\ge1-|w|>4s>2s,
\]
which implies $\chi(\rho(z,w)/s)=0$. Therefore,
\[
S_s\one_Q(z)
=
\sum_{R\in\mathcal R(Q)}S_s\one_R(z)
\qquad (z\in\D).
\]

Fix $R\in\mathcal R(Q)$.
If $S_s\one_R(z)\ne0$, then there exists $w\in R$
such that $\chi(\rho(z,w)/s)\ne0$, and therefore $\rho(z,w)<2s$. By \eqref{eq:d-rho} and $\ell(R)\ge4s$,
\[
1-|z|
\le d(z,w)
\le\rho(z,w)
<2s
\le\frac{\ell(R)}2,
\]
and
\[
\dist_{\T}(z/|z|,w/|w|)
\le d(z,w)
\le\rho(z,w)
<2s
\le\frac{\ell(R)}2.
\]
The direction of $w$ is at distance at most
$\ell(R)/2$ from the center of the base arc of $R$.
Thus the direction of $z$ is at distance less than
$\ell(R)$ from that center.
Together with the radial bound above, this gives
$z\in16R$ when $16\ell(R)<1$.
When $16\ell(R)\ge1$, we have $16R=\D$, so the same
conclusion holds. This yields the identity
\[
S_s\one_R=\one_{16R}S_s\one_R.
\]

All boxes $R\in\mathcal R(Q)$ have the same side length,
and $m_Q\ell(R)=\ell(Q)\le1$. Successive centers along the base arc of $Q$
are spaced by $\ell(R)$. The remaining gap around the circle is
\[
1-(m_Q-1)\ell(R)\ge\ell(R).
\]
Suppose first that $16\ell(R)<1$.
For a fixed $z\in\D$, every box $R$ with $z\in16R$
has its angular center at distance at most
$8\ell(R)$ from the direction of $z$.
All such centers therefore lie in an arc of length
$16\ell(R)$.
Since consecutive centers are at least $\ell(R)$
apart, there are at most $17$ such centers.

If $16\ell(R)\ge1$, then $16R=\D$ for every $R$, but $m_Q\le 1/\ell(R) \le16$.
Thus, in both cases, the weaker bound
\[
\sum_{R\in\mathcal R(Q)}\one_{16R}(z)\le33
\]
holds for every $z\in\D$. From the above proof, we obtain
\[
S_s\one_Q(z)
=
\sum_{R\in\mathcal R(Q)}
\one_{16R}(z)S_s\one_R(z).
\]
The Cauchy--Schwarz inequality gives
\begin{equation*}
|S_s\one_Q(z)|^2 \le
\left(
\sum_{R\in\mathcal R(Q)}\one_{16R}(z)
\right)
\left(\sum_{R\in\mathcal R(Q)}|\one_{16R}(z)S_s\one_R(z)|^2\right)
\le 33\sum_{R\in\mathcal R(Q)}|\one_{16R}(z)S_s\one_R(z)|^2.
\end{equation*}
Integrating over $16Q$ and enlarging the integration
region on the right to $\D$, we obtain
\[
\|\one_{16Q}S_s\one_Q\|_{L^2(\omega)}^2
\le
33\sum_{R\in\mathcal R(Q)}
\|\one_{16R}S_s\one_R\|_{L^2(\omega)}^2.
\]
Each $R$ satisfies $\ell(R)\le8s$, hence
\begin{equation*}
\|\one_{16Q}S_s\one_Q\|_{L^2(\omega)}^2 \lesssim C_b^2\sum_{R\in\mathcal R(Q)}\sigma(R) \le C_b^2\sigma(Q).
\end{equation*}
Taking square roots proves the required estimate
also when $\ell(Q)>8s$.

The preceding estimates hold for every $0<s\le b$,
with a constant independent of $s$.
Since $T=S_b-S_a$, we have
\begin{equation*}
\|\one_{16Q}T\one_Q\|_{L^2(\omega)} \le \|\one_{16Q}S_b\one_Q\|_{L^2(\omega)}+\|\one_{16Q}S_a\one_Q\|_{L^2(\omega)}
\lesssim C_b\sqrt{\sigma(Q)}.
\end{equation*}
This proves \eqref{eq:trunc-test}.

Finally, since $\chi$ is real-valued and
$\rho(z,w)=\rho(w,z)$,
\[
\overline{K_{a,b}(z,w)}=K_{a,b}(w,z).
\]
The bound $|K_{a,b}(z,w)|\le a^{-2}$ and the finiteness
of the measures allow us to use Fubini's theorem
in the formula for the adjoint. We obtain
\[
T^*g(w)
=
\int_{\D}K_{a,b}(w,z)g(z)\,d\omega(z).
\]
Thus the same proof applies with $\sigma$ and
$\omega$ interchanged.
Using $D_\omega(t_b)\le C_b$, we get
\[
\|\one_{16Q}T^*\one_Q\|_{L^2(\sigma)}
\lesssim C_b\sqrt{\omega(Q)}.
\]
This completes the proof.
\end{proof}

Next, we give a sign estimate for the real part of the Bergman kernel near $\T$ and an $L^2(\omega)$ bound for the operator
\[
B_F := V_{4b, F} + U_{8a}\one_F + U_{8b}\one_F,
\]
where $V_{4b, F}$ is defined with parameter $c = c_0 := 1/8$.

\begin{lemma}\label{lem:kernel-sign}
Set $c_0 = 1/8$ and $d_0 = 1/(8\pi^2)$.
\begin{enumerate}
\item[(1)] Whenever $z, w \in \D$ satisfy $d(z, w) \le d_0$ and $\max\{1 - |z|, 1 - |w|\} \le c_0\,d(z, w)$, we have
\begin{equation}\label{eq:neg-real}
-\RePart K(z, w) \ge \frac{1}{2}|K(z, w)|.
\end{equation}
\item[(2)] For every Borel set $F \subset \D$,
\begin{equation}\label{eq:BF-single}
\|B_F\|_{L^2(\omega)} \lesssim C_b \sqrt{\sigma(F)}.
\end{equation}
\end{enumerate}
\end{lemma}

\begin{proof}

\textit{(1).} Let $d=d(z,w)$ and $\delta=\dist_{\T}(z/|z|,w/|w|)$. By definition,
\[
d=\max\{1-|z|,1-|w|,\delta\}>0.
\]
Since $1-|z|,1-|w|\le d/8<d$, we have $\delta=d$. In particular, $z$ and $w$ are both nonzero. The shorter arc between the two directions has
angle $2\pi\delta$ in radians. Since cosine is even,
$
\RePart(z\overline w)
=|z||w|\cos(2\pi\delta).
$
Thus
\[
\RePart(1-z\overline w)
\ge 1-|z||w|>0.
\]
Using $1-\cos(2\pi\delta)=2\sin^2(\pi\delta)$, we get
\begin{align*}
\RePart(1-z\overline w)
&=1-|z||w|\cos(2\pi\delta)\\
&=(1-|z||w|)+|z||w|(1-\cos(2\pi\delta))\\
&=(1-|z||w|)+2|z||w|\sin^2(\pi\delta)\\
&\le (1-|z|)+(1-|w|)+2\pi^2\delta^2\\
&\le 2c_0d+2\pi^2d^2.
\end{align*}

Let $1-z\overline w=\rho(z,w)e^{i\phi}$. Since
$
1-z\overline w
=\rho(z,w)(\cos\phi+i\sin\phi),
$
we have $\RePart(1-z\overline w)=\rho(z,w)\cos\phi$.
By \eqref{eq:d-rho}, $\rho(z,w)\ge d>0$. Using the above estimate and $d\le d_0$,
we obtain
\begin{align*}
0<\cos\phi
&=\frac{\RePart(1-z\overline w)}
        {\rho(z,w)} \le
\frac{2c_0d+2\pi^2d^2}{\rho(z,w)}\\
&\le
\frac{2c_0d+2\pi^2d^2}{d} =2c_0+2\pi^2d \le 2c_0+2\pi^2d_0=\frac12.
\end{align*}
On the other hand, by the definition of $K$,
\[
K(z,w)
=\frac{1}{(1-z\overline w)^2}
=\frac{1}{\rho(z,w)^2e^{2i\phi}}
=\rho(z,w)^{-2}e^{-2i\phi}.
\]
Hence $|K(z,w)|=\rho(z,w)^{-2}$. Since $\cos(-2\phi)=\cos(2\phi)$ and $0<\cos\phi\le1/2$, we get
\begin{align*}
\RePart K(z,w)
&=\rho(z,w)^{-2}\cos(-2\phi) =|K(z,w)|\cos(2\phi)\\
&=|K(z,w)|(2\cos^2\phi-1) \le
|K(z,w)|
\left(2\left(\frac12\right)^2-1\right)\\
&=-\frac12|K(z,w)|.
\end{align*}
Multiplying both sides by $-1$, we obtain
\[
-\RePart K(z,w)\ge\frac12|K(z,w)|.
\]
This proves \eqref{eq:neg-real}.

\textit{(2).} Recall that
\[
B_F
=V_{4b,F}
+U_{8a}\one_F
+U_{8b}\one_F,
\]
where $c=c_0=1/8$ in the definition of $V_{4b,F}$. Recall also that $t_b=\min\{1,2^{16}b\}$
and
\[
C_b=C(t_b)
=\max\{D_\sigma(t_b),D_\omega(t_b)\}.
\]
In particular, $D_\sigma(t_b)\le C_b$.

First, we estimate $V_{4b,F}$. Taking $B=4b$, we have
\begin{equation*}
\min\{1,64B\}=\min\{1,64\cdot4b\}=\min\{1,256b\}\le\min\{1,2^{16}b\}=t_b.
\end{equation*}
Thus the condition of Corollary~\ref{cor:layer-V} holds with $t=t_b$. Applying this corollary gives
\begin{equation*}
\|V_{4b,F}\|_{L^2(\omega)}\lesssim_{c_0} D_\sigma(t_b)\sqrt{\sigma(F)}\lesssim C_b\sqrt{\sigma(F)}.
\end{equation*}
Here $c_0=1/8$ is fixed.

Next, we estimate $U_{8a}\one_F$ and $U_{8b}\one_F$. Since $0<a<b$, we have
\begin{equation*}
\min\{1,32\cdot8a\}=\min\{1,256a\}\le\min\{1,256b\}\le\min\{1,2^{16}b\}=t_b.
\end{equation*}
Similarly,
\[
\min\{1,32\cdot8b\}
=\min\{1,256b\}
\le t_b.
\]
Thus the condition in Lemma~\ref{lem:av}(2) holds for both $s=8a$ and $s=8b$ with $t=t_b$.

Since $\sigma$ is a finite positive measure
and $F$ is a Borel set, we have
$\one_F\in L^2(\sigma)$ and
\begin{equation*}
\|\one_F\|_{L^2(\sigma)}^2=\int_{\D}|\one_F(w)|^2\,d\sigma(w)=\int_F 1\,d\sigma(w)=\sigma(F).
\end{equation*}
Hence
\[
\|\one_F\|_{L^2(\sigma)}
=\sqrt{\sigma(F)}.
\]
Applying \eqref{eq:Us-bound} of Lemma~\ref{lem:av}
with $u=\one_F$ and $s=8a$, we obtain
\begin{equation*}
\|U_{8a}\one_F\|_{L^2(\omega)}\lesssim D_\sigma(t_b)\|\one_F\|_{L^2(\sigma)}=D_\sigma(t_b)\sqrt{\sigma(F)}\le C_b\sqrt{\sigma(F)}.
\end{equation*}
Similarly, taking $s=8b$, we get
\begin{equation*}
\|U_{8b}\one_F\|_{L^2(\omega)}\lesssim
D_\sigma(t_b)\|\one_F\|_{L^2(\sigma)}=D_\sigma(t_b)\sqrt{\sigma(F)}\le C_b\sqrt{\sigma(F)}.
\end{equation*}
Consequently, we have
\begin{align*}
\|B_F\|_{L^2(\omega)}
&=
\|V_{4b,F}
+U_{8a}\one_F
+U_{8b}\one_F\|_{L^2(\omega)}\\
&\le
\|V_{4b,F}\|_{L^2(\omega)}
+\|U_{8a}\one_F\|_{L^2(\omega)} +
\|U_{8b}\one_F\|_{L^2(\omega)}\\
&\lesssim C_b\sqrt{\sigma(F)}.
\end{align*}
This proves \eqref{eq:BF-single}.
\end{proof}

For any function $v$ and any set $J \subset \D$, let $\osc_J v := \sup_{y, y' \in J} |v(y) - v(y')|$.

\begin{lemma}\label{lem:osc-ext}
Let $J$ be a dyadic cell of side length $l$ contained in a dyadic Carleson box $I \subset F$. Suppose there exists a constant $D > 0$ such that for all $z \in J$ and $w \in F \setminus I$,
\[
d(z, w) \ge D, \qquad 1 - |z| \le c_0\,d(z, w), \qquad (2 + 2\pi)l \le \frac{D}{4}.
\]
Then for every $z \in J$,
\begin{equation}\label{eq:osc-ext}
\osc_J (T\one_{F \setminus I}) \lesssim \frac{l}{D}\,(|T\one_F(z)| + |T\one_I(z)| + B_F(z)).
\end{equation}
Also, for any two points $y, z$ lying in a dyadic cell of side length $l$ and any $w \in \D$ with $(2 + 2\pi)l \le d(z, w)/4$,
\begin{equation}\label{eq:ker-osc}
|K_{a,b}(z, w) - K_{a,b}(y, w)| \lesssim \frac{l}{d(z, w)^3}\,\one_{\{d(z, w) \le 4b\}}.
\end{equation}
\end{lemma}

\begin{proof}
Since $0<a<b\le2$ and $\chi$ is nonincreasing with values in $[0,1]$, we have $0\le m(z,w)\le1$. Also, $m(z,w)=0$ if $\rho(z,w)\le a$ or $\rho(z,w)\ge2b$. Fix $y,z,w$ as in \eqref{eq:ker-osc}. Since $y$ and $z$ lie in the same dyadic cell,
their radii differ by at most $l$. If both points are nonzero, their directions
lie in the same arc of normalized length $l$. Hence
\begin{equation*}
|y-z|\le
\bigl||y|-|z|\bigr|+|z|\left|\frac{y}{|y|}-\frac{z}{|z|}\right|\le l+2\pi l=(1+2\pi)l.
\end{equation*}
Here the length of the chord is at most the length of the arc.
If one point is zero, the same estimate follows from $|y-z|=\bigl||y|-|z|\bigr|\le l$. By the assumption on $l$ and \eqref{eq:d-rho},
we have
\[
|y-z|
\le(1+2\pi)l
\le\frac{d(z,w)}4
\le\frac{\rho(z,w)}4.
\]
For every point $\zeta$ on the line segment
$[z,y]$, we have
\[
|\zeta-z|\le |y-z|
\le\frac{\rho(z,w)}4.
\]
Thus, 
\begin{equation*}
\bigl||1-\zeta\overline w|-\rho(z,w)\bigr|\le
|(1-\zeta\overline w)-(1-z\overline w)|=|\zeta-z|\,|w|\le |y-z|\le \frac{\rho(z,w)}4.
\end{equation*}
It follows that
\[
\frac34\rho(z,w)
\le |1-\zeta\overline w|
\le\frac54\rho(z,w).
\]
In particular, taking $\zeta=y$, we get
\[
\frac34\rho(z,w)
\le\rho(y,w)
\le\frac54\rho(z,w).
\]

Adding and subtracting $m(z,w)K(y,w)$ gives
\begin{align*}
 K_{a,b}(y,w)-K_{a,b}(z,w) 
&=
m(y,w)K(y,w)-m(z,w)K(z,w)\\
&=
m(z,w)\bigl(K(y,w)-K(z,w)\bigr)\\
&\quad+
\bigl(m(y,w)-m(z,w)\bigr)K(y,w).
\end{align*}
For fixed $w$, we have $K(\zeta,w)=(1-\zeta\overline w)^{-2}$. Therefore,
\[
\partial_\zeta K(\zeta,w)
=
\frac{2\overline w}
{(1-\zeta\overline w)^3}.
\]
The line segment $[z,y]$ lies in $\D$. Integrating along this segment gives
\[
K(y,w)-K(z,w)
=
\int_{[z,y]}
\frac{2\overline w}
{(1-\zeta\overline w)^3}
\,d\zeta.
\]
Therefore, we obtain
\begin{align*}
|K(y,w)-K(z,w)|
&\le
|y-z|
\sup_{\zeta\in[z,y]}
\frac{2|w|}{|1-\zeta\overline w|^3}\\
&\le
|y-z|\frac{2}{(3\rho(z,w)/4)^3}\\
&\lesssim
\frac{l}{\rho(z,w)^3}\\
&=
\frac{l}{\rho(z,w)}|K(z,w)|.
\end{align*}

For each $s\in\{a,b\}$,
the mean value theorem gives
\begin{equation*}
\left|
\chi\left(\frac{\rho(y,w)}s\right)
-\chi\left(\frac{\rho(z,w)}s\right)
\right|\le
\|\chi'\|_\infty
\frac{|\rho(y,w)-\rho(z,w)|}{s}.
\end{equation*}
By the triangle inequality,
\begin{align*}
|\rho(y,w)-\rho(z,w)|
&=
\bigl||1-y\overline w|-|1-z\overline w|\bigr|\\
&\le
|(1-y\overline w)-(1-z\overline w)|\\
&=|y-z|\,|w|\\
&\le (1+2\pi)l.
\end{align*}
Hence
\[
\left|
\chi\left(\frac{\rho(y,w)}s\right)
-\chi\left(\frac{\rho(z,w)}s\right)
\right|
\lesssim\frac{l}{s}.
\]
If this difference is nonzero, the interval between $\rho(y,w)$ and $\rho(z,w)$ must meet $[s,2s]$. Indeed, $\chi$ is constant on $[0,1]$ and on $[2,\infty)$.

From the preceding argument, the interval between $\rho(y,w)$
and $\rho(z,w)$ lies in
\[
\left[
\frac34\rho(z,w),
\frac54\rho(z,w)
\right].
\]
Therefore,
\[
\frac54\rho(z,w)\ge s,
\qquad
\frac34\rho(z,w)\le2s.
\]
It follows that
\[
\frac{s}{2}
\le\frac{4s}{5}
\le\rho(z,w)
\le\frac{8s}{3}
\le4s.
\]
In particular,
\[
d(z,w)\le\rho(z,w)\le4s.
\]
Moreover,
\[
\rho(y,w)
\ge\frac34\rho(z,w)
\ge\frac{3s}{8}.
\]
Thus
\[
|K(y,w)|
=\frac1{\rho(y,w)^2}
\le\frac{64}{9s^2}
\lesssim s^{-2}
\]
whenever the cutoff difference is nonzero. Combining the above estimates, including the case
where the difference is zero, gives
\begin{equation*}
\left|
\chi\left(\frac{\rho(y,w)}s\right)
-\chi\left(\frac{\rho(z,w)}s\right)
\right|
|K(y,w)|\lesssim
\frac{l}{s}s^{-2}
\one_{\{d(z,w)\le4s\}}=
\frac{l}{s^3}
\one_{\{d(z,w)\le4s\}}.
\end{equation*}
Adding the estimates for $s=a$ and $s=b$,
we obtain
\begin{equation*}
|m(y,w)-m(z,w)|\,|K(y,w)|\lesssim \sum_{s\in\{a,b\}} \frac{l}{s^3}
\one_{\{d(z,w)\le4s\}}.
\end{equation*}
Therefore, we get
\begin{equation*}
|K_{a,b}(y,w)-K_{a,b}(z,w)|\lesssim
\frac{l}{\rho(z,w)}
m(z,w)|K(z,w)|+
\sum_{s\in\{a,b\}} \frac{l}{s^3}
\one_{\{d(z,w)\le4s\}}.
\end{equation*}

Since $0\le m(z,w)\le1$,
\[
\frac{l}{\rho(z,w)}
m(z,w)|K(z,w)|
\le
\frac{l}{\rho(z,w)^3}
\le
\frac{l}{d(z,w)^3}.
\]
Also, this term vanishes unless $d(z,w)\le\rho(z,w)<2b$. For each $s\in\{a,b\}$, if $d(z,w)\le4s$, then
\[
\frac{l}{s^3}
\le4^3\frac{l}{d(z,w)^3}.
\]
Since $s\le b$, we also have $d(z,w)\le4s\le4b$. Therefore,
\[
|K_{a,b}(y,w)-K_{a,b}(z,w)|
\lesssim
\frac{l}{d(z,w)^3}
\one_{\{d(z,w)\le4b\}}.
\]
This proves \eqref{eq:ker-osc}.

Assume the hypotheses of \eqref{eq:osc-ext}. Fix $z\in J$ and let $y\in J$
and $w\in F\setminus I$. Since
\[
(2+2\pi)l
\le\frac D4
\le\frac{d(z,w)}4,
\]
We now keep the term $m(z,w)|K(z,w)|$ and use
\[
\frac{l}{\rho(z,w)}
\le\frac{l}{d(z,w)}
\le\frac{l}{D}.
\]
For each term in the sum, the indicator is
nonzero only when $D\le d(z,w)\le4s$.
Thus
\[
\frac{l}{s}\le\frac{4l}{D}
\]
and hence
\[
\frac{l}{s^3}
=\frac{l}{s}s^{-2}
\le\frac{4l}{D}s^{-2}.
\]
Combining these estimates gives
\begin{equation}\label{eq:ker-osc-D}
|K_{a,b}(y,w)-K_{a,b}(z,w)|\lesssim
\frac{l}{D}
\left(
m(z,w)|K(z,w)|
+
\sum_{s\in\{a,b\}}
s^{-2}\one_{\{d(z,w)\le4s\}}
\right).
\end{equation}

We estimate the first term of \eqref{eq:ker-osc-D} before integrating the two cutoff errors. For $z\in J$ let
\[
 E_z=\{w\in F\setminus I: 1-|w|>c_0d(z,w)\bedit{\;\lor\;}d(z,w)>d_0\}.
\]
Outside $E_z$ in $F\setminus I$, the hypothesis on $1-|z|$ and Lemma~\ref{lem:kernel-sign}(1) give $m|K|\le-2\RePart K_{a,b}$, since $m\ge0$. On $E_z$ we have $\RePart K_{a,b}\le m|K|$. Combining these inequalities yields
\[
 m(z,w)|K(z,w)|\le-2\RePart K_{a,b}(z,w)
                  +3m(z,w)|K(z,w)|\one_{E_z}(w).
\]
Integration over $F\setminus I$ is justified by $|K_{a,b}|\le a^{-2}$. Since $T\one_{F\setminus I}=T\one_F-T\one_I$,
\begin{align*}
 \int_{F\setminus I}m(z,w)|K(z,w)|\,d\sigma(w)
 &\le 2|T\one_F(z)|+2|T\one_I(z)|\\
 &\quad+3\int_{E_z}m(z,w)|K(z,w)|\,d\sigma(w).
\end{align*}
The last integral is supported where $d(z,w)\le\rho(z,w)<2b$.
On the part with $1-|w|>c_0d(z,w)$ it is at most $V_{4b,F}(z)$.
On the part with $d(z,w)>d_0$, it is bounded by
\[
 d_0^{-2}\sigma\{w\in F:d(z,w)\le 2b\}
 \le (8b/d_0)^2U_{8b}\one_F(z)\lesssim U_{8b}\one_F(z),
\]
since $b\le2$. For each $s\in\{a,b\}$ the corresponding cutoff error satisfies
\[
 s^{-2}\int_{F\setminus I}\one_{\{d(z,w)\le4s\}}\,d\sigma(w)
 \le 64\,U_{8s}\one_F(z).
\]
Integrating \eqref{eq:ker-osc-D} and recalling the definition of $B_F$ now gives
\[
 |T\one_{F\setminus I}(y)-T\one_{F\setminus I}(z)|
 \lesssim \frac lD\bigl(|T\one_F(z)|+|T\one_I(z)|+B_F(z)\bigr).
\]
The right-hand side is independent of $y$. For any $y,y'\in J$, apply the estimate to $y$ and to $y'$ with the same $z$, then take the supremum over $y,y'$. This proves \eqref{eq:osc-ext}.
\end{proof}

As in Nazarov, Treil, and Volberg \cite{NTV03}, we choose the angular shift $\theta$ uniformly at random in $[0, 1)$ and keep the radial partition fixed. Fix $\varepsilon := 1/8$ and an integer $r \ge 10$.

A dyadic cell $J \in \mathcal{D}^\theta$ of generation $j = \bedit{\kappa(J)}$ is called bad if there exists an integer $m$ with $1 \le m \le j - r$ such that the angular distance from the base arc of $J$ to an endpoint of the base arc of its generation-$m$ ancestor is at most $2^{-\varepsilon(j - m)} 2^{-m}$. Otherwise, $J$ is called good.

\bedit{Denote the families of good and bad cells by $\mathcal D^{\theta,+}$ and $\mathcal D^{\theta,-}$, respectively. At generation $j$ write $\mathcal D_j^{\theta,\pm}:=\mathcal D_j^\theta\cap\mathcal D^{\theta,\pm}$. We suppress $\theta$ in the notation for the projection onto the bad martingale differences.}

\begin{lemma}\label{lem:bad}
Let $\mu$ be a finite positive Borel measure on $\D$, and define
\[
\bedit{\Pi_-^\mu} f := \sum_{\bedit{J\in\mathcal D^{\theta,-}}} \Delta_J^\mu f, \qquad f \in L^2(\mu).
\]
Then $\|f - \bedit{\Pi_-^\mu} f\|_{L^2(\mu)} \le \|f\|_{L^2(\mu)}$ for every $\theta \in [0, 1)$, and
\begin{equation}\label{eq:bad-prob}
\E_\theta(\|\bedit{\Pi_-^\mu} f\|_{L^2(\mu)}^2)
\le \delta(r)^2 \|f\|_{L^2(\mu)}^2,
\qquad
\delta(r)^2 := \frac{4 \cdot 2^{-\varepsilon r}}{1 - 2^{-\varepsilon}}.
\end{equation}
In particular, $\delta(r) \to 0$ as $r \to \infty$.
\end{lemma}

\begin{proof}
For a fixed shift $\theta \in [0, 1)$, the martingale differences $\Delta_J^\mu f$ ($J \in \mathcal{D}^\theta$) are mutually orthogonal in $L^2(\mu)$. By \eqref{eq:orthog}, the series defining $\bedit{\Pi_-^\mu} f$ converges in $L^2(\mu)$, and orthogonality gives
\[
\|f - \bedit{\Pi_-^\mu} f\|_{L^2(\mu)}^2
= \|f\|_{L^2(\mu)}^2 - \|\bedit{\Pi_-^\mu} f\|_{L^2(\mu)}^2
\le \|f\|_{L^2(\mu)}^2.
\]

\textcolor{black}{Fix $j\ge r+1$ and write $\theta=\eta+q2^{-j}$ with $0\le\eta<2^{-j}$ and $q\in\{0,\ldots,2^j-1\}$. Conditional on $\eta$, the integer $q$ is uniform. Adding $q2^{-j}$ permutes the angular labels at both generations $j$ and $j+1$. The geometric partitions and their parent--child relation are unchanged. In particular, the origin stays in the cell whose base contains $1$ at each of these two generations, regardless of its label. The radial partition is fixed. Thus, for fixed $f$, the function $\Delta_j^\mu f$ is determined by $\eta$.}

\textcolor{black}{In the count below, fix a geometric cell $J$ in this generation-$j$ partition while $q$ varies. Only the coarser ancestors used to decide goodness can change. All cell indicators are Borel functions of the shift and the point, and their integrals against $f\,d\mu$ and $d\mu$ are measurable in the shift. This justifies conditioning the finite sums below.}

Fix an ancestor generation $m$ with $1 \le m \le j - r$, and put $k := j - m \ge r$. Inside its generation-$m$ ancestor arc (which has length $2^{-m} \le 1/2$), the base arc of a generation-$j$ cell $J$ can occupy $2^k$ relative positions, numbered from left to right by
\[
u \in \{0, 1, \dots, 2^k - 1\}.
\]
Each value of $u$ occurs for exactly $2^m$ of the $2^j$ equally likely shifts $\theta$. For position $u$, the angular distances from the base arc of $J$ to the left and right endpoints of the ancestor arc are
\[
u 2^{-j} ,\qquad (2^k - 1 - u) 2^{-j},
\]
respectively. Thus the badness inequality at generation $m$, namely
\[
\min\{u 2^{-j},\, (2^k - 1 - u) 2^{-j}\} \le 2^{-\varepsilon k} 2^{-m},
\]
is equivalent to
\[
\min\{u,\, 2^k - 1 - u\} \le 2^{(1 - \varepsilon)k}.
\]
The number of integers $u \in \{0, 1, \dots, 2^k - 1\}$ satisfying this inequality is at most
\[
2(\lfloor 2^{(1 - \varepsilon)k} \rfloor + 1) \le 4 \cdot 2^{(1 - \varepsilon)k}.
\]
Dividing by $2^k$ and summing over all $k \ge r$, we get
\[
\mathbb{P}(\bedit{J\in\mathcal D^{\theta,-}} \mid \theta \bmod 2^{-j})
\le 4 \sum_{k=r}^{\infty} 2^{-\varepsilon k}
= \frac{4 \cdot 2^{-\varepsilon r}}{1 - 2^{-\varepsilon}}
= \delta(r)^2.
\]

\textcolor{black}{Let \bedit{$B_j(\theta):=\bigcup_{J\in\mathcal D_j^{\theta,-}}J$}. For each $x\in\D$ the preceding count applies to the unique geometric cell containing $x$, so
\[
 \E_\theta\bigl(\one_{B_j(\theta)}(x)|\Delta_j^\mu f(x)|^2\mid\eta\bigr)
 \le\delta(r)^2|\Delta_j^\mu f(x)|^2 .
\]
Integrate against $\mu$, take expectations and use orthogonality. For $M\ge r+1$ this gives}
\begin{align*}
\E_\theta\left(\left\| \sum_{j=r+1}^{M} \one_{B_j(\theta)}\,\Delta_j^\mu f \right\|_{L^2(\mu)}^2\right)
&= \sum_{j=r+1}^{M} \E_\theta\left(\int_{\D} \one_{B_j(\theta)} |\Delta_j^\mu f|^2\,d\mu\right) \\
&\le \delta(r)^2 \sum_{j=r+1}^{M} \E_\theta(\|\Delta_j^\mu f\|_{L^2(\mu)}^2)
\le \delta(r)^2 \|f\|_{L^2(\mu)}^2.
\end{align*}
Letting $M \to \infty$ via Fatou's lemma proves \eqref{eq:bad-prob}.
\end{proof}
\section{Uniform Boundedness of Truncated Bergman Operators}\label{sec:trunc}

In this section, we show that the smoothly truncated operators $T$ in \eqref{eq:Kab} are bounded from $L^2(\sigma)$ to $L^2(\omega)$ with norm bounded by $C(t_b)$ up to an absolute constant, independent of $a$ and $b$. Throughout the section, we fix $0 < a < b \le 2$, set $t_b = \min\{1, 2^{16} b\}$ and $C_b = C(t_b)$, and assume $C_b < \infty$. We also fix the integer $r \ge 10$ once and for all large enough that
\begin{equation}\label{eq:r}
2\delta(r) \le \frac{1}{2}
\bedit{,}\qquad
(2 + 2\pi)\,2^{-r} \le \frac{c_0}{8}\,2^{-\varepsilon r},
\end{equation}
where $\delta(r)$ is given in \eqref{eq:bad-prob}, $c_0 = 1/8$, and $\varepsilon = 1/8$.

For a fixed angular shift $\theta \in [0, 1)$ and an integer $M \ge 1$, we work with finite good martingale expansions
\[
f = \sum_{i=0}^{M-1} u_i, \qquad g = \sum_{j=0}^{M-1} v_j,
\]
where $u_i := \Delta_i^\sigma f$, $v_j := \Delta_j^\omega g$, $\langle f \rangle_{\D}^\sigma = 0$, $\langle g \rangle_{\D}^\omega = 0$, and $\Delta_J^\sigma f = 0$ and $\Delta_J^\omega g = 0$ \bedit{in $L^2(\sigma)$ and $L^2(\omega)$, respectively,} for every bad cell $J \in \mathcal{D}^\theta$. On each cell $I \in \mathcal{D}^\theta$ of generation $i + 1$, the function $u_i$ takes the constant value
\begin{equation}\label{eq:aI}
a_I := \langle f \rangle_I^\sigma - \langle f \rangle_{\widehat{I}}^\sigma.
\end{equation}
Even when $\sigma(I) = 0$ (in which case $T\one_I = 0$), we retain the definition \eqref{eq:aI} so that telescoping sums along ancestor chains remain exact. On the output side, $\int_J v_j\,d\omega = 0$ \bedit{for $J\in\mathcal D_j^\theta$. If $J$ is bad, then $v_j=0$ $\omega$-almost everywhere on $J$, so its pairing vanishes.}

For an input cell $I \in \mathcal{D}^\theta$ of generation $i + 1$ and an output cell $J \in \mathcal{D}^\theta$ of generation $j \ge i$, we write
\[
s := \ell(I) = 2^{-(i+1)}, \qquad l := \ell(J) = 2^{-j}, \qquad n := j - i - 1 \ge -1,
\]
so that $l = 2^{-n} s$.

We first prove a summation bound for the single-scale averages $U_{\tau_i}$.

\begin{lemma}\label{lem:annular-sum}
Fix an integer $n \ge -1$, and for each $i$ with $0 \le i < M$ and $0 \le i + 1 + n < M$, let $\tau_i \in (0, 6b]$. Then
\begin{equation}\label{eq:annular-sum}
\sum_i \int_{\D} U_{\tau_i} u_i(z)\,|v_{i+1+n}(z)|\,d\omega(z)
\lesssim C_b \|f\|_{L^2(\sigma)} \|g\|_{L^2(\omega)}.
\end{equation}
\end{lemma}

\begin{proof}
Since $\tau_i \le 6b$, we have $\min\{1, 32\tau_i\} \le \min\{1, 192b\} \le t_b$. Using the Cauchy--Schwarz inequality in $z$ and in $i$, followed by Lemma~\ref{lem:av} and Lemma~\ref{lem:mart}, we get
\begin{align*}
\sum_i \int_{\D} U_{\tau_i} u_i(z)\,|v_{i+1+n}(z)|\,d\omega(z)
&\le \sum_i \|U_{\tau_i} u_i\|_{L^2(\omega)} \|v_{i+1+n}\|_{L^2(\omega)} \\
&\le \left(\sum_i \|U_{\tau_i} u_i\|_{L^2(\omega)}^2\right)^{1/2}
\left(\sum_i \|v_{i+1+n}\|_{L^2(\omega)}^2\right)^{1/2} \\
&\lesssim C_b \left(\sum_i \|u_i\|_{L^2(\sigma)}^2\right)^{1/2}
\left(\sum_{j=0}^{M-1} \|v_j\|_{L^2(\omega)}^2\right)^{1/2} \\
&\le C_b \|f\|_{L^2(\sigma)} \|g\|_{L^2(\omega)},
\end{align*}
which proves \eqref{eq:annular-sum}.
\end{proof}

Now consider large generation gaps $n \ge r$. For a good output cell $J$ of generation $j = i + 1 + n$, let $I_n(J)$ be its unique ancestor of generation $i + 1$, and set
\[
D_n := 2^{-\varepsilon n} s, \qquad H_J := \sup_{z \in J} (1 - |z|).
\]
We reserve the integral over $I = I_n(J)$ for the nested sum \bedit{in \eqref{eq:nested-sum}} precisely when
\begin{equation}\label{eq:nested-def}
H_J \le c_0 D_n.
\end{equation}
Define the nonnested input region associated with $J$ at gap $n \ge r$ by
\[
E_{J, n} := \begin{cases}
\D \setminus I_n(J) & \bedit{H_J\le c_0 D_n}, \\
\D & \bedit{H_J>c_0 D_n}.
\end{cases}
\]

\begin{lemma}\label{lem:nonnested-large}
For every good cell $J$ of generation $j = i + 1 + n$ with $n \ge r$:
\begin{enumerate}
\item[(1)] If \eqref{eq:nested-def} holds, then $I = I_n(J)$ is a dyadic Carleson box and
\begin{equation}\label{eq:nested-sep}
d(z, w) \ge D_n
\bedit{,}\qquad
1 - |z| \le c_0\,d(z, w)
\qquad\bedit{\forall (z,w)\in J\times(\D\setminus I)}.
\end{equation}
\item[(2)] The total large-gap nonnested sum satisfies
\begin{multline}\label{eq:large-gap-bound}
\sum_{n=r}^{M-1} \sum_{i=0}^{M-1-n-1} \sum_{\bedit{J\in\mathcal D_{i+1+n}^{\theta,+}}}
\left|\int_J \int_{E_{J, n}} K_{a,b}(z, w) u_i(w)\overline{v_{i+1+n}(z)}\,d\sigma(w)\,d\omega(z)\right| \\
\lesssim C_b \|f\|_{L^2(\sigma)} \|g\|_{L^2(\omega)}.
\end{multline}
\end{enumerate}
\end{lemma}

\begin{proof}
\textit{(1).} Assume that \eqref{eq:nested-def} holds. Then
\[
H_J \le c_0 D_n < s = \ell(I),
\]
so the ancestor cell $I$ must touch $\T$ and is therefore a dyadic Carleson box. Let $z \in J$ and $w \notin I$. Since $I$ is a Carleson box of height $s$, either $1 - |w| > s > D_n$, or $w/|w|$ lies outside the base arc of $I$. In the second case, goodness of $J$ implies
\[
\dist_{\T}(z/|z|, w/|w|) \ge 2^{-\varepsilon n} s = D_n.
\]
Hence $d(z, w) \ge D_n$ in both cases. It follows that
\[
1 - |z| \le H_J \le c_0 D_n \le c_0\,d(z, w),
\]
which proves \eqref{eq:nested-sep}.

\textit{(2).} If \eqref{eq:nested-def} fails, then by \eqref{eq:r} we have
\[
l = 2^{-n} s \le 2^{-r} 2^{\varepsilon r} D_n \le \frac{c_0}{2}\,D_n,
\]
so every $z \in J$ satisfies
\[
1 - |z| \ge H_J - l > c_0 D_n - l \ge \frac{c_0 D_n}{2}.
\]
Thus, in both cases of $E_{J, n}$, every $(z, w) \in J \times E_{J, n}$ satisfies
\[
d(z, w) \ge \frac{c_0 D_n}{2} \ge 4(2 + 2\pi)l,
\]
where the last inequality again uses \eqref{eq:r}.

Choose any reference point $y_J \in J$ and write $j := i + 1 + n$. Since $E_{J, n}$ does not depend on $z \in J$ and $\int_J v_j\,d\omega = 0$, we may subtract $K_{a,b}(y_J, w)$ inside the integral:
\begin{align*}
&\int_J \int_{E_{J, n}} K_{a,b}(z, w) u_i(w)\overline{v_j(z)}\,d\sigma(w)\,d\omega(z) \\
 =& \int_J \int_{E_{J, n}} (K_{a,b}(z, w) - K_{a,b}(y_J, w)) u_i(w)\overline{v_j(z)}\,d\sigma(w)\,d\omega(z).
\end{align*}
By \eqref{eq:ker-osc} of Lemma~\ref{lem:osc-ext},
\[
|K_{a,b}(z, w) - K_{a,b}(y_J, w)| \lesssim \frac{l}{d(z, w)^3}\,\one_{\{d(z, w) \le 4b\}}.
\]
Split $E_{J, n}$ into the inner region $\{d(z, w) \le s\}$ and the dyadic annuli $\{2^{k-1} s < d(z, w) \le 2^k s\}$ for $k \ge 1$.

For $E_{J, n} \cap \{d(z, w) \le s\}$, we use $d(z, w) \ge c_0 D_n / 2$ and
\[
\frac{l s^2}{D_n^3}
= \frac{2^{-n} s^3}{2^{-3\varepsilon n} s^3}
= 2^{-(1 - 3\varepsilon)n}
= 2^{-5n/8}
\]
to obtain
\begin{align*}
\int_{E_{J, n} \cap \{d(z, w) \le s\}} \frac{l}{d(z, w)^3}&\,\one_{\{d(z, w) \le 4b\}} |u_i(w)|\,d\sigma(w) \\
&\lesssim \frac{l}{D_n^3} \int_{\{d(z, w) \le \min\{s, 4b\}\}} |u_i(w)|\,d\sigma(w) \\
&\le \frac{l s^2}{D_n^3}\,U_{\min\{s, 4b\}} u_i(z)
= 2^{-5n/8}\,U_{\min\{s, 4b\}} u_i(z).
\end{align*}
For $E_{J, n} \cap \{2^{k-1} s < d(z, w) \le 2^k s\}$ ($k \ge 1$), set $\tau_{i, k} := \min\{2^k s, 4b\}$. Then
\begin{align*}
\frac{l}{d(z, w)^3}\,\one_{\{d(z, w) \le 4b\}}
&\le \frac{8l}{(2^k s)^3}\,\one_{\{d(z, w) \le \tau_{i, k}\}} \\
&\le 8\,\frac{l}{2^k s}\,\tau_{i, k}^{-2}\one_{\{d(z, w) \le \tau_{i, k}\}}
= 8 \cdot 2^{-n - k} \tau_{i, k}^{-2}\one_{\{d(z, w) \le \tau_{i, k}\}}.
\end{align*}
Integrating against $|u_i(w)|\,d\sigma(w)$ over this annulus yields at most $8 \cdot 2^{-n - k} U_{\tau_{i, k}} u_i(z)$.

Since the cells $J$ of generation $i + 1 + n$ are pairwise disjoint, \bedit{we multiply by $|v_{i+1+n}(z)|$, integrate over $\D$, and apply Lemma~\ref{lem:annular-sum} for each fixed $n$ and $k$. Up to an absolute factor, this bounds the left-hand side of \eqref{eq:large-gap-bound} by}
\[
C_b \|f\|_{L^2(\sigma)} \|g\|_{L^2(\omega)}
\left(\sum_{n=r}^{\infty} 2^{-5n/8} + \sum_{n=r}^{\infty} \sum_{k=1}^{\infty} 2^{-n - k}\right)
\lesssim C_b \|f\|_{L^2(\sigma)} \|g\|_{L^2(\omega)},
\]
which completes the proof.
\end{proof}

Next, we handle the short generation gaps $-1 \le n < r$, where $l = 2^{-n} s \le 2s$.

\begin{lemma}\label{lem:nonnested-short}
For each fixed integer $n$ with $-1 \le n < r$,
\begin{equation}\label{eq:short-gap-bound}
\sum_{\substack{0 \le i < M \\ 0 \le i + 1 + n < M}}
|\langle T u_i, v_{i+1+n} \rangle_{L^2(\omega)}|
\lesssim C_b \|f\|_{L^2(\sigma)} \|g\|_{L^2(\omega)}.
\end{equation}
\end{lemma}

\begin{proof}
Fix $n \in \{-1, 0, \dots, r - 1\}$. Call a pair of cells $(I, J)$ with $\bedit{\kappa(I)} = i + 1$ and $\bedit{\kappa(J)} = i + 1 + n$ close if
\[
\inf_{(z, w) \in J \times I} d(z, w) \le s.
\]
We split $\langle T u_i, v_{i+1+n} \rangle_{L^2(\omega)}$ into three parts.

Consider close pairs $(I, J)$ where $I$ is a dyadic Carleson box and $J$ is good. By \eqref{eq:scale-change} of Lemma~\ref{lem:disc-geom}, every $z \in J$ satisfies $1 - |z| \le s + l \le 3s$ and its angular distance to the center of the base arc of $I$ is at most
\[
\frac{s}{2} + s + l \le \frac{7s}{2}.
\]
Hence $J \subset 16I$. Let $E_I$ be the union of all good cells $J$ of generation $i + 1 + n$ that are close to $I$. For a fixed $I$, the contribution of these pairs is
\[
a_I \int_{E_I} T\one_I\,\overline{v_{i+1+n}}\,d\omega.
\]
At a fixed generation $i + 1$, the base centers of dyadic Carleson boxes $I$ are spaced by $s$, and every $I$ with $z \in E_I$ has its base center within $7s/2$ of $z/|z|$. Thus each point $z \in \D$ belongs to at most $8$ sets $E_I$ at generation $i + 1$.

Let $i(I) := \bedit{\kappa(I)} - 1$. Applying the Cauchy--Schwarz inequality, Lemma~\ref{lem:trunc-test} and Lemma~\ref{lem:mart}, we have
\begin{align*}
\sum_I \left|a_I \int_{E_I} T\one_I\,\overline{v_{i(I)+1+n}}\,d\omega\right|
&\le \left(\sum_I |a_I|^2 \|\one_{16I} T\one_I\|_{L^2(\omega)}^2\right)^{1/2}
\left(\sum_I \|\one_{E_I} v_{i(I)+1+n}\|_{L^2(\omega)}^2\right)^{1/2} \\
&\lesssim C_b \left(\sum_I |a_I|^2 \sigma(I)\right)^{1/2}
\left(8 \sum_{j=0}^{M-1} \|v_j\|_{L^2(\omega)}^2\right)^{1/2} \\
&\lesssim C_b \|f\|_{L^2(\sigma)} \|g\|_{L^2(\omega)}.
\end{align*}

Consider close pairs $(I, J)$ where $I$ is not a dyadic Carleson box. Since $I$ does not touch $\T$, we have $1 - |w| \ge s$ for all $w \in I$. By \eqref{eq:scale-change} and closeness, every $(z, w) \in J \times I$ satisfies
\[
s \le d(z, w) \le s + s + l = 2s + l \le 4s.
\]
Put $\tau_i := \min\{5s, 2b\}$. For $J \times I$, the kernel satisfies
\[
|K_{a,b}(z, w)|
\le s^{-2} \one_{\{d(z, w) \le \tau_i\}}
\le 25\,\tau_i^{-2} \one_{\{d(z, w) \le \tau_i\}}.
\]
\textcolor{black}{For fixed $J$ and $z\in J$, sum over the close generation-$(i+1)$ cells $I$ that do not touch $\T$. They are disjoint, hence
\begin{align*}
 \sum_I\int_I|K_{a,b}(z,w)u_i(w)|\,d\sigma(w)
 &\le 25\tau_i^{-2}\int_{\{d(z,w)\le\tau_i\}}|u_i(w)|\,d\sigma(w)\\
 &=25\,U_{\tau_i}u_i(z).
\end{align*}
Multiply by $|v_{i+1+n}(z)|$ and integrate over the disjoint cells $J$ of this generation. Since $\tau_i\le2b$, Lemma~\ref{lem:annular-sum} bounds the sum over $i$ by a constant times $C_b\|f\|_{L^2(\sigma)}\|g\|_{L^2(\omega)}$.}

For each good cell $J$ of generation $i + 1 + n$, let $\bedit{\Omega_J}$ be the union of all generation-$(i+1)$ cells $I$ that are not close to $J$. Fix a reference point $y_J \in J$. Then
\[
d(z, w) > s ,\qquad d(y_J, w) > s
\]
for all $z \in J$ and $w \in \bedit{\Omega_J}$. Since $\int_J v_{i+1+n}\,d\omega = 0$, we may subtract $K_{a,b}(y_J, w)$:
\begin{align*}
&\int_J \int_{\bedit{\Omega_J}} K_{a,b}(z, w) u_i(w)\overline{v_{i+1+n}(z)}\,d\sigma(w)\,d\omega(z) \\
&\qquad = \int_J \int_{\bedit{\Omega_J}} (K_{a,b}(z, w) - K_{a,b}(y_J, w)) u_i(w)\overline{v_{i+1+n}(z)}\,d\sigma(w)\,d\omega(z).
\end{align*}
For $\bedit{\Omega_J} \cap \{s < d(z, w) \le 128s\}$, both $|K_{a,b}(z, w)|$ and $|K_{a,b}(y_J, w)|$ are at most $s^{-2}$. If either kernel is nonzero, then $\min\{d(z, w), d(y_J, w)\} \le 2b$, which implies $s < 2b$. By \eqref{eq:scale-change},
\[
|d(z, w) - d(y_J, w)| \le l \le 2s,
\]
and hence $d(z, w) \le 2b + 2s \le 6b$. Setting $\tau_i := \min\{128s, 6b\}$, we obtain
\[
\int_{\bedit{\Omega_J} \cap \{s < d(z, w) \le 128s\}} |K_{a,b}(z, w) - K_{a,b}(y_J, w)|\,|u_i(w)|\,d\sigma(w)
\le 2 \cdot 128^2\,U_{\tau_i} u_i(z).
\]
For $\bedit{\Omega_J} \cap \{d(z, w) > 128s\}$, we have
\[
(2 + 2\pi)l \le 2(2 + 2\pi)s < 32s < \frac{d(z, w)}{4}.
\]
\textcolor{black}{For $k\ge1$, put $R_{i,k}=128\cdot 2^ks$ and $\tau_{i,k}=\min\{R_{i,k},4b\}$. Recall that $s=2^{-(i+1)}$. On the annulus $R_{i,k}/2<d(z,w)\le R_{i,k}$, \eqref{eq:ker-osc} yields
\begin{align*}
 &\int_{\bedit{\Omega_J}\cap\{R_{i,k}/2<d(z,w)\le R_{i,k}\}}
 |K_{a,b}(z,w)-K_{a,b}(y_J,w)|\,|u_i(w)|\,d\sigma(w)\\
\lesssim&\frac{l}{R_{i,k}^{3}}
       \int_{\{d(z,w)\le\tau_{i,k}\}}|u_i(w)|\,d\sigma(w)
 \le\frac{l}{R_{i,k}}U_{\tau_{i,k}}u_i(z).
\end{align*}
Here $l/R_{i,k}\le 2^{-k}/64$ since $l\le2s$. For fixed $n,k$, integrate against $|v_{i+1+n}|$ over the disjoint output cells and apply Lemma~\ref{lem:annular-sum} in $i$, using $\tau_{i,k}\le4b$. The bound is a constant times
$2^{-k}C_b\|f\|_{L^2(\sigma)}\|g\|_{L^2(\omega)}$.
Summing in $k$ and applying the same lemma at scale $\min\{128s,6b\}$ for the preceding region completes the estimate of the far part. Together the three parts give \eqref{eq:short-gap-bound}.}
\end{proof}

It remains to estimate the pairs reserved in \eqref{eq:nested-def}. Fix a good output cell $J$ of side length $l$. For its ancestor $I$ of side length $s$, condition \eqref{eq:nested-def} reads
\[
H_J \le c_0 l^\varepsilon s^{1 - \varepsilon}.
\]
Because the right-hand side increases with $s$, the eligible ancestors $I$ with $\bedit{\kappa(J)} - \bedit{\kappa(I)} \ge r$ form a contiguous chain starting at generation $1$. Omitting cells $J$ for which this chain is empty, let $B(J)$ denote the smallest dyadic Carleson box in the chain. \bedit{Summing over good $J$ with $\kappa(J)<M$ for which $B(J)$ exists, we obtain the nested contribution}
\begin{equation}\label{eq:nested-sum}
\mathcal{N}(f, g) := \sum_J \sum_{\D \supsetneq I \supseteq B(J)} a_I \langle T\one_I, \Delta_J^\omega g \rangle_{L^2(\omega)}.
\end{equation}

To estimate $\mathcal{N}(f, g)$, we construct a family $\mathcal{F}$ of stopping Carleson boxes. Define the maximal-square function
\[
H(x) := \sup_{0 \le k \le M} |E_k^\sigma f(x)| + \left(\sum_{i=0}^{M-1} |\Delta_i^\sigma f(x)|^2\right)^{1/2}, \qquad x \in \D.
\]
For every dyadic Carleson box $I \in \mathcal{D}^\theta$ of generation at most $M$, put $\alpha_I := \inf_{x \in I} H(x)$. We build $\mathcal{F}$ inductively: place $\D \in \mathcal{F}$; given $F \in \mathcal{F}$, take its stopping children to be all maximal proper dyadic Carleson subboxes $G \subsetneq F$ (down to generation $M$) satisfying $\alpha_G > 2\alpha_F$. These stopping children are pairwise disjoint. For every dyadic Carleson box $I$ of generation at most $M$, let $\pi I \in \mathcal{F}$ be the smallest stopping box containing $I$; for $G \in \mathcal{F} \setminus \{\D\}$, let $F(G) \in \mathcal{F}$ denote its stopping parent (so $\pi\widehat{G} = F(G)$).

\begin{lemma}\label{lem:stopping-chain}
The stopping family $\mathcal{F}$ satisfies the following properties:
\begin{enumerate}
\item[(1)] Carleson packing:
\begin{equation}\label{eq:stop-L2}
\sum_{F \in \mathcal{F}} \alpha_F^2 \sigma(F) \le 12\|f\|_{L^2(\sigma)}^2.
\end{equation}
\item[(2)] Average and pointwise difference bounds: for every dyadic Carleson box $I$ of generation at most $M$ with $\pi I = F$,
\begin{equation}\label{eq:avstop}
|\langle f \rangle_I^\sigma| \le \alpha_I \le 2\alpha_F,
\end{equation}
and for every $F \in \mathcal{F}$ and every $x \in \D$ (including points charged only by $\omega$),
\begin{equation}\label{eq:pointwise-aI}
\sum_{\substack{I \ne \D \\ \pi I = F}} |a_I|^2 \one_I(x) \le 4\alpha_F^2 \one_F(x),
\end{equation}
where the sum runs over nonroot dyadic Carleson boxes up to generation $M$.
\item[(3)] Telescoping chain identity: for every good cell $J$ with $B := B(J)$ and $F_J := \pi B$,
\begin{equation}\label{eq:chain-id}
\sum_{\D \supsetneq I \supseteq B} a_I T\one_I
= \langle f \rangle_B^\sigma T\one_{F_J}
+ \sum_{\substack{G \in \mathcal{F},\; G \ne \D \\ G \supseteq B}} \langle f \rangle_{\widehat{G}}^\sigma T\one_{F(G) \setminus G}
- \sum_{\D \supsetneq I \supseteq B} a_I T\one_{\pi I \setminus I}.
\end{equation}
\end{enumerate}
\end{lemma}

\begin{proof}
\textit{(1).} Fix any point $x \in \D$. Along the nested chain of stopping boxes $F \in \mathcal{F}$ containing $x$, the values $\alpha_F$ increase by at least a factor of $2$ at each step and never exceed $H(x)$. Hence
\[
\sum_{F \in \mathcal{F}} \alpha_F^2 \one_F(x)
\le H(x)^2 \sum_{k=0}^{\infty} 4^{-k}
= \frac{4}{3}\,H(x)^2.
\]
By Lemma~\ref{lem:mart},
\[
\|H\|_{L^2(\sigma)} \le 2\|f\|_{L^2(\sigma)} + \|f\|_{L^2(\sigma)} = 3\|f\|_{L^2(\sigma)}.
\]
Integrating the pointwise bound against $d\sigma$ therefore gives
\[
\sum_{F \in \mathcal{F}} \alpha_F^2 \sigma(F) \le \frac{4}{3}\,\|H\|_{L^2(\sigma)}^2 \le 12\|f\|_{L^2(\sigma)}^2,
\]
which proves \eqref{eq:stop-L2}.

\textit{(2).} Suppose $\pi I = F$. Then $I$ is not contained in any stopping child of $F$, so $\alpha_I \le 2\alpha_F$. Also, since $E_{\bedit{\kappa(I)}}^\sigma f$ takes the constant value $\langle f \rangle_I^\sigma$ on $I$, we have
\[
|\langle f \rangle_I^\sigma| \le \inf_{x \in I} H(x) = \alpha_I \le 2\alpha_F,
\]
which proves \eqref{eq:avstop}.

To prove \eqref{eq:pointwise-aI}, fix $x \in \D$ where the left-hand side is positive, and let $I_0$ be the smallest dyadic Carleson box in the sum containing $x$. Along the chain $\D \supsetneq I \supseteq I_0$, each martingale difference $\Delta_{\bedit{\kappa(I)}-1}^\sigma f$ is constant on $I_0$ and equals $a_I$ there. Therefore, for every $y \in I_0$,
\[
\sum_{\substack{I \ne \D \\ \pi I = F}} |a_I|^2 \one_I(x)
= \sum_{\substack{\D \supsetneq I \supseteq I_0 \\ \pi I = F}} |\Delta_{\bedit{\kappa(I)}-1}^\sigma f(y)|^2
\le H(y)^2.
\]
Taking the infimum over $y \in I_0$ and applying \eqref{eq:avstop} gives $\alpha_{I_0}^2 \le 4\alpha_F^2$. This proves \eqref{eq:pointwise-aI}.

\textit{(3).} Let $\one_I = \one_{\pi I} - \one_{\pi I \setminus I}$, so that
\[
\sum_{\D \supsetneq I \supseteq B} a_I T\one_I
= \sum_{\D \supsetneq I \supseteq B} a_I T\one_{\pi I}
- \sum_{\D \supsetneq I \supseteq B} a_I T\one_{\pi I \setminus I}.
\]
Substituting $a_I = \langle f \rangle_I^\sigma - \langle f \rangle_{\widehat{I}}^\sigma$ from \eqref{eq:aI} and telescoping the first sum (using $\langle f \rangle_{\D}^\sigma = 0$), we get
\[
\sum_{\D \supsetneq I \supseteq B} a_I T\one_{\pi I}
= \langle f \rangle_B^\sigma T\one_{\pi B}
+ \sum_{\D \supsetneq I \supseteq B} \langle f \rangle_{\widehat{I}}^\sigma (T\one_{\pi\widehat{I}} - T\one_{\pi I}).
\]
For each nonroot box $I$, we have $\pi\widehat{I} = \pi I$ unless $I \in \mathcal{F}$. When $I \in \mathcal{F}$, we have $\pi\widehat{I} = F(I)$ and $\pi I = I$, so
\[
T\one_{\pi\widehat{I}} - T\one_{\pi I} = T\one_{F(I) \setminus I}.
\]
Putting this into the sum gives \eqref{eq:chain-id}.
\end{proof}

\begin{lemma}\label{lem:nested-sum}
For the finite good expansions fixed at the start of Section~\ref{sec:trunc}, the nested form in \eqref{eq:nested-sum} satisfies
\begin{equation}\label{eq:nested-bound}
 |\mathcal N(f,g)|\lesssim C_b\,\|f\|_{L^2(\sigma)}\|g\|_{L^2(\omega)}.
\end{equation}
The implicit constant is independent of $M$, $\theta$, $a$, $b$, $\sigma$ and $\omega$.
\end{lemma}

\begin{proof}
Apply Lemma~\ref{lem:stopping-chain} with $B=B(J)$, pair \eqref{eq:chain-id} with $\Delta_J^\omega g$ and sum in $J$. We estimate the first term using orthogonality across all generations. For the two exterior terms we first fix the generation gap.
For $F_J=F$ the pairing of $T\one_F$ with $\Delta_J^\omega g$ is unchanged if we replace $T\one_F$ by $\Delta_J^\omega(\one_F T\one_F)$. The cell projections are orthogonal by Lemma~\ref{lem:mart}. Thus \eqref{eq:trunc-test} gives
\[
 \sum_{J:F_J=F}\|\Delta_J^\omega(\one_F T\one_F)\|_{L^2(\omega)}^2
 \le\|\one_F T\one_F\|_{L^2(\omega)}^2
 \lesssim C_b^2\sigma(F).
\]
Use $|\langle f\rangle_{B(J)}^\sigma|\le 2\alpha_{F_J}$ from \eqref{eq:avstop}, followed by Cauchy--Schwarz in $J$ and \eqref{eq:stop-L2}. We obtain
\begin{align*}
 &\left|\sum_J\langle f\rangle_{B(J)}^\sigma
              \langle T\one_{F_J},\Delta_J^\omega g\rangle_{L^2(\omega)}\right|\\
\lesssim & C_b
 \left(\sum_{F\in\mathcal F}\alpha_F^2\sigma(F)\right)^{1/2}
 \left(\sum_J\|\Delta_J^\omega g\|_{L^2(\omega)}^2\right)^{1/2}
 \lesssim C_b\|f\|_{L^2(\sigma)}\|g\|_{L^2(\omega)} .
\end{align*}

Both remaining terms consist of pairings of $c_I T\one_{F\setminus I}$ with $\Delta_J^\omega g$ for $I\supseteq B(J)$. In the second term of \eqref{eq:chain-id} take $I=G\in\mathcal F\setminus\{\D\}$, $F=F(G)$ and $c_I=\langle f\rangle_{\widehat G}^\sigma$. In the last term take $I$ to be a nonroot dyadic Carleson box, $F=\pi I$ and $c_I=a_I$. In each case write $I\mapsto F$ for this assignment, and restrict to $\bedit{\kappa(I)}\le M$. We claim that, for every $F$ and every $x\in\D$,
\begin{equation}\label{eq:assigned-coeff}
 \sum_{I\mapsto F}|c_I|^2\one_I(x)\le 4\alpha_F^2\one_F(x).
\end{equation}
In the first case the stopping children $G$ of $F$ are disjoint and $\pi\widehat G=F$, so \eqref{eq:avstop} gives the claim. In the second case this is \eqref{eq:pointwise-aI}. Integrating against $\sigma$, summing over $F$ and using \eqref{eq:stop-L2} yields
\begin{equation}\label{eq:assigned-mass}
 \sum_I |c_I|^2\sigma(I)\le4\sum_{F\in\mathcal F}\alpha_F^2\sigma(F)
 \lesssim\|f\|_{L^2(\sigma)}^2.
\end{equation}
We will also use \eqref{eq:assigned-coeff} against $\omega$, which is why its pointwise formulation matters.

Consider either assignment separately. Fix $n=\bedit{\kappa(J)}-\bedit{\kappa(I)}\ge r$. For this pair put $s=\ell(I)$, $l=\ell(J)$ and $D_n=2^{-\varepsilon n}s$. The separation in \eqref{eq:nested-sep} holds on $J\times(F\setminus I)$, and \eqref{eq:r} gives $(2+2\pi)l\le D_n/4$. If $F=I$ the pairing vanishes. Otherwise Lemma~\ref{lem:osc-ext} and $l/D_n=2^{-7n/8}$ give, for every $z\in J$,
\[
 \osc_J(T\one_{F\setminus I})
 \lesssim 2^{-7n/8}
 \bigl(|T\one_F(z)|+|T\one_I(z)|+B_F(z)\bigr).
\]
As $\int_J\Delta_J^\omega g\,d\omega=0$, we may subtract the value of $T\one_{F\setminus I}$ at any point of $J$. After taking absolute values we integrate the preceding pointwise bound against $|\Delta_J^\omega g|$ on $J$.

Let $\sum_{I,J}^{(n)}$ denote the sum over the eligible pairs at this gap. Each $J$ has at most one such $I$, and the cells $J$ paired with a fixed $I$ are disjoint subsets of $I$. Consequently, Cauchy--Schwarz in the integrals and the sum of pairs, followed by orthogonality, gives
\begin{equation}\label{eq:exterior-gap}
\begin{aligned}
 &\sum_{I,J}^{(n)} |c_I|\,
 \big|\langle T\one_{F\setminus I},\Delta_J^\omega g\rangle_{L^2(\omega)}\big|\\
\lesssim& 2^{-7n/8}\|g\|_{L^2(\omega)}
 \left[\sum_I |c_I|^2
    \int_I \bigl(|T\one_F|^2+|T\one_I|^2+B_F^2\bigr)\,d\omega\right]^{1/2}.
\end{aligned}
\end{equation}
Here $F$ in each summand is determined by $I$. For the term involving $T\one_I$, \eqref{eq:trunc-test} and \eqref{eq:assigned-mass} give
\[
 \sum_I |c_I|^2\int_I |T\one_I|^2\,d\omega
 \lesssim C_b^2\sum_I |c_I|^2\sigma(I)
 \lesssim C_b^2\|f\|_{L^2(\sigma)}^2.
\]
For the other terms group by $F$ and apply \eqref{eq:assigned-coeff}, \eqref{eq:trunc-test} and \eqref{eq:BF-single}:
\begin{align*}
 \sum_{F\in\mathcal F}\sum_{I\mapsto F}|c_I|^2
          \int_I (|T\one_F|^2+B_F^2)\,d\omega 
 &\le4\sum_{F\in\mathcal F}\alpha_F^2
         \int_F (|T\one_F|^2+B_F^2)\,d\omega\\
 &\lesssim C_b^2\sum_{F\in\mathcal F}\alpha_F^2\sigma(F)
 \lesssim C_b^2\|f\|_{L^2(\sigma)}^2 .
\end{align*}
Thus \eqref{eq:exterior-gap} is bounded by a constant times
$2^{-7n/8}C_b\|f\|_{L^2(\sigma)}\|g\|_{L^2(\omega)}$ for each assignment. Summing over $n\ge r$ and adding \bedit{the bound for the first term of \eqref{eq:chain-id}} proves \eqref{eq:nested-bound}.
\end{proof}

We now combine the lemmas above to prove the uniform bound for $T$.

\begin{theorem}\label{thm:uniform-trunc}
For $0 < a < b \le 2$, let $T$ be the truncated operator defined in \eqref{eq:Kab}, and let $t_b = \min\{1, 2^{16} b\}$. Then
\begin{equation}\label{eq:T-unif}
\|T\|_{L^2(\sigma) \to L^2(\omega)} \lesssim C(t_b),
\end{equation}
with an absolute implicit constant independent of $a$, $b$, $\sigma$, and $\omega$.
\end{theorem}

\begin{proof}
Let $C_b := C(t_b)$. If $C_b = \infty$, then \eqref{eq:T-unif} holds trivially, so assume $C_b < \infty$. Set $N := \|T\|_{L^2(\sigma) \to L^2(\omega)}$. Since $|K_{a,b}(z, w)| \le a^{-2}$ for all $z, w \in \D$, the Cauchy--Schwarz inequality gives
\begin{align*}
\|Tf\|_{L^2(\omega)}^2
&= \int_{\D} \left|\int_{\D} K_{a,b}(z, w) f(w)\,d\sigma(w)\right|^2 d\omega(z) \\
&\le \int_{\D} \left(\int_{\D} |K_{a,b}(z, w)|^2\,d\sigma(w)\right) \|f\|_{L^2(\sigma)}^2\,d\omega(z) \\
&\le a^{-4} \sigma(\D)\omega(\D) \|f\|_{L^2(\sigma)}^2.
\end{align*}
Thus
\[
N \le \|K_{a,b}\|_{L^2(\omega \times \sigma)} \le a^{-2}\sqrt{\sigma(\D)\omega(\D)} < \infty.
\]

Fix arbitrary functions $f \in L^2(\sigma)$ and $g \in L^2(\omega)$. For a random shift $\theta \in [0, 1)$, \bedit{write $f_+$ and $g_+$ for the good components, including their constant terms. Thus}
\[
\bedit{f_+} := f - \bedit{\Pi_-^\sigma} f,
\qquad
\bedit{g_+} := g - \bedit{\Pi_-^\omega} g.
\]
By Lemma~\ref{lem:bad},
\[
\|\bedit{f_+}\|_{L^2(\sigma)} \le \|f\|_{L^2(\sigma)}
\bedit{,}\qquad
\|\bedit{g_+}\|_{L^2(\omega)} \le \|g\|_{L^2(\omega)}.
\]
Writing $f = \bedit{f_+} + \bedit{\Pi_-^\sigma} f$ and $g = \bedit{g_+} + \bedit{\Pi_-^\omega} g$, we obtain
\begin{align*}
\langle Tf, g \rangle_{L^2(\omega)} - \langle T \bedit{f_+}, \bedit{g_+} \rangle_{L^2(\omega)}
&= \langle T(f - \bedit{f_+}), g \rangle_{L^2(\omega)}
   + \langle T \bedit{f_+}, g - \bedit{g_+} \rangle_{L^2(\omega)} \\
&= \langle T \bedit{\Pi_-^\sigma} f, g \rangle_{L^2(\omega)}
   + \langle T \bedit{f_+}, \bedit{\Pi_-^\omega} g \rangle_{L^2(\omega)}.
\end{align*}
Taking the expectation $\E_\theta$ over $\theta \in [0, 1)$ and applying the Cauchy--Schwarz inequality in $L^2(\omega)$ and in $\theta$ yield
\begin{align*}
\bigl|\langle Tf, g \rangle_{L^2(\omega)} - \E_\theta \langle T \bedit{f_+}, \bedit{g_+} \rangle_{L^2(\omega)}\bigr|
&\le \E_\theta \bigl|\langle T \bedit{\Pi_-^\sigma} f, g \rangle_{L^2(\omega)}\bigr|
     + \E_\theta \bigl|\langle T \bedit{f_+}, \bedit{\Pi_-^\omega} g \rangle_{L^2(\omega)}\bigr| \\
&\le N\|g\|_{L^2(\omega)} \E_\theta \|\bedit{\Pi_-^\sigma} f\|_{L^2(\sigma)}
     + N\|f\|_{L^2(\sigma)} \E_\theta \|\bedit{\Pi_-^\omega} g\|_{L^2(\omega)} \\
&\le N\|g\|_{L^2(\omega)} \bigl(\E_\theta \|\bedit{\Pi_-^\sigma} f\|_{L^2(\sigma)}^2\bigr)^{1/2} \\
&\quad + N\|f\|_{L^2(\sigma)} \bigl(\E_\theta \|\bedit{\Pi_-^\omega} g\|_{L^2(\omega)}^2\bigr)^{1/2}.
\end{align*}
Using \eqref{eq:bad-prob} together with $2\delta(r) \le 1/2$ from \eqref{eq:r}, we get
\[
\bigl|\langle Tf, g \rangle_{L^2(\omega)} - \E_\theta \langle T \bedit{f_+}, \bedit{g_+} \rangle_{L^2(\omega)}\bigr|
\le 2\delta(r) N \|f\|_{L^2(\sigma)} \|g\|_{L^2(\omega)}
\le \frac{1}{2} N \|f\|_{L^2(\sigma)} \|g\|_{L^2(\omega)}.
\]
By the triangle inequality, it follows that
\begin{equation}\label{eq:good-reduce}
|\langle Tf, g \rangle_{L^2(\omega)}|
\le \E_\theta |\langle T \bedit{f_+}, \bedit{g_+} \rangle_{L^2(\omega)}|
+ \frac{1}{2} N \|f\|_{L^2(\sigma)} \|g\|_{L^2(\omega)}.
\end{equation}

Now fix $\theta \in [0, 1)$ and an integer $M \ge 1$, and set
\[
\widetilde{f}_M := E_M^\sigma \bedit{f_+} - \langle \bedit{f_+} \rangle_{\D}^\sigma \one_{\D},
\qquad
\widetilde{g}_M := E_M^\omega \bedit{g_+} - \langle \bedit{g_+} \rangle_{\D}^\omega \one_{\D}.
\]
Then we can split the truncated pairing as
\begin{align*}
\langle T(E_M^\sigma \bedit{f_+}), E_M^\omega \bedit{g_+} \rangle_{L^2(\omega)}
&= \langle T(\langle \bedit{f_+} \rangle_{\D}^\sigma \one_{\D}), E_M^\omega \bedit{g_+} \rangle_{L^2(\omega)} \\
&\quad + \langle T \widetilde{f}_M, \langle \bedit{g_+} \rangle_{\D}^\omega \one_{\D} \rangle_{L^2(\omega)}
   + \langle T \widetilde{f}_M, \widetilde{g}_M \rangle_{L^2(\omega)}.
\end{align*}
By the Cauchy--Schwarz inequality and Lemma~\ref{lem:bad},
\[
|\langle \bedit{f_+} \rangle_{\D}^\sigma|\sqrt{\sigma(\D)} \le \|\bedit{f_+}\|_{L^2(\sigma)} \le \|f\|_{L^2(\sigma)},
\qquad
\|E_M^\omega \bedit{g_+}\|_{L^2(\omega)} \le \|\bedit{g_+}\|_{L^2(\omega)} \le \|g\|_{L^2(\omega)}.
\]
Applying Lemma~\ref{lem:trunc-test} with $Q = \D$ gives $$\|T\one_{\D}\|_{L^2(\omega)} \lesssim C_b \sqrt{\sigma(\D)},$$ 
 and hence
\begin{align*}
\bigl|\langle T(\langle \bedit{f_+} \rangle_{\D}^\sigma \one_{\D}), E_M^\omega \bedit{g_+} \rangle_{L^2(\omega)}\bigr|
&\le |\langle \bedit{f_+} \rangle_{\D}^\sigma|\,\|T\one_{\D}\|_{L^2(\omega)} \|E_M^\omega \bedit{g_+}\|_{L^2(\omega)} \\
&\lesssim C_b \|f\|_{L^2(\sigma)} \|g\|_{L^2(\omega)}.
\end{align*}
Similarly, since $$\|\widetilde{f}_M\|_{L^2(\sigma)} \le \|E_M^\sigma \bedit{f_+}\|_{L^2(\sigma)} \le \|f\|_{L^2(\sigma)}$$ and $$|\langle \bedit{g_+} \rangle_{\D}^\omega|\sqrt{\omega(\D)} \le \|g\|_{L^2(\omega)},$$
  the dual estimate $\|T^*\one_{\D}\|_{L^2(\sigma)} \lesssim C_b \sqrt{\omega(\D)}$ gives
\begin{align*}
\bigl|\langle T \widetilde{f}_M, \langle \bedit{g_+} \rangle_{\D}^\omega \one_{\D} \rangle_{L^2(\omega)}\bigr|
&= |\langle \bedit{g_+} \rangle_{\D}^\omega|\,\bigl|\langle \widetilde{f}_M, T^*\one_{\D} \rangle_{L^2(\sigma)}\bigr| \\
&\le |\langle \bedit{g_+} \rangle_{\D}^\omega|\,\|\widetilde{f}_M\|_{L^2(\sigma)} \|T^*\one_{\D}\|_{L^2(\sigma)} \\
&\lesssim C_b \|f\|_{L^2(\sigma)} \|g\|_{L^2(\omega)}.
\end{align*}

\textcolor{black}{For this paragraph let $u_i=\Delta_i^\sigma\widetilde f_M$ and $v_j=\Delta_j^\omega\widetilde g_M$ for $0\le i,j<M$. The projections onto the bad cells vanish in the corresponding $L^2$ spaces by orthogonality, and both root averages vanish. Hence the preceding lemmas apply to these two finite expansions, whose norms are bounded by $\|f\|_{L^2(\sigma)}$ and $\|g\|_{L^2(\omega)}$. We have
\[
\langle T\widetilde{f}_M, \widetilde{g}_M \rangle_{L^2(\omega)}
= \sum_{0 \le i \le j \le M-1} \langle T u_i, v_j \rangle_{L^2(\omega)}
  + \sum_{0 \le j < i \le M-1} \langle T u_i, v_j \rangle_{L^2(\omega)}.
\]
In the upper triangle put $n=j-i-1$. The $r+1$ gaps $-1\le n<r$ are controlled by \eqref{eq:short-gap-bound}. For $n\ge r$, integration over $E_{J,n}$ gives the terms in \eqref{eq:large-gap-bound}. The complementary region occurs exactly when \eqref{eq:nested-def} holds. There $u_i=a_{I_n(J)}$, and $\one_J v_j=\Delta_J^\omega\widetilde g_M$. Collecting the eligible ancestors gives exactly $\mathcal N(\widetilde f_M,\widetilde g_M)$ in \eqref{eq:nested-sum}. Since $r$ is fixed, Lemmas~\ref{lem:nonnested-short}, \ref{lem:nonnested-large} and \ref{lem:nested-sum} together imply}
\[
\left|\sum_{0 \le i \le j \le M-1} \langle T u_i, v_j \rangle_{L^2(\omega)}\right|
\lesssim C_b \|f\|_{L^2(\sigma)} \|g\|_{L^2(\omega)}.
\]
For the strictly lower-triangular sum $j < i$, we use
\[
\langle T u_i, v_j \rangle_{L^2(\omega)} = \overline{\langle T^* v_j, u_i \rangle_{L^2(\sigma)}}.
\]
Since $\overline{K(z, w)} = K(w, z)$, $\rho(z, w) = \rho(w, z)$, and $\chi$ is real-valued, we have $\overline{K_{a,b}(z, w)} = K_{a,b}(w, z)$. Thus $T^*$ has the same kernel $K_{a,b}$ with $\sigma$ and $\omega$ interchanged. \bedit{Since $j<i$, the new gap $i-j-1$ starts at $0$.} Applying the same three lemmas with $\sigma$ and $\omega$ swapped gives
\[
\left|\sum_{0 \le j < i \le M-1} \langle T u_i, v_j \rangle_{L^2(\omega)}\right|
= \left|\sum_{0 \le j < i \le M-1} \langle T^* v_j, u_i \rangle_{L^2(\sigma)}\right|
\lesssim C_b \|f\|_{L^2(\sigma)} \|g\|_{L^2(\omega)}.
\]

Putting the three parts together, we find an absolute constant $C > 0$ independent of $M$ and $\theta$ such that
\[
\bigl|\langle T(E_M^\sigma \bedit{f_+}), E_M^\omega \bedit{g_+} \rangle_{L^2(\omega)}\bigr|
\le C C_b \|f\|_{L^2(\sigma)} \|g\|_{L^2(\omega)}.
\]
By Lemma~\ref{lem:mart}, $E_M^\sigma \bedit{f_+} \to \bedit{f_+}$ in $L^2(\sigma)$ and $E_M^\omega \bedit{g_+} \to \bedit{g_+}$ in $L^2(\omega)$ as $M \to \infty$. Since $T : L^2(\sigma) \to L^2(\omega)$ is bounded, letting $M \to \infty$ gives
\[
|\langle T \bedit{f_+}, \bedit{g_+} \rangle_{L^2(\omega)}|
= \lim_{M \to \infty} \bigl|\langle T(E_M^\sigma \bedit{f_+}), E_M^\omega \bedit{g_+} \rangle_{L^2(\omega)}\bigr|
\le C C_b \|f\|_{L^2(\sigma)} \|g\|_{L^2(\omega)}
\]
for every $\theta \in [0, 1)$. Inserting this bound into \eqref{eq:good-reduce}, we obtain
\[
|\langle Tf, g \rangle_{L^2(\omega)}|
\le \left(C C_b + \frac{1}{2} N\right) \|f\|_{L^2(\sigma)} \|g\|_{L^2(\omega)}
\]
for all $f \in L^2(\sigma)$ and $g \in L^2(\omega)$. Taking the supremum over all $f \in L^2(\sigma)$ and $g \in L^2(\omega)$ with $\|f\|_{L^2(\sigma)} = \|g\|_{L^2(\omega)} = 1$ yields
\[
N \le C C_b + \frac{1}{2} N.
\]
Since $N < \infty$, subtracting $\frac{1}{2} N$ from both sides gives $N \le 2 C C_b$. This proves \eqref{eq:T-unif}.
\end{proof}

\section{Proofs of the Main Theorems}\label{sec:proofs}

\subsection{Proofs of Theorem~\ref{thm:L2-global} and Corollary~\ref{cor:L2-weights}}

\begin{proof}[Proof of Theorem~\ref{thm:L2-global}]
If $P_\sigma : L^2(\sigma) \to L^2(\omega)$ is bounded, then Lemma~\ref{lem:necessity} gives
\[
C(1) \le \|P_\sigma\|_{L^2(\sigma) \to L^2(\omega)} < \infty.
\]

Conversely, fix $0 < b \le 2$ with $C(t_b) < \infty$, where $t_b = \min\{1, 2^{16} b\}$. Consider the single-cutoff operator
\[
S_b f(z) := \int_{\D} K(z, w)\,\chi(\rho(z, w)/b)\,f(w)\,d\sigma(w), \qquad z \in \D.
\]
For each fixed $z \in \D$ and all $w \in \D$, we have $|w| < 1$ and hence
\[
\rho(z, w) = |1 - z\overline{w}| \ge 1 - |z||w| \mathrel{\bedit{\ge}} 1 - |z| > 0.
\]
Choose a sequence $a_m \to 0^+$ with $0 < a_m < b$, and let $T_m$ denote the double-cutoff operator from Theorem~\ref{thm:uniform-trunc} with parameters $a_m$ and $b$. For a fixed $z \in \D$, whenever $a_m < (1 - |z|)/2$, we have
\[
\frac{\rho(z, w)}{a_m} > \frac{1 - |z|}{(1 - |z|)/2} = 2 \qquad \bedit{\forall w\in\D}.
\]
Thus $\chi(\rho(z, w)/a_m) = 0$ for all $w \in \D$, which gives $T_m f(z) = S_b f(z)$ for all large $m$. In particular, $\lim_{m \to \infty} |T_m f(z)|^2 = |S_b f(z)|^2$ for every $z \in \D$. By Fatou's lemma and Theorem~\ref{thm:uniform-trunc},
\begin{align*}
\|S_b f\|_{L^2(\omega)}^2
&= \int_{\D} \lim_{m \to \infty} |T_m f(z)|^2\,d\omega(z) \\
&\le \liminf_{m \to \infty} \int_{\D} |T_m f(z)|^2\,d\omega(z) \\
&= \liminf_{m \to \infty} \|T_m f\|_{L^2(\omega)}^2
\lesssim C(t_b)^2 \|f\|_{L^2(\sigma)}^2.
\end{align*}
Therefore,
\begin{equation}\label{eq:Sb-bound}
\|S_b\|_{L^2(\sigma) \to L^2(\omega)} \lesssim C(t_b), \qquad 0 < b \le 2.
\end{equation}
For all $z, w \in \D$, we have $\rho(z, w) = |1 - z\overline{w}| \le 1 + |z||w| < 2$, so $\rho(z, w)/2 < 1$ and $\chi(\rho(z, w)/2) = 1$. Taking $b = 2$ gives $S_2 = P_\sigma$ and $t_2 = \min\{1, 2^{17}\} = 1$. Combining \eqref{eq:necessity} and \eqref{eq:Sb-bound}, we obtain
\[
C(1) \le \|P_\sigma\|_{L^2(\sigma) \to L^2(\omega)} \lesssim C(1).
\]
\end{proof}

\begin{proof}[Proof of Corollary~\ref{cor:L2-weights}]
Suppose first that
\[
\|P_B g\|_{L^2(v\,dA)} \le N\|g\|_{L^2(u\,dA)}
\]
for all bounded compactly supported functions $g$ on $\D$. Set $d\sigma = u^{-1}\,dA$ and $d\omega = v\,dA$ as in \eqref{eq:weights-to-measures}. For each integer $n \ge 2$, define
\[
E_n := \{w \in \D : |w| \le 1 - 1/n,\; 1/n \le u(w) \le n\},
\qquad
H_n := \{z \in \D : |z| \le 1 - 1/n\},
\]
and for $k \in \{0, 1, 2\}$ set
\[
g_{k,n}(w) := \overline{w}^k u(w)^{-1}\one_{E_n}(w).
\]
For $E_n$, we have $|w| \le 1 - 1/n$ and $u(w)^{-1} \le n$, so each $g_{k,n}$ is bounded and compactly supported. Moreover,
\begin{align*}
\|g_{k,n}\|_{L^2(u\,dA)}^2
&= \int_{E_n} |w|^{2k} u(w)^{-2} u(w)\,dA(w) \\
&= \int_{E_n} |w|^{2k} u(w)^{-1}\,dA(w)
\le \int_{E_n} u(w)^{-1}\,dA(w)
= \sigma(E_n) < \infty.
\end{align*}
Since $K(z, w) = (1 - z\overline{w})^{-2}$, we have the identity
\[
1 = (1 - z\overline{w})^2 K(z, w) = (1 - 2z\overline{w} + z^2\overline{w}^2)\,K(z, w).
\]
Integrating both sides over $E_n$ with respect to $d\sigma(w) = u(w)^{-1}\,dA(w)$ gives
\begin{align*}
\sigma(E_n)
&= \int_{E_n} K(z, w) u(w)^{-1}\,dA(w)
   - 2z \int_{E_n} K(z, w)\overline{w}\,u(w)^{-1}\,dA(w) \\
&\quad + z^2 \int_{E_n} K(z, w)\overline{w}^2 u(w)^{-1}\,dA(w) \\
&= P_B g_{0,n}(z) - 2z\,P_B g_{1,n}(z) + z^2 P_B g_{2,n}(z), \qquad z \in \D.
\end{align*}
Since $|z| < 1$, taking the $L^2(H_n, v\,dA)$ norm and using the triangle inequality yield
\begin{align*}
\sigma(E_n)\sqrt{\omega(H_n)}
&\le \|P_B g_{0,n}\|_{L^2(H_n, v\,dA)}
     + 2\|P_B g_{1,n}\|_{L^2(H_n, v\,dA)}
     + \|P_B g_{2,n}\|_{L^2(H_n, v\,dA)} \\
&\le \|P_B g_{0,n}\|_{L^2(v\,dA)}
     + 2\|P_B g_{1,n}\|_{L^2(v\,dA)}
     + \|P_B g_{2,n}\|_{L^2(v\,dA)} \\
&\le N\bigl(\|g_{0,n}\|_{L^2(u\,dA)} + 2\|g_{1,n}\|_{L^2(u\,dA)} + \|g_{2,n}\|_{L^2(u\,dA)}\bigr) \\
&\le 4N\sqrt{\sigma(E_n)}.
\end{align*}
If $\sigma(E_n) > 0$, then $\omega(H_n) < \infty$, and dividing by $\sqrt{\sigma(E_n)}$ and squaring give $$\sigma(E_n)\omega(H_n) \le 16N^2.$$ This inequality also holds when $\sigma(E_n) = 0$. Since $E_n$ and $H_n$ increase to $\D$ up to an area-null set, monotone convergence yields
\[
\sigma(\D)\omega(\D) = \lim_{n \to \infty} \sigma(E_n)\omega(H_n) \le 16N^2.
\]
Since $u^{-1} > 0$ almost everywhere and $v \not\equiv 0$, both $\sigma(\D)$ and $\omega(\D)$ are strictly positive. Hence both must be finite, so $u^{-1}, v \in L^1(\D, dA)$.

Now assume $u^{-1}, v \in L^1(\D, dA)$. Define $M : L^2(\sigma) \to L^2(u\,dA)$ by $Mf = u^{-1} f$, with inverse $M^{-1} g = u g$. Then $M$ is a unitary isomorphism, since
\begin{align*}
\|Mf\|_{L^2(u\,dA)}^2
&= \int_{\D} |u^{-1} f|^2 u\,dA
= \int_{\D} |f|^2 u^{-1}\,dA
= \|f\|_{L^2(\sigma)}^2, \\
\|M^{-1} g\|_{L^2(\sigma)}^2
&= \int_{\D} |u g|^2 u^{-1}\,dA
= \int_{\D} |g|^2 u\,dA
= \|g\|_{L^2(u\,dA)}^2.
\end{align*}
Whenever $g = Mf$ is bounded and compactly supported, we have $f = ug$ and
\[
P_B(Mf)(z)
= \int_{\D} K(z, w) g(w)\,dA(w)
= \int_{\D} K(z, w) f(w) u(w)^{-1}\,dA(w)
= P_\sigma f(z).
\]
For any $f \in L^2(\sigma)$, set
\[
g_n(w) := (Mf)(w)\,\one_{\{|w| \le 1 - 1/n,\; |(Mf)(w)| \le n\}},
\qquad
f_n := M^{-1} g_n.
\]
Each $g_n$ is bounded and compactly supported, and $|g_n| \le |Mf| \in L^2(u\,dA)$, so dominated convergence gives
\[
\|f_n - f\|_{L^2(\sigma)} = \|g_n - Mf\|_{L^2(u\,dA)} \to 0 \qquad (n \to \infty).
\]
By \eqref{eq:absolute}, $P_\sigma f_n \to P_\sigma f$ uniformly on compact subsets of $\D$, and in particular pointwise on $\D$.

If $P_\sigma : L^2(\sigma) \to L^2(\omega)$ is bounded, then $P_\sigma M^{-1} : L^2(u\,dA) \to L^2(v\,dA)$ is bounded with $\|P_\sigma M^{-1}\| = \|P_\sigma\|$ and agrees with $P_B$ on all bounded compactly supported functions. Conversely, if $P_B$ extends to a bounded operator $\widetilde{P}_B : L^2(u\,dA) \to L^2(v\,dA)$, then for any $f \in L^2(\sigma)$ and the sequence $g_n, f_n$ above,
\[
P_\sigma f_n = P_B g_n = \widetilde{P}_B g_n \bedit{\xrightarrow{L^2(\omega)}} \widetilde{P}_B(Mf)
.
\]
Passing to a subsequence gives $P_\sigma f_{n_j} \to \widetilde{P}_B(Mf)$ almost everywhere with respect to $\omega$. Comparing this with the pointwise convergence $P_\sigma f_n \to P_\sigma f$ yields $P_\sigma f = \widetilde{P}_B(Mf)$ in $L^2(\omega)$. Therefore, $P_\sigma = \widetilde{P}_B M$ is bounded, $\widetilde{P}_B = P_\sigma M^{-1}$, and $\|P_B\| = \|P_\sigma\|$ since $M$ is unitary.

Finally, for every narrow Carleson box $S$, we have
\begin{equation*}
P_B(u^{-1}\one_S)(z)= \int_S K(z, w) u(w)^{-1}\,dA(w) = P_\sigma \one_S(z), 
\end{equation*}
and
\begin{equation*}
P_B(v\one_S)(z) = \int_S K(z, w) v(w)\,dA(w) = P_\omega \one_S(z),
\end{equation*}
so the weighted testing conditions match \eqref{eq:L2-tests} identically. Applying Theorem~\ref{thm:L2-global} completes the proof.
\end{proof}

We now prove the lemmas needed to go between global testing on narrow Carleson boxes and the local conditions in Theorems~\ref{thm:L2-local} and~\ref{thm:L2-punctured}. For each $a \in \D$, let
\[
\varphi_a(z) := \frac{a - z}{1 - \overline{a}z}, \qquad z \in \D,
\]
be the M\"obius involution interchanging $0$ and $a$. The next lemma uses the rank-one identity of Stroethoff and Zheng \cite{SZ99} for two-weight Bergman operators and shows that the Berezin product bounds both punctured $B_2$-constants.

\begin{lemma}\label{lem:rankone}
If $P_\sigma : L^2(\sigma) \to L^2(\omega)$ is bounded, then
\begin{equation}\label{eq:berezin-nec}
\sup_{a \in \D} \sqrt{B\sigma(a) B\omega(a)} \le 4\|P_\sigma\|_{L^2(\sigma) \to L^2(\omega)}.
\end{equation}
Also, for arbitrary finite positive Borel measures $\sigma, \omega$ on $\D$ and every $0 < t \le 1$,
\begin{equation}\label{eq:punc-dom}
[\sigma, \omega]_{B_2}^*(t) \le (2 + 2\pi)^2\,\mathcal{B}(t),
\qquad
[\omega, \sigma]_{B_2}^*(t) \le (2 + 2\pi)^2\,\mathcal{B}(t).
\end{equation}
\end{lemma}

\begin{proof}
We first prove \eqref{eq:berezin-nec}. For any bounded linear operator $L : L^2(\sigma) \to L^2(\omega)$ and any $a \in \D$, define
\[
D_a(L) := L - 2 M_{\varphi_a} L M_{\overline{\varphi_a}} + M_{\varphi_a^2} L M_{\overline{\varphi_a}^2},
\]
where $M_\psi$ denotes multiplication by $\psi$. Since $|\varphi_a(z)| < 1$ for all $z \in \D$, the multiplication operators $M_{\varphi_a}$ and $M_{\varphi_a^2}$ have norm at most $1$ on $L^2(\omega)$, and $M_{\overline{\varphi_a}}$ and $M_{\overline{\varphi_a}^2}$ have norm at most $1$ on $L^2(\sigma)$. By the triangle inequality,
\begin{align*}
\|D_a(L)\|_{L^2(\sigma) \to L^2(\omega)}
&\le \|L\|_{L^2(\sigma) \to L^2(\omega)}
+ 2\|M_{\varphi_a}\|\,\|L\|_{L^2(\sigma) \to L^2(\omega)}\,\|M_{\overline{\varphi_a}}\| \\
&\quad + \|M_{\varphi_a^2}\|\,\|L\|_{L^2(\sigma) \to L^2(\omega)}\,\|M_{\overline{\varphi_a}^2}\| \\
&\le 4\|L\|_{L^2(\sigma) \to L^2(\omega)}.
\end{align*}

Next, we compute $D_a(P_\sigma)$. A direct calculation gives
\begin{align*}
1 - \varphi_a(z)\overline{\varphi_a(w)}
 =  \frac{(1 - |a|^2)(1 - z\overline{w})}{(1 - \overline{a}z)(1 - a\overline{w})}.
\end{align*}
Squaring both sides and multiplying by $K(z, w) = (1 - z\overline{w})^{-2}$ gives
\[
\big(1 - \varphi_a(z)\overline{\varphi_a(w)}\big)^2 K(z, w)
= \frac{(1 - |a|^2)^2}{(1 - \overline{a}z)^2 (1 - a\overline{w})^2}
= k_a(z)\overline{k_a(w)},
\]
where $k_a(z) = (1 - |a|^2)(1 - \overline{a}z)^{-2}$. Since $\sigma(\D) < \infty$ and $\omega(\D) < \infty$ and $k_a$ is bounded on $\D$, we have $k_a \in L^2(\sigma)$ and $k_a \in L^2(\omega)$. For every $f \in L^2(\sigma)$ and every $z \in \D$, combining the three integrals in $D_a(P_\sigma)f(z)$ yields
\begin{align*}
\big(D_a(P_\sigma)f\big)(z)
&= \int_{\D} \big(1 - 2\varphi_a(z)\overline{\varphi_a(w)} + \varphi_a(z)^2\overline{\varphi_a(w)}^2\big) K(z, w) f(w)\,d\sigma(w) \\
&= \int_{\D} \big(1 - \varphi_a(z)\overline{\varphi_a(w)}\big)^2 K(z, w) f(w)\,d\sigma(w) \\
&= \int_{\D} k_a(z)\overline{k_a(w)} f(w)\,d\sigma(w)
= \langle f, k_a \rangle_{L^2(\sigma)} k_a(z).
\end{align*}
Thus $D_a(P_\sigma)$ is the rank-one operator $f \mapsto \langle f, k_a \rangle_{L^2(\sigma)} k_a$. By the Cauchy--Schwarz inequality,
\[
\|D_a(P_\sigma)f\|_{L^2(\omega)}
= |\langle f, k_a \rangle_{L^2(\sigma)}|\,\|k_a\|_{L^2(\omega)}
\le \|f\|_{L^2(\sigma)}\,\|k_a\|_{L^2(\sigma)}\,\|k_a\|_{L^2(\omega)},
\]
with equality when $f = k_a$ (and trivially when $\|k_a\|_{L^2(\sigma)} = 0$). Hence
\[
\|D_a(P_\sigma)\|_{L^2(\sigma) \to L^2(\omega)}
= \|k_a\|_{L^2(\sigma)}\,\|k_a\|_{L^2(\omega)}
= \sqrt{B\sigma(a) B\omega(a)}.
\]
Since $$\|D_a(P_\sigma)\|_{L^2(\sigma) \to L^2(\omega)} \le 4\|P_\sigma\|_{L^2(\sigma) \to L^2(\omega)}$$
  for every $a \in \D$, taking the supremum over $a \in \D$ proves \eqref{eq:berezin-nec}.

We now prove \eqref{eq:punc-dom}. Let $Q = Q(I)$ be any ordinary Carleson box with $0 < \ell(Q) \le t$. If $\ell(Q) = 1$, then $Q = \D$, so $\D \setminus Q = \emptyset$ and the punctured integral is $0$. Assume therefore that $0 < \ell(Q) < 1$. Let $\zeta_I \in \T$ be the midpoint of $I$, and let $a_Q := (1 - \ell(Q))\zeta_I \in \D$ be the top-center point of $Q$. Then $|a_Q| = 1 - \ell(Q)$, so
\[
1 - |a_Q| = \ell(Q) \le t
\bedit{,}\qquad
1 - |a_Q|^2 = \ell(Q)(2 - \ell(Q)) \ge \ell(Q).
\]
For every $w \in Q$, we have $1 - |w| \le \ell(Q)$ and $\dist_{\T}(w/|w|, \zeta_I) \le \ell(Q)/2$, so \eqref{eq:d-rho} gives
\[
|1 - \overline{a_Q} w| \le (2 + 2\pi)\ell(Q).
\]
Restricting the integral defining $B\sigma(a_Q)$ to $Q$ and the integral defining $B\omega(a_Q)$ to $\D \setminus Q$, we obtain
\begin{align*}
B\sigma(a_Q)
&\ge \int_Q \frac{(1 - |a_Q|^2)^2}{|1 - \overline{a_Q} w|^4}\,d\sigma(w)
\ge \int_Q \frac{\ell(Q)^2}{(2 + 2\pi)^4 \ell(Q)^4}\,d\sigma(w)
= \frac{\sigma(Q)}{(2 + 2\pi)^4 \ell(Q)^2}, \\
B\omega(a_Q)
&\ge \int_{\D \setminus Q} \frac{(1 - |a_Q|^2)^2}{|1 - \overline{a_Q} z|^4}\,d\omega(z)
\ge \ell(Q)^2 \int_{\D \setminus Q} \frac{d\omega(z)}{|1 - \overline{a_Q} z|^4}.
\end{align*}
Multiplying these two inequalities, the factor $\ell(Q)^2$ cancels, and since $1 - |a_Q| \le t$, we get
\[
\sigma(Q) \int_{\D \setminus Q} \frac{d\omega(z)}{|1 - \overline{a_Q} z|^4}
\le (2 + 2\pi)^4 B\sigma(a_Q) B\omega(a_Q)
\le (2 + 2\pi)^4 \mathcal{B}(t)^2.
\]
Taking square roots and then taking the supremum over all ordinary Carleson boxes $Q$ with $\ell(Q) \le t$ gives the first inequality in \eqref{eq:punc-dom}. Interchanging $\sigma$ and $\omega$ gives the second inequality.
\end{proof}

For a boundary point $\xi \in \T$ and $0 < r \le 1$, define
\[
R_\xi(z) := \max\{ 1 - |z|,\, \dist_{\T}(z/|z|, \xi) \},
\qquad
F_\xi(r) := \{ z \in \D : R_\xi(z) \le r \}.
\]

\begin{lemma}\label{lem:hardy}
Let $Q = Q(I)$ be an ordinary Carleson box with $\ell(Q) \le 1/4$, let $\xi \in \partial I$ be an endpoint of $I$, and let $0 < d_* \le 1/4$. Put $R := R_\xi$ and $F(r) := F_\xi(r)$. Then the positive integral operator $A_{\xi, d_*}$ with kernel
\[
\frac{\one_{F(d_*) \setminus Q}(z)\,\one_{F(d_*) \cap Q}(w)}{\max\{R(z), R(w)\}^2}
\]
satisfies
\[
\|A_{\xi, d_*}\|_{L^2(\sigma) \to L^2(\omega)}
\lesssim [\sigma, \omega]_{B_2}^*(2d_*) + [\omega, \sigma]_{B_2}^*(2d_*).
\]
\end{lemma}

\begin{proof}
We may assume that both $[\sigma, \omega]_{B_2}^*(2d_*)$ and $[\omega, \sigma]_{B_2}^*(2d_*)$ are finite. Put $\sigma_Q := \one_Q \sigma$ and $\omega_{Q^c} := \one_{\D \setminus Q} \omega$. We first prove that for every $0 < r \le d_*$,
\begin{align}
\sigma_Q(F(r)) \int_{\{R(z) \ge r\}} R(z)^{-4}\,d\omega_{Q^c}(z) &\lesssim ([\sigma, \omega]_{B_2}^*(2d_*))^2, \label{eq:punc-hardy-1} \\
\omega_{Q^c}(F(r)) \int_{\{R(w) \ge r\}} R(w)^{-4}\,d\sigma_Q(w) &\lesssim ([\omega, \sigma]_{B_2}^*(2d_*))^2. \label{eq:punc-hardy-2}
\end{align}

To prove \eqref{eq:punc-hardy-1}, identify $\T$ with $\R / \Z$ and assume first that $\xi$ is the left endpoint of $I = [\xi, \xi + \ell(Q))$.

Suppose $0 < r < \ell(Q)$. Pick any $\varepsilon \in (0, \min\{\ell(Q) - r, d_*\})$ and set $Q_{r,\varepsilon} := Q([\xi, \xi + r + \varepsilon))$. Adding $\varepsilon > 0$ ensures that the boundary ray $w/|w| = \xi + r$ of $F(r) \cap Q$ lies inside the half-open arc $[\xi, \xi + r + \varepsilon)$. Since $r + \varepsilon < \ell(Q) \le 1/4$ and $r + \varepsilon < 2d_*$, no wrap-around on $\T$ occurs, and we have
\[
\ell(Q_{r,\varepsilon}) = r + \varepsilon < \min\{\ell(Q), 2d_*\},
\qquad
F(r) \cap Q \subset Q_{r,\varepsilon} \subset Q,
\qquad
\D \setminus Q \subset \D \setminus Q_{r,\varepsilon}.
\]
Let $a_{Q_{r,\varepsilon}}$ be the top-center point of $Q_{r,\varepsilon}$, so that
\[
1 - |a_{Q_{r,\varepsilon}}| = r + \varepsilon,
\qquad
\dist_{\T}\!\left(\frac{a_{Q_{r,\varepsilon}}}{|a_{Q_{r,\varepsilon}}|}, \xi\right) = \frac{r + \varepsilon}{2}.
\]
For every $z \in \D \setminus Q$ with $R(z) \ge r$, we have $1 - |z| \le R(z)$ and
\[
\dist_{\T}\!\left(\frac{z}{|z|}, \frac{a_{Q_{r,\varepsilon}}}{|a_{Q_{r,\varepsilon}}|}\right)
\le \dist_{\T}\!\left(\frac{z}{|z|}, \xi\right) + \frac{r + \varepsilon}{2}
\le R(z) + \frac{r + \varepsilon}{2}.
\]
Since $R(z) \ge r$, we also have $r + \varepsilon \le \frac{r + \varepsilon}{r} R(z)$ and
\[
R(z) + \frac{r + \varepsilon}{2}
\le \left(1 + \frac{r + \varepsilon}{2r}\right) R(z)
= \frac{3r + \varepsilon}{2r}\,R(z)
\le \frac{3}{2}\,\frac{r + \varepsilon}{r}\,R(z).
\]
Hence \eqref{eq:d-rho} gives
\[
|1 - \overline{a_{Q_{r,\varepsilon}}} z|
\le (2 + 2\pi)\max\left\{r + \varepsilon,\, R(z) + \frac{r + \varepsilon}{2}\right\}
\le \frac{3}{2}(2 + 2\pi)\,\frac{r + \varepsilon}{r}\,R(z).
\]
Using $F(r) \cap Q \subset Q_{r,\varepsilon}$ and $\{z \in \D \setminus Q : R(z) \ge r\} \subset \D \setminus Q_{r,\varepsilon}$, we obtain
\begin{align*}
\sigma_Q(F(r)) \int_{\{R(z) \ge r\}} R(z)^{-4}\,d\omega_{Q^c}(z)
&\lesssim \left(\frac{r + \varepsilon}{r}\right)^4 \sigma(Q_{r,\varepsilon}) \int_{\D \setminus Q_{r,\varepsilon}} \frac{d\omega(z)}{|1 - \overline{a_{Q_{r,\varepsilon}}} z|^4} \\
&\le \left(\frac{r + \varepsilon}{r}\right)^4 ([\sigma, \omega]_{B_2}^*(2d_*))^2.
\end{align*}
Letting $\varepsilon \to 0^+$ yields \eqref{eq:punc-hardy-1}.

If instead $\ell(Q) \le r \le d_*$, then every $w \in Q$ satisfies $R(w) \le \ell(Q) \le r$, so $F(r) \cap Q = Q$. Moreover, $\ell(Q) \le d_* < 2d_*$, and for every $z \in \D \setminus Q$ with $R(z) \ge r \ge \ell(Q)$, the same estimate with $a_Q$ gives
\[
|1 - \overline{a_Q} z| \le \frac{3}{2}(2 + 2\pi) R(z).
\]
Thus
\[
\sigma_Q(F(r)) \int_{\{R(z) \ge r\}} R(z)^{-4}\,d\omega_{Q^c}(z)
\lesssim \sigma(Q) \int_{\D \setminus Q} \frac{d\omega(z)}{|1 - \overline{a_Q} z|^4}
\le ([\sigma, \omega]_{B_2}^*(2d_*))^2.
\]
When $\xi$ is the right endpoint of $I = [\xi - \ell(Q), \xi)$, the same argument works with $Q_{r,\varepsilon} := Q([\xi - r - \varepsilon, \xi))$.

Next, we prove \eqref{eq:punc-hardy-2}. Since $R(w) \le \ell(Q)$ for every $w \in Q$, the integral in \eqref{eq:punc-hardy-2} vanishes when $r > \ell(Q)$. We may therefore assume $0 < r \le \min\{\ell(Q), d_*\}$. Since $\ell(Q) + 2d_* \le 3/4 < 1$, no wrap-around on $\T$ occurs in any of the boxes below.

Suppose first that $\xi$ is the left endpoint of $I = [\xi, \xi + \ell(Q))$. If $0 < r < \ell(Q)$, then $[\xi, \xi + r] \subset [\xi, \xi + \ell(Q))$, and hence
\[
F(r) \setminus Q = Q_L := Q([\xi - r, \xi)),
\]
which is a Carleson box of side length $r \le d_*$ disjoint from $Q$. For all $w \in Q \subset \D \setminus Q_L$ with $R(w) \ge r$, we have $1 - |a_{Q_L}| = r \le R(w)$ and 
$$
\dist_{\T}(a_{Q_L}/|a_{Q_L}|, \xi) = r/2 \le R(w)/2.
$$
Thus, \eqref{eq:d-rho} gives
\[
|1 - \overline{a_{Q_L}} w| \le \frac{3}{2}(2 + 2\pi) R(w).
\]
Hence
\[
\omega_{Q^c}(F(r)) \int_{\{R(w) \ge r\}} R(w)^{-4}\,d\sigma_Q(w)
\lesssim \omega(Q_L) \int_{\D \setminus Q_L} \frac{d\sigma(w)}{|1 - \overline{a_{Q_L}} w|^4}
\le ([\omega, \sigma]_{B_2}^*(d_*))^2.
\]
If $r = \ell(Q) \le d_*$, then $F(r) \setminus Q$ consists of $Q_L := Q([\xi - r, \xi))$ together with the boundary ray
\[
\{z \in \D : 1 - |z| \le r,\; z/|z| = \xi + r\} \subset Q_R := Q([\xi + r, \xi + 2r)).
\]
Thus $F(r) \setminus Q \subset Q_L \cup Q_R$, where both $Q_L$ and $Q_R$ have side length $r \le d_*$ and are disjoint from $Q$. For every $w \in Q$ with $R(w) \ge r$, we have $R(w) = r$, and 
\[
|1 - \overline{a_{Q_L}} w| \lesssim r
\bedit{,}\qquad
|1 - \overline{a_{Q_R}} w| \lesssim r.
\]
Summing the two bounds for $Q_L$ and $Q_R$ gives
\begin{align*}
\omega_{Q^c}(F(r)) \int_{\{R(w) \ge r\}} R(w)^{-4}\,d\sigma_Q(w)
&\le \big(\omega(Q_L) + \omega(Q_R)\big) \int_{\{R(w) = r\}} r^{-4}\,d\sigma_Q(w)\\
&
\lesssim ([\omega, \sigma]_{B_2}^*(d_*))^2.
\end{align*}

Now suppose $\xi$ is the right endpoint of $I = [\xi - \ell(Q), \xi)$. Since $\xi - \ell(Q) \in I$, we have $[\xi - r, \xi) \subset I$ even when $r = \ell(Q)$, and hence
\[
F(r) \setminus Q \subset Q_{r,\varepsilon}^+ := Q([\xi, \xi + r + \varepsilon))
\]
for every $0 < \varepsilon < d_*$. The box $Q_{r,\varepsilon}^+$ has side length $r + \varepsilon < 2d_*$ and is disjoint from $Q$. For every $w \in Q$ with $R(w) \ge r$, we have
\[
|1 - \overline{a_{Q_{r,\varepsilon}^+}} w| \lesssim \frac{r + \varepsilon}{r}\,R(w).
\]
Applying the same estimate on $Q_{r,\varepsilon}^+$ and letting $\varepsilon \to 0^+$ yields \eqref{eq:punc-hardy-2}.

We now bound $A_{\xi, d_*}$ by splitting its kernel into the two regions $R(w) \le R(z)$ and $R(z) < R(w)$, writing $A_{\xi, d_*} = A_1 + A_2$. To bound $A_1$, which corresponds to $R(w) \le R(z)$, define
\[
A_\xi(r) := \sigma_Q(F(r)), \qquad r > 0.
\]
Since $F(r)$ increases with $r$, $\bigcap_{r > 0} F(r) = \emptyset$ and $\sigma_Q(\D) < \infty$, the function $A_\xi$ is nondecreasing, right-continuous and satisfies $\lim_{r \to 0^+} A_\xi(r) = 0$. For each $k \in \Z$, set
\[
E_k := \{ z \in F(d_*) : 2^k \le A_\xi(R(z)) < 2^{k+1} \},
\qquad
b_k := \|\one_{E_k \cap Q} f\|_{L^2(\sigma)}.
\]
The sets $E_k$ are pairwise disjoint. If $E_k \neq \emptyset$, let $s_k := \sup_{z \in E_k} R(z)$ and choose $z_n \in E_k$ with $R(z_n) \to s_k$. Either $E_k \subset F(R(z_0))$ for some $z_0 \in E_k$, or $E_k \subset \bigcup_{n=1}^\infty F(R(z_n))$, and in both cases we obtain $\sigma_Q(E_k) \le 2^{k+1}$. By the same argument, the zero set
\[
Z_0 := \{ z \in F(d_*) : A_\xi(R(z)) = 0 \}
\]
satisfies $\sigma_Q(Z_0) = 0$.

Whenever $E_k \neq \emptyset$, put
\[
r_k := \inf\{ r > 0 : A_\xi(r) \ge 2^k \}.
\]
Since $\lim_{r \to 0^+} A_\xi(r) = 0$ and $E_k \neq \emptyset$ lies in $F(d_*)$, we have $r_k \in (0, d_*]$. By right-continuity of $A_\xi$, we have $A_\xi(r_k) \ge 2^k$ and every $z \in E_k$ satisfies $R(z) \ge r_k$. Applying \eqref{eq:punc-hardy-1} at $r = r_k$ gives
\begin{align*}
\int_{E_k} R(z)^{-4}\,d\omega_{Q^c}(z)
&\le \int_{\{R(z) \ge r_k\}} R(z)^{-4}\,d\omega_{Q^c}(z)\\
& 
\lesssim \frac{([\sigma, \omega]_{B_2}^*(2d_*))^2}{\sigma_Q(F(r_k))}
\le 2^{-k} ([\sigma, \omega]_{B_2}^*(2d_*))^2.
\end{align*}
If $z \in Z_0$, then $\sigma_Q(F(R(z))) = A_\xi(R(z)) = 0$, from which it follows that
\[
\int_{\{R(w) \le R(z)\}} |f(w)|\,d\sigma_Q(w) = 0.
\]
If instead $z \in E_k$ and $R(w) \le R(z)$, then 
$$
A_\xi(R(w)) \le A_\xi(R(z)) < 2^{k+1}.
$$
Consequently, $w \in \bigcup_{j \le k} E_j$ up to the $\sigma_Q$-null set $Z_0$. By the Cauchy--Schwarz inequality,
\begin{equation*}
\int_{\{R(w) \le R(z)\}} |f(w)|\,d\sigma_Q(w) \le \sum_{j \le k} \int_{E_j \cap Q} |f(w)|\,d\sigma(w)\le \sum_{j \le k} \sqrt{\sigma_Q(E_j)}\,b_j\le \sqrt{2} \sum_{j \le k} 2^{j/2} b_j.
\end{equation*}
Squaring both sides, multiplying by $R(z)^{-4}$, integrating over $E_k$ with respect to $\omega_{Q^c}$, and summing over all $k \in \Z$ with $E_k \neq \emptyset$, we get
\begin{align*}
\|A_1 f\|_{L^2(\omega)}^2
&\le \int_{F(d_*) \setminus Q} \left(\int_{\{R(w) \le R(z)\}} \frac{|f(w)|}{R(z)^2}\,d\sigma_Q(w)\right)^2 d\omega(z)\\
& \lesssim ([\sigma, \omega]_{B_2}^*(2d_*))^2 \sum_{k \in \Z} \left(\sum_{j \le k} 2^{(j-k)/2} b_j\right)^2.
\end{align*}
By the Cauchy--Schwarz inequality,
\begin{equation*}
\left(\sum_{j \le k} 2^{(j-k)/2} b_j\right)^2\le \left(\sum_{j \le k} 2^{(j-k)/2}\right) \left(\sum_{j \le k} 2^{(j-k)/2} b_j^2\right)= \frac{1}{1 - 2^{-1/2}} \sum_{j \le k} 2^{(j-k)/2} b_j^2.
\end{equation*}
Summing over $k \in \Z$, changing the order of summation, and using $\sum_{k \ge j} 2^{(j-k)/2} = (1 - 2^{-1/2})^{-1}$ together with the disjointness of the sets $E_j \cap Q$, we obtain
\[
\|A_1 f\|_{L^2(\omega)}^2
\lesssim ([\sigma, \omega]_{B_2}^*(2d_*))^2 \sum_{j \in \Z} b_j^2
\le ([\sigma, \omega]_{B_2}^*(2d_*))^2 \|f\|_{L^2(\sigma)}^2.
\]
Thus $$\|A_1\|_{L^2(\sigma) \to L^2(\omega)} \lesssim [\sigma, \omega]_{B_2}^*(2d_*).$$
\bedit{For nonnegative $f\in L^2(\sigma)$ and $g\in L^2(\omega)$, Tonelli's theorem rewrites $\int_{\D}(A_2f)g\,d\omega$ using the transposed kernel, which satisfies}
\[
\frac{\one_{F(d_*) \cap Q}(w)\,\one_{F(d_*) \setminus Q}(z)\,\one_{\{R(z) < R(w)\}}}{R(w)^2}
\le \frac{\one_{F(d_*) \cap Q}(w)\,\one_{F(d_*) \setminus Q}(z)\,\one_{\{R(z) \le R(w)\}}}{R(w)^2}.
\]
\bedit{Apply the level-set argument to this majorant, interchanging $\sigma_Q$ and $\omega_{Q^c}$ and using \eqref{eq:punc-hardy-2} in place of \eqref{eq:punc-hardy-1}. This gives}
\[
\bedit{\int_{\D}(A_2 f)g\,d\omega
\lesssim [\omega,\sigma]_{B_2}^*(2d_*)\,\|f\|_{L^2(\sigma)}\|g\|_{L^2(\omega)}.}
\]
\bedit{By positivity and duality, $\|A_2\|_{L^2(\sigma)\to L^2(\omega)}\lesssim [\omega,\sigma]_{B_2}^*(2d_*)$ also for complex inputs.}
Adding the bounds for $A_1$ and $A_2$ completes the proof.
\end{proof}

\begin{lemma}\label{lem:layer-core}
\begin{enumerate}
\item[(1)] Let $S = S(I)$ be a narrow Carleson box as in \eqref{eq:window} with $s = s(S) = 16|I| \le 1/4$, let $Q_S$ be the ordinary Carleson box of side length $s$ with the same angular center as $I$, and let $E := S \setminus Q(I)$. Then
\begin{equation}\label{eq:layer-mass}
\frac{\sqrt{\sigma(E)\omega(Q_S)}}{s^2}
\lesssim \mathcal{L}_\sigma(s) + [\sigma, \omega]_{B_2}^*(s) + [\omega, \sigma]_{B_2}^*(s).
\end{equation}
\item[(2)] For the interior core $H := \{z \in \D : 1 - |z| > 1/4\}$,
\begin{equation}\label{eq:core-mass}
\sqrt{\sigma(H)\omega(\D)}
\lesssim \mathcal{L}_\sigma(1) + [\sigma, \omega]_{B_2}^*(1/4) + [\omega, \sigma]_{B_2}^*(1/4).
\end{equation}
\end{enumerate}
\end{lemma}

\begin{proof}
\textit{(1).} Since $S(I)$ has height $s = 16|I|$ and $Q(I)$ has height $|I| = s/16$, the difference $E = S \setminus Q(I)$ consists of all $w \in \D$ with $w/|w| \in I$ and $s/16 < 1 - |w| \le s$. Divide the radial interval $(s/16, s]$ into the four dyadic intervals
\[
(2^{-k-1} s, 2^{-k} s], \qquad k = 0, 1, 2, 3,
\]
and divide $I$ into $8$ equal half-open subarcs of length $|I|/8 = s/128$. This splits $E$ into $32$ pairwise disjoint layers of the form
\[
W = \{w \in \D : x(w) \in [\alpha, \beta),\; r/2 < 1 - |w| \le r\},
\]
where $r = 2^{-k}s \in [s/8, s]$ and $\beta - \alpha = s/128 \le r/16$. Since $\sqrt{\sigma(E)} \le \sum_{j=1}^{32} \sqrt{\sigma(W_j)}$, it suffices to show for each such layer $W$ that
\[
\frac{\sqrt{\sigma(W)\omega(Q_S)}}{s^2}
\lesssim \mathcal{L}_\sigma(s) + [\sigma, \omega]_{B_2}^*(s) + [\omega, \sigma]_{B_2}^*(s).
\]
\bedit{We may assume $\sigma(W)>0$, since otherwise the left-hand side vanishes.}
Furthermore, since $\omega(Q_S) = \omega(Q_S \setminus W) + \omega(W)$, we may bound $\omega(Q_S \setminus W)$ and $\omega(W)$ separately.

To bound the off-layer mass $\omega(Q_S \setminus W)$, lift the base of $Q_S$ to $\R$ (which has no wrap-around since $s \le 1/4$) and cover $Q_S \setminus W$ by four regions:
\begin{itemize}
\item $\{z \in Q_S : 1 - |z| \le r/2\}$ is partitioned into $s/(r/2) = 2^{k+1} \le 16$ ordinary Carleson boxes $R'$ of side length $r/2 \le s/2$, each disjoint from $W$;
\item $\{z \in Q_S : x(z) < \alpha\} \subset \bedit{R^-} := Q([\alpha - s, \alpha))$, which is disjoint from $W$ (since $2s \le 1/2 < 1$);
\item $\{z \in Q_S : x(z) \ge \beta\} \subset \bedit{R^+} := Q([\beta, \beta + s))$, which is disjoint from $W$;
\item $\bedit{Q_S^\uparrow} := \{z \in Q_S : x(z) \in [\alpha, \beta),\; r < 1 - |z| \le s\}$.
\end{itemize}
For every box $R'$ in the first three items, we have $W \subset \D \setminus R'$, $1 - |w| > r/2 \ge s/16$, and $|1 - \overline{a_{R'}} w| \asymp s$ for all $w \in W$, and hence
\[
\frac{\omega(R')\sigma(W)}{s^4}
\lesssim \omega(R') \int_{\D \setminus R'} \frac{d\sigma(w)}{|1 - \overline{a_{R'}} w|^4}
\le ([\omega, \sigma]_{B_2}^*(s))^2.
\]
For the fourth region, consider the ordinary Carleson box $R_\beta := Q([\beta - r, \beta))$
of side length $r \le s$. Since $\beta - \alpha \le r/16 < r$, we have $W \subset R_\beta$, while every $z \in \bedit{Q_S^\uparrow}$ has $1 - |z| > r$ and hence lies in $\D \setminus R_\beta$. Since $|1 - \overline{a_{R_\beta}} z| \lesssim s$ on $\bedit{Q_S^\uparrow}$, we obtain
\[
\frac{\sigma(W)\omega(\bedit{Q_S^\uparrow})}{s^4}
\lesssim \sigma(R_\beta) \int_{\D \setminus R_\beta} \frac{d\omega(z)}{|1 - \overline{a_{R_\beta}} z|^4}
\le ([\sigma, \omega]_{B_2}^*(r))^2
\le ([\sigma, \omega]_{B_2}^*(s))^2.
\]
Summing these bounds over the covering boxes gives
\[
\frac{\sqrt{\sigma(W)\omega(Q_S \setminus W)}}{s^2}
\lesssim [\sigma, \omega]_{B_2}^*(s) + [\omega, \sigma]_{B_2}^*(s).
\]

We next bound the diagonal mass $\omega(W)$. Observe that $R_\beta \setminus W$ is covered by three ordinary Carleson boxes of side length at most $r$ that are disjoint from $W$. Specifically, these are the box $Q([\alpha - r, \alpha))$, which covers $\{z \in R_\beta : x(z) < \alpha\}$, and the two child Carleson boxes of $R_\beta$ of side length $r/2$, which cover $\{z \in R_\beta : 1 - |z| \le r/2\}$. For each of these three boxes $R''$, we have $W \subset \D \setminus R''$. This gives $|1 - \overline{a_{R''}} z| \asymp r$ on $W$. Hence
\begin{equation}\label{eq:Rbeta-diff}
\frac{\sqrt{\sigma(R_\beta \setminus W)\omega(W)}}{r^2}
\lesssim [\sigma, \omega]_{B_2}^*(r)
\le [\sigma, \omega]_{B_2}^*(s).
\end{equation}

Set $w_W := (1 - 3r/4)e^{2\pi i (\alpha + \beta)/2}$. Since $W$ has width $\beta - \alpha \le r/16$ and radial height in $(r/2, r]$, the same distance and phase estimate \eqref{eq:phase-lower} from Lemma~\ref{lem:mass-recovery} applies to $W$. For every $z \in W$, we have $|z - w_W| < r/3$ and hence
\[
\rho_W := |1 - z\overline{w_W}|
\le (1 - |w_W|^2) + |z - w_W|
< \frac{3r}{2} + \frac{r}{3}
< 3r.
\]
With $c_1 := 2/81$, \eqref{eq:phase-lower} therefore gives
\[
|P_\sigma \one_W(z)|
\ge \frac{2}{9}\,\frac{\sigma(W)}{\rho_W^2}
\ge c_1\,\frac{\sigma(W)}{r^2}, \qquad z \in W.
\]
Meanwhile, for every $z \in W$ and $w \in R_\beta \setminus W$, we have $|1 - z\overline{w}| \ge 1 - |z| > r/2$, which implies $|K(z, w)| \le 4r^{-2}$ and thus
\[
|P_\sigma \one_{R_\beta \setminus W}(z)|
\le \frac{4}{r^2}\,\sigma(R_\beta \setminus W), \qquad z \in W.
\]
If $\sigma(R_\beta \setminus W) > \frac{c_1}{8}\sigma(W)$, then \eqref{eq:Rbeta-diff} yields
\[
\frac{\sqrt{\sigma(W)\omega(W)}}{s^2}
\le \frac{\sqrt{\sigma(W)\omega(W)}}{r^2}
\lesssim \frac{\sqrt{\sigma(R_\beta \setminus W)\omega(W)}}{r^2}
\lesssim [\sigma, \omega]_{B_2}^*(s).
\]
If instead $\sigma(R_\beta \setminus W) \le \frac{c_1}{8}\sigma(W)$, then $$\sigma(R_\beta) = \sigma(W) + \sigma(R_\beta \setminus W) \le 2\sigma(W)$$
 and, for every $z \in W$,
\[
|P_\sigma \one_{R_\beta}(z)|
\ge |P_\sigma \one_W(z)| - |P_\sigma \one_{R_\beta \setminus W}(z)|
\ge \left(c_1 - \frac{c_1}{2}\right)\frac{\sigma(W)}{r^2}
= \frac{c_1}{2}\,\frac{\sigma(W)}{r^2}.
\]
Squaring and integrating over $W \subset R_\beta$ against $d\omega$ gives
\begin{align*}
\frac{c_1}{2}\,\frac{\sigma(W)\sqrt{\omega(W)}}{r^2}
&\le \|\one_W P_\sigma \one_{R_\beta}\|_{L^2(\omega)}
\le \|\one_{R_\beta} P_\sigma \one_{R_\beta}\|_{L^2(\omega)}\\
&
\le \mathcal{L}_\sigma(r)\sqrt{\sigma(R_\beta)}
\le \sqrt{2}\,\mathcal{L}_\sigma(s)\sqrt{\sigma(W)}.
\end{align*}
Dividing by $\sqrt{\sigma(W)}$ and using $r \le s$ gives
\[
\frac{\sqrt{\sigma(W)\omega(W)}}{s^2}
\le \frac{\sqrt{\sigma(W)\omega(W)}}{r^2}
\lesssim \mathcal{L}_\sigma(s),
\]
which completes the proof of \eqref{eq:layer-mass}.

\textit{(2).} \bedit{If $\sigma(H)=0$, \eqref{eq:core-mass} is immediate. Assume $\sigma(H)>0$.} Partition the outer annulus $\D \setminus H = \{1 - |z| \le 1/4\}$ into four disjoint ordinary Carleson boxes $R_1, \dots, R_4$ of side length $1/4$, each disjoint from $H$. Since $|1 - \overline{a_{R_j}} z| \le 2$ for all $z \in \D$, we have $H \subset \D \setminus R_j$ and
\[
\sigma(R_j)\omega(H)
\le 16\,\sigma(R_j)\int_{\D \setminus R_j} \frac{d\omega(z)}{|1 - \overline{a_{R_j}} z|^4}
\le 16\,([\sigma, \omega]_{B_2}^*(1/4))^2.
\]
Summing over $j = 1, \dots, 4$, taking square roots, and  repeating the same argument with $\sigma$ and $\omega$ interchanged yields
\begin{equation}\label{eq:core-comp}
\sqrt{\sigma(\D \setminus H)\omega(H)} \lesssim [\sigma, \omega]_{B_2}^*(1/4),
\qquad
\sqrt{\omega(\D \setminus H)\sigma(H)} \lesssim [\omega, \sigma]_{B_2}^*(1/4).
\end{equation}
For all $z, w \in H = \{|z| < 3/4\}$, we have $|z\overline{w}| < 9/16$, so the point $1 - z\overline{w}$ lies inside the disk of radius $9/16$ centered at $1$. Consequently, $|\arg(1 - z\overline{w})| \le \arcsin(9/16)$ and $|1 - z\overline{w}| \le 25/16$. Thus
\[
\cos(2\arg(1 - z\overline{w}))
= 1 - 2\sin^2(\arg(1 - z\overline{w}))
\ge 1 - 2\left(\frac{9}{16}\right)^2
= \frac{47}{128},
\]
and hence, for all $z, w \in H$,
\[
\RePart K(z, w)
= \frac{\cos(2\arg(1 - z\overline{w}))}{|1 - z\overline{w}|^2}
\ge \frac{47/128}{(25/16)^2}
= \frac{94}{625} > \frac{1}{7}.
\]
Integrating over $w \in H$ gives
\[
|P_\sigma \one_H(z)| \ge \RePart P_\sigma \one_H(z) \ge \frac{1}{7}\,\sigma(H), \qquad z \in H.
\]
On the other hand, for every $z \in H$ and $w \in \D \setminus H$, we have $|1 - z\overline{w}| \ge 1 - |z| > 1/4$. Consequently, $|K(z, w)| < 16$, and hence
\[
|P_\sigma \one_{\D \setminus H}(z)| \le 16\,\sigma(\D \setminus H), \qquad z \in H.
\]

Suppose first that $\sigma(\D \setminus H) > \frac{1}{224}\sigma(H)$, then the first inequality in \eqref{eq:core-comp} gives
\[
\sqrt{\sigma(H)\omega(H)}
\le \sqrt{224\,\sigma(\D \setminus H)\omega(H)}
\lesssim [\sigma, \omega]_{B_2}^*(1/4).
\]
Conversely, assume that $\sigma(\D \setminus H) \le \frac{1}{224}\sigma(H)$, then $\sigma(\D) = \sigma(H) + \sigma(\D \setminus H) \le 2\sigma(H)$ and, for every $z \in H$,
\[
|P_\sigma \one_{\D}(z)|
\ge |P_\sigma \one_H(z)| - |P_\sigma \one_{\D \setminus H}(z)|
\ge \left(\frac{1}{7} - \frac{16}{224}\right)\sigma(H)
= \frac{1}{14}\,\sigma(H).
\]
Squaring and integrating over $H \subset \D$ against $d\omega$ gives
\[
\frac{1}{14}\,\sigma(H)\sqrt{\omega(H)}
\le \|\one_H P_\sigma \one_{\D}\|_{L^2(\omega)}
\le \|\one_{\D} P_\sigma \one_{\D}\|_{L^2(\omega)}
\le \mathcal{L}_\sigma(1)\sqrt{\sigma(\D)}
\le \sqrt{2}\,\mathcal{L}_\sigma(1)\sqrt{\sigma(H)},
\]
hence $\sqrt{\sigma(H)\omega(H)} \lesssim \mathcal{L}_\sigma(1)$. Combining both cases with the second inequality in \eqref{eq:core-comp} via $\sqrt{\omega(\D)} \le \sqrt{\omega(H)} + \sqrt{\omega(\D \setminus H)}$ proves \eqref{eq:core-mass}.
\end{proof}

\begin{lemma}\label{lem:ext-Q}
Let $Q = Q(I)$ be an ordinary Carleson box with $\ell(Q) \le 1/16$ and $\sigma(Q) > 0$, and let $0 < d_* \le 1/4$. Then
\begin{equation}\label{eq:ext-Q}
\frac{\|\one_{\D \setminus Q} P_\sigma \one_Q\|_{L^2(\omega)}}{\sqrt{\sigma(Q)}}
\lesssim [\sigma, \omega]_{B_2}^*(2d_*) + [\omega, \sigma]_{B_2}^*(2d_*)
+ d_*^{-2}\sqrt{\sigma(Q)\omega(\D \setminus Q)}.
\end{equation}
\end{lemma}

\begin{proof}
Fix $z \in \D \setminus Q$ and $w \in Q$. Let $\xi = \xi_z \in \partial I$ be an endpoint of $I$ closest to $z/|z|$, and put
\[
d := d(z, w) = \max\left\{1 - |z|,\, 1 - |w|,\, \dist_{\T}\!\left(\frac{z}{|z|}, \frac{w}{|w|}\right)\right\}.
\]
Suppose $z/|z| \notin I$. Since $w/|w| \in I$, the shorter arc on $\T$ joining $z/|z|$ to $w/|w|$ must cross an endpoint $\eta \in \partial I$. Since $\xi$ is closest to $z/|z|$, we have
\[
\dist_{\T}(z/|z|, \xi)
\le \dist_{\T}(z/|z|, \eta)
\le \dist_{\T}(z/|z|, w/|w|)
\le d.
\]
By the triangle inequality on $\T$,
\[
\dist_{\T}(w/|w|, \xi)
\le \dist_{\T}(w/|w|, z/|z|) + \dist_{\T}(z/|z|, \xi)
\le d + d = 2d.
\]
Suppose $z/|z| \in I$. Given that $z \in \D \setminus Q$, we must have $1 - |z| > |I|$. Since both $z/|z|$ and $w/|w|$ lie in $I$, their distance to $\xi \in \partial I$ is at most $|I|$, and therefore
\[
\max\{\dist_{\T}(z/|z|, \xi),\, \dist_{\T}(w/|w|, \xi)\}
\le |I| < 1 - |z| \le d.
\]
Since $1 - |z| \le d$ and $1 - |w| \le d$, in both cases we obtain $R_\xi(z) \le d$ and $R_\xi(w) \le 2d$. Therefore, $\max\{R_\xi(z), R_\xi(w)\} \le 2d$. Using the lower bound $|1 - z\overline{w}| \ge d$ from \eqref{eq:d-rho}, it follows that
\[
|K(z, w)|
= \frac{1}{|1 - z\overline{w}|^2}
\le \frac{1}{d^2}
\le \frac{4}{\max\{R_\xi(z), R_\xi(w)\}^2}.
\]

We now split the integral defining $P_\sigma \one_Q(z)$ into the two regions where $\max\{R_\xi(z), R_\xi(w)\} \le d_*$ and $\max\{R_\xi(z), R_\xi(w)\} > d_*$. When $\max\{R_\xi(z), R_\xi(w)\} \le d_*$, we have both $z \in F_\xi(d_*) \setminus Q$ and $w \in F_\xi(d_*) \cap Q$. Thus,
\[
\int_{\{\max\{R_\xi(z), R_\xi(w)\} \le d_*\}} |K(z, w)|\,\one_Q(w)\,d\sigma(w)
\le 4\,(A_{\xi, d_*} \one_Q)(z)
\le 4 \sum_{\eta \in \partial I} (A_{\eta, d_*} \one_Q)(z),
\]
where $A_{\eta, d_*}$ is the positive operator of Lemma~\ref{lem:hardy}. When $\max\{R_\xi(z), R_\xi(w)\} > d_*$, we have $|K(z, w)| \le 4d_*^{-2}$, which yields
\[
\int_{\{\max\{R_\xi(z), R_\xi(w)\} > d_*\}} |K(z, w)|\,\one_Q(w)\,d\sigma(w)
\le 4 d_*^{-2} \sigma(Q).
\]
Combining both regions gives, for every $z \in \D$,
\[
|\one_{\D \setminus Q}(z)\, P_\sigma \one_Q(z)|
\le 4 \sum_{\eta \in \partial I} (A_{\eta, d_*} \one_Q)(z)
+ 4 d_*^{-2} \sigma(Q)\,\one_{\D \setminus Q}(z).
\]
Taking the $L^2(\omega)$ norm on both sides and applying the triangle inequality, we get
\[
\|\one_{\D \setminus Q} P_\sigma \one_Q\|_{L^2(\omega)}
\le 4 \sum_{\eta \in \partial I} \|A_{\eta, d_*} \one_Q\|_{L^2(\omega)}
+ 4 d_*^{-2} \sigma(Q)\sqrt{\omega(\D \setminus Q)}.
\]
Since $\ell(Q) \le 1/16 \le 1/4$ and $0 < d_* \le 1/4$, Lemma~\ref{lem:hardy} applies to each endpoint $\eta \in \partial I$ and yields
\[
\|A_{\eta, d_*} \one_Q\|_{L^2(\omega)}
\le \|A_{\eta, d_*}\|_{L^2(\sigma) \to L^2(\omega)} \|\one_Q\|_{L^2(\sigma)}
\lesssim \big([\sigma, \omega]_{B_2}^*(2d_*) + [\omega, \sigma]_{B_2}^*(2d_*)\big)\sqrt{\sigma(Q)}.
\]
Substituting this bound into the previous inequality and dividing both sides by $\sqrt{\sigma(Q)} > 0$ proves \eqref{eq:ext-Q}.
\end{proof}

\subsection{Proof of Theorems~\ref{thm:L2-local} and~\ref{thm:L2-punctured}}

\begin{proof}[Proof of Theorems~\ref{thm:L2-local} and~\ref{thm:L2-punctured}]
We prove both theorems simultaneously. First, for every ordinary Carleson box $Q$ with $\ell(Q) \le t$, we have $\|\one_Q P_\sigma \one_Q\|_{L^2(\omega)} \le \|P_\sigma \one_Q\|_{L^2(\omega)}$. Therefore, estimate \eqref{eq:square-test} of Lemma~\ref{lem:mass-recovery} and its dual give
\[
\mathcal{L}_\sigma(t) \le 4D_\sigma(t) \le 4C(t),
\qquad
\mathcal{L}_\omega(t) \le 4D_\omega(t) \le 4C(t).
\]
If $C(1) < \infty$, then $P_\sigma : L^2(\sigma) \to L^2(\omega)$ is bounded with $\|P_\sigma\|_{L^2(\sigma) \to L^2(\omega)} \lesssim C(1)$ by Theorem~\ref{thm:L2-global}. Applying \eqref{eq:berezin-nec} of Lemma~\ref{lem:rankone} then gives
\[
\mathcal{B}(1) \le 4\|P_\sigma\|_{L^2(\sigma) \to L^2(\omega)} \lesssim C(1).
\]
Combining these bounds with the punctured domination \eqref{eq:punc-dom} of Lemma~\ref{lem:rankone} yields the necessity chain
\begin{equation}\label{eq:local-necess}
\mathcal{L}_\sigma(1) + \mathcal{L}_\omega(1) + [\sigma, \omega]_{B_2}^*(1) + [\omega, \sigma]_{B_2}^*(1)
\lesssim \mathcal{B}(1) + \mathcal{L}_\sigma(1) + \mathcal{L}_\omega(1)
\lesssim C(1),
\end{equation}
which holds trivially when $C(1) = \infty$.

For the reverse direction, let $S = S(I)$ be a narrow Carleson box as in \eqref{eq:window}, with $|I| \le 1/16$ and $s := s(S) = 16|I| \le 1$. Set $Q := Q(I)$ and $E := S \setminus Q$.
Suppose first that $s \le 1/4$. Let $Q_S$ be the ordinary Carleson box of side length $s$ with the same angular center $\zeta_I$ as $I$. Since $|I| = s/16 < s$, we have $E \subset S \subset Q_S$. For every $w \in E$, we have
\[
\frac{s}{16} < 1 - |w| \le s,
\qquad 
\dist_{\T}(w/|w|, \zeta_I) \le \frac{|I|}{2} = \frac{s}{32}.
\]
Consequently, for every $z \in \D$, if $R_{\zeta_I}(z) \le s$, then $|1 - z\overline{w}| \ge 1 - |w| > s/16$, while if $R_{\zeta_I}(z) > s$, then either $1 - |z| = R_{\zeta_I}(z)$ or 
$$
\dist_{\T}(z/|z|, w/|w|) \ge R_{\zeta_I}(z) - s/32 \ge \frac{31}{32}R_{\zeta_I}(z).
$$ 
In all cases, with $z \in \D$ and $w \in E$,
\[
|K(z, w)| \lesssim \max\{s, R_{\zeta_I}(z)\}^{-2}.
\]
For $\D \setminus Q_S$, since $1 - |a_{Q_S}| = s$ and $a_{Q_S}/|a_{Q_S}| = \zeta_I$, \eqref{eq:d-rho} gives $\max\{s, R_{\zeta_I}(z)\} \asymp |1 - \overline{a_{Q_S}} z|$. Using $\sigma(E) \le \sigma(Q_S)$, we obtain
\begin{align*}
\|\one_{\D \setminus Q_S} P_\sigma \one_E\|_{L^2(\omega)}^2
&\lesssim \sigma(E)^2 \int_{\D \setminus Q_S} \frac{d\omega(z)}{|1 - \overline{a_{Q_S}} z|^4} \\
&\le \sigma(E) \left(\sigma(Q_S) \int_{\D \setminus Q_S} \frac{d\omega(z)}{|1 - \overline{a_{Q_S}} z|^4}\right)
\le \sigma(E)\big([\sigma, \omega]_{B_2}^*(s)\big)^2.
\end{align*}
For $Q_S$, we have $|K(z, w)| \lesssim s^{-2}$ for all $w \in E$, so estimate \eqref{eq:layer-mass} of Lemma~\ref{lem:layer-core}(1) gives
\begin{align*}
\|\one_{Q_S} P_\sigma \one_E\|_{L^2(\omega)}
&\lesssim \frac{\sigma(E)\sqrt{\omega(Q_S)}}{s^2}
= \sqrt{\sigma(E)}\,\frac{\sqrt{\sigma(E)\omega(Q_S)}}{s^2} \\
&\lesssim \sqrt{\sigma(E)}\big(\mathcal{L}_\sigma(s) + [\sigma, \omega]_{B_2}^*(s) + [\omega, \sigma]_{B_2}^*(s)\big).
\end{align*}
\bedit{If $\sigma(Q)=0$, both terms involving $P_\sigma\one_Q$ below vanish and Lemma~\ref{lem:ext-Q} is unnecessary.}
Since $P_\sigma \one_S = \one_Q P_\sigma \one_Q + \one_{\D \setminus Q} P_\sigma \one_Q + P_\sigma \one_E$ and $\ell(Q) = s/16 \le 1/64$, combining the local test on $Q$, Lemma~\ref{lem:ext-Q} with $d_* = 1/4$ in \eqref{eq:ext-Q}, and the two estimates for $P_\sigma \one_E$ gives
\begin{align*}
\|P_\sigma \one_S\|_{L^2(\omega)}
&\le \|\one_Q P_\sigma \one_Q\|_{L^2(\omega)}
+ \|\one_{\D \setminus Q} P_\sigma \one_Q\|_{L^2(\omega)}
+ \|\one_{Q_S} P_\sigma \one_E\|_{L^2(\omega)}
+ \|\one_{\D \setminus Q_S} P_\sigma \one_E\|_{L^2(\omega)} \\
&\lesssim \sqrt{\sigma(S)}\big(\mathcal{L}_\sigma(1) + [\sigma, \omega]_{B_2}^*(1) + [\omega, \sigma]_{B_2}^*(1)\big)
+ \sigma(Q)\sqrt{\omega(\D \setminus Q)},
\end{align*}
where we used $\sigma(Q) \le \sigma(S)$ and $\sigma(E) \le \sigma(S)$. Since $|1 - \overline{a_Q} z| \le 2$ for all $z \in \D$, we also have
\[
\sigma(Q)\omega(\D \setminus Q)
\le 16\,\sigma(Q) \int_{\D \setminus Q} \frac{d\omega(z)}{|1 - \overline{a_Q} z|^4}
\le 16\big([\sigma, \omega]_{B_2}^*(1)\big)^2,
\]
which yields $\sigma(Q)\sqrt{\omega(\D \setminus Q)} \le 4\sqrt{\sigma(S)}\,[\sigma, \omega]_{B_2}^*(1)$. Hence, for every narrow Carleson box $S$ with $s(S) \le 1/4$,
\begin{equation}\label{eq:small-S-bound}
\|P_\sigma \one_S\|_{L^2(\omega)}
\lesssim \sqrt{\sigma(S)}\big(\mathcal{L}_\sigma(1) + [\sigma, \omega]_{B_2}^*(1) + [\omega, \sigma]_{B_2}^*(1)\big).
\end{equation}

Suppose now that $1/4 < s \le 1$. Split $S = S_{1} \cup S_{2}$, where
\[
S_{1} := S \cap \{1 - |z| \le 1/4\},
\qquad
S_{2} := S \cap \{1 - |z| > 1/4\} \subset H.
\]
Partition $I$ into four equal half-open subarcs $I_1, \dots, I_4$. Each subarc has length $|I_j| = |I|/4 = s/64 \le 1/64$, and hence $s(S(I_j)) = 16|I_j| = s/4 \le 1/4$. This yields the disjoint decomposition
\[
S_{1} = \bigcup_{j=1}^{4} \big(S(I_j) \cup E_j\big),
\qquad
E_j := \left\{ z \in \D : \frac{z}{|z|} \in I_j,\; \frac{s}{4} < 1 - |z| \le \frac{1}{4} \right\}.
\]
For each $j \in \{1, \dots, 4\}$, inequality \eqref{eq:small-S-bound} applies directly to $S(I_j)$ and gives
\[
\|P_\sigma \one_{S(I_j)}\|_{L^2(\omega)}
\lesssim \sqrt{\sigma(S(I_j))}\big(\mathcal{L}_\sigma(1) + [\sigma, \omega]_{B_2}^*(1) + [\omega, \sigma]_{B_2}^*(1)\big).
\]
For each $E_j$, choose an arc $J_j \supset I_j$ of length $1/64$, which is possible since $|I_j| = s/64 \le 1/64$. Then $s(S(J_j)) = 1/4$ and $|J_j| = 1/64 < 1/16 < s/4$, so
\[
E_j \subset S(J_j) \setminus Q(J_j).
\]
\bedit{Apply the preceding estimates on and off $Q_{S(J_j)}$ to $E_j$. The pointwise kernel bound holds on this subset, and after extracting $\sqrt{\sigma(E_j)}$ we may bound the remaining mass factor by that of the full layer $S(J_j)\setminus Q(J_j)$. Thus}
\[
\|P_\sigma \one_{E_j}\|_{L^2(\omega)}
\lesssim \sqrt{\sigma(E_j)}\big(\mathcal{L}_\sigma(1) + [\sigma, \omega]_{B_2}^*(1) + [\omega, \sigma]_{B_2}^*(1)\big).
\]
Summing over the $8$ pairwise disjoint pieces $S(I_1), \dots, S(I_4), E_1, \dots, E_4 \subset S$ and using the Cauchy--Schwarz inequality, we obtain
\begin{align*}
\|P_\sigma \one_{S_{1}}\|_{L^2(\omega)}
&\le \sum_{j=1}^{4} \big(\|P_\sigma \one_{S(I_j)}\|_{L^2(\omega)} + \|P_\sigma \one_{E_j}\|_{L^2(\omega)}\big)\\
&\lesssim \sqrt{\sigma(S)}\big(\mathcal{L}_\sigma(1) + [\sigma, \omega]_{B_2}^*(1) + [\omega, \sigma]_{B_2}^*(1)\big).
\end{align*}
For $S_{2} \subset H$, every $w \in S_{2}$ satisfies $1 - |w| > 1/4$, so $|K(z, w)| \le (1 - |w|)^{-2} < 16$ for all $z \in \D$. Using $S_{2} \subset S \cap H$ and estimate \eqref{eq:core-mass} of Lemma~\ref{lem:layer-core}(2), we obtain
\begin{align*}
\|P_\sigma \one_{S_{2}}\|_{L^2(\omega)}
&\le 16\,\sigma(S_{2})\sqrt{\omega(\D)}
\le 16\sqrt{\sigma(S)}\sqrt{\sigma(H)\omega(\D)} \\
&\lesssim \sqrt{\sigma(S)}\big(\mathcal{L}_\sigma(1) + [\sigma, \omega]_{B_2}^*(1) + [\omega, \sigma]_{B_2}^*(1)\big).
\end{align*}
Adding the bounds for $S_{1}$ and $S_{2}$ and taking the supremum over all narrow Carleson boxes $S$ gives
\[
D_\sigma(1) \lesssim \mathcal{L}_\sigma(1) + [\sigma, \omega]_{B_2}^*(1) + [\omega, \sigma]_{B_2}^*(1).
\]
Interchanging $\sigma$ and $\omega$ yields the dual bound for $D_\omega(1)$, and hence
\[
C(1) = \max\{D_\sigma(1), D_\omega(1)\}
\lesssim \mathcal{L}_\sigma(1) + \mathcal{L}_\omega(1) + [\sigma, \omega]_{B_2}^*(1) + [\omega, \sigma]_{B_2}^*(1).
\]
Combining this with \eqref{eq:local-necess} proves both \eqref{eq:local-equiv} and \eqref{eq:punctured-equiv}. The operator norm equivalences in Theorems~\ref{thm:L2-local} and~\ref{thm:L2-punctured} follow directly from Theorem~\ref{thm:L2-global}.
\end{proof}

\section{Sharpness of the Criteria and Counterexamples}\label{sec:examples}

\bedit{Neither a Berezin product vanishing at the boundary nor one-sided testing on all Borel sets suffices for boundedness. We also show that replacing the kernel by its absolute value can destroy boundedness.} For an area density $v \in L^1(\D, dA)$, we write $B(v) := B(v\,dA)$.

\begin{proposition}\label{prop:berezin-fail}
There exist strictly positive area densities $u^{-1}, v \in L^1(\D, dA)$, with $u$ locally integrable on $\D$, satisfying
\[
\lim_{|a| \to 1^-} B(u^{-1})(a)\,B(v)(a) = 0
\]
for which the Bergman projection $P_B : L^2(u\,dA) \to L^2(v\,dA)$ is unbounded.
\end{proposition}

\begin{proof}
By the counterexample of Aleman, Pott, and Reguera \cite{APR17}, there exist nonzero functions $f, g \in A^2(\D)$ such that the finite positive measures
\[
d\sigma_0 := |g|^2\,dA, \qquad d\omega_0 := |f|^2\,dA
\]
satisfy $\sup_{a \in \D} B\sigma_0(a)\,B\omega_0(a) < \infty$, while the Toeplitz product $T_f T_g^*$ has no bounded extension on $A^2(\D)$.

We first show that $P_{\sigma_0} : L^2(\sigma_0) \to L^2(\omega_0)$ is unbounded. Since $g \in A^2(\D)$ is nonzero, its zero set has area zero. For any $h \in A^2(\D)$, set $h/g := 0$ on the zero set of $g$. Then
\[
\|h/g\|_{L^2(\sigma_0)}^2
= \int_{\D} \left|\frac{h(w)}{g(w)}\right|^2 |g(w)|^2\,dA(w)
= \|h\|_{A^2(\D)}^2,
\]
and for every $z \in \D$,
\[
P_{\sigma_0}(h/g)(z)
= \int_{\D} K(z, w)\,\frac{h(w)}{g(w)}\,|g(w)|^2\,dA(w)
= \int_{\D} K(z, w)\,\overline{g(w)}\,h(w)\,dA(w)
= P_B(\overline{g} h)(z).
\]
For every $h$ in the domain of $T_g^*$ and every $z \in \D$, the reproducing kernel $K_z(w) = K(w, z)$ is bounded on $\D$, so $g K_z \in A^2(\D)$ and hence $K_z$ lies in the domain of $T_g$. Thus
\[
(T_g^* h)(z)
= \langle T_g^* h, K_z \rangle_{A^2(\D)}
= \langle h, g K_z \rangle_{A^2(\D)}
= P_B(\overline{g} h)(z).
\]
Assuming $P_{\sigma_0}$ were bounded, for every $h \in A^2(\D)$ we would have
\[
\|f\,P_{\sigma_0}(h/g)\|_{L^2(\D, dA)}
= \|P_{\sigma_0}(h/g)\|_{L^2(\omega_0)}
\le \|P_{\sigma_0}\|_{L^2(\sigma_0) \to L^2(\omega_0)} \|h\|_{A^2(\D)}.
\]
Since $f\,P_{\sigma_0}(h/g)$ is holomorphic on $\D$, the map $h \mapsto f\,P_{\sigma_0}(h/g)$ would define a bounded operator on $A^2(\D)$ that coincides with $T_f T_g^*$ on its domain, contradicting \cite{APR17}. Hence, $P_{\sigma_0}$ is unbounded.

For each $r \in (0, 1)$, set $E(r) := \{z \in \D : |z| > r\}$. The complementary kernel
\[
H_r(z, w) := K(z, w)\big(1 - \one_{E(r)}(z)\one_{E(r)}(w)\big)
\]
vanishes when both $|z| > r$ and $|w| > r$, so whenever $H_r(z, w) \neq 0$ we have $|1 - z\overline{w}| \ge 1 - r$ and thus $|H_r(z, w)| \le (1 - r)^{-2}$. By the Cauchy--Schwarz inequality, its integral operator $L_r : L^2(\sigma_0) \to L^2(\omega_0)$ is bounded with
\[
\|L_r\|_{L^2(\sigma_0) \to L^2(\omega_0)}
\le \frac{\sqrt{\sigma_0(\D)\omega_0(\D)}}{(1 - r)^2} < \infty.
\]
Since $P_{\sigma_0} = \one_{E(r)} P_{\sigma_0} \one_{E(r)} + L_r$ and $P_{\sigma_0}$ is unbounded, it follows that
\[
\|\one_{E(r)} P_{\sigma_0} \one_{E(r)}\|_{L^2(\sigma_0) \to L^2(\omega_0)} = \infty \qquad (0 < r < 1).
\]

We now inductively construct pairwise disjoint annuli $E_n := \{z \in \D : r_n < |z| < R_n\}$ ($n \ge 1$) with $0 < r_n < R_n < r_{n+1} < 1$ and $r_n \to 1^-$ such that
\begin{equation}\label{eq:ann-norm}
n^2 \le N_n := \|\one_{E_n} P_{\sigma_0} \one_{E_n}\|_{L^2(\sigma_0) \to L^2(\omega_0)} < \infty.
\end{equation}
Having chosen $E_1, \dots, E_{n-1}$, pick $r_n > \max\{R_{n-1}, 1 - 1/n\}$. For any $R \in (r_n, 1)$, the kernel $K(z, w)$ is bounded by $(1 - R^2)^{-2}$ on $\{r_n < |z| < R\}^2$, so the norm on $\{r_n < |z| < R\}$ is finite. Moreover, we can choose $R_n \in (r_n, 1)$ large enough that $N_n \ge n^2$. If this were not possible, for any $h \in L^2(\sigma_0)$ supported in $E(r_n)$, letting $R \to 1^-$ gives $P_{\sigma_0}(\one_{\{r_n < |w| < R\}} h)(z) \to (P_{\sigma_0} h)(z)$ for every $z \in E(r_n)$, and Fatou's lemma would yield $\|\one_{E(r_n)} P_{\sigma_0} \one_{E(r_n)}\| \le n^2$, which is a contradiction.

Put $\lambda := \sum_{n=1}^{\infty} \lambda_n \one_{E_n}$ with $\lambda_n := n / N_n$, and define $d\sigma_1 := \lambda\,d\sigma_0$ and $d\omega_1 := \lambda\,d\omega_0$. By \eqref{eq:ann-norm}, we have
\[
0 < \lambda_n \le \frac{1}{n} \le 1,
\qquad
\lim_{n \to \infty} \lambda_n = 0.
\]
For any function $h$ supported on $E_n$, we have $\|h\|_{L^2(\sigma_1)} = \sqrt{\lambda_n}\|h\|_{L^2(\sigma_0)}$, $P_{\sigma_1} h = \lambda_n P_{\sigma_0} h$ and
\[
\|\one_{E_n} P_{\sigma_1} h\|_{L^2(\omega_1)}
= \lambda_n^{3/2}\|\one_{E_n} P_{\sigma_0} h\|_{L^2(\omega_0)}.
\]
Dividing by $\|h\|_{L^2(\sigma_1)}$ and taking the supremum over $h$ supported on $E_n$ gives
\[
\|\one_{E_n} P_{\sigma_1} \one_{E_n}\|_{L^2(\sigma_1) \to L^2(\omega_1)}
= \lambda_n N_n = n \to \infty,
\]
hence $P_{\sigma_1} : L^2(\sigma_1) \to L^2(\omega_1)$ is unbounded.

To show the vanishing Berezin limit, observe that for any finite positive Borel measure $\nu$ on $\D$, we have $1 - |a|^2 \le 2(1 - |a|) \le 2|1 - \overline{a}z|$ on $\D$. Consequently, the integrand below is bounded by $2^4 = 16$ and tends to $0$ pointwise as $|a| \to 1^-$. By the dominated convergence theorem,
\begin{equation}\label{eq:Bnu-vanish}
\lim_{|a| \to 1^-} (1 - |a|^2)^2 B\nu(a)
= \lim_{|a| \to 1^-} \int_{\D} \frac{(1 - |a|^2)^4}{|1 - \overline{a}z|^4}\,d\nu(z) = 0.
\end{equation}
Also, if a finite positive measure $\mu$ is supported in $\{|z| \le r\}$ for some $r < 1$, then $|1 - \overline{a}z| \ge 1 - r$ on its support. Consequently,
\[
B\mu(a) \le \frac{\mu(\D)}{(1 - r)^4}\,(1 - |a|^2)^2.
\]
For any integer $M \ge 1$, split $\sigma_1 = \sigma_1^{\le M} + \sigma_1^{> M}$ and $\omega_1 = \omega_1^{\le M} + \omega_1^{> M}$ according to $\bigcup_{n \le M} E_n$ and $\bigcup_{n > M} E_n$. Expanding $B\sigma_1(a)\,B\omega_1(a)$, each of the three products involving a compactly supported component $\sigma_1^{\le M}$ or $\omega_1^{\le M}$ tends to $0$ as $|a| \to 1^-$ by \eqref{eq:Bnu-vanish}. Meanwhile, the tail product satisfies
\[
B\sigma_1^{> M}(a)\,B\omega_1^{> M}(a)
\le \left(\sup_{n > M} \lambda_n\right)^2 \sup_{z \in \D} B\sigma_0(z)\,B\omega_0(z).
\]
Letting $|a| \to 1^-$ and then $M \to \infty$ gives $\lim_{|a| \to 1^-} B\sigma_1(a)\,B\omega_1(a) = 0$.

Finally, add the background measure $d\eta(z) := (1 - |z|)^4\,dA(z)$ to both $\sigma_1$ and $\omega_1$, setting
\[
\widetilde{\sigma} := \sigma_1 + \eta, \qquad \widetilde{\omega} := \omega_1 + \eta.
\]
Since $|1 - \overline{a}z| \ge 1 - |z|$ on $\D$ and $dA(\D) = 1$, we have
\[
B\eta(a)
= \int_{\D} \frac{(1 - |a|^2)^2 (1 - |z|)^4}{|1 - \overline{a}z|^4}\,dA(z)
\le (1 - |a|^2)^2.
\]
Combining this with \eqref{eq:Bnu-vanish} preserves the limit $\lim_{|a| \to 1^-} B\widetilde{\sigma}(a)\,B\widetilde{\omega}(a) = 0$.

To see that $P_{\widetilde{\sigma}} : L^2(\widetilde{\sigma}) \to L^2(\widetilde{\omega})$ remains unbounded, let $\phi := d\sigma_1 / d\widetilde{\sigma}$. Then $0 \le \phi \le 1$. The map $J f := \phi f$ is a contraction from $L^2(\sigma_1)$ to $L^2(\widetilde{\sigma})$, since
\[
\|Jf\|_{L^2(\widetilde{\sigma})}^2
= \int_{\D} |f|^2 \phi^2\,d\widetilde{\sigma}
\le \int_{\D} |f|^2 \phi\,d\widetilde{\sigma}
= \|f\|_{L^2(\sigma_1)}^2,
\]
and it satisfies $P_{\widetilde{\sigma}}(Jf) = P_{\sigma_1} f$. Since $\omega_1 \le \widetilde{\omega}$, we have
\[
\|P_{\sigma_1} f\|_{L^2(\omega_1)}
\le \|P_{\widetilde{\sigma}}(Jf)\|_{L^2(\widetilde{\omega})}
\le \|P_{\widetilde{\sigma}}\|_{L^2(\widetilde{\sigma}) \to L^2(\widetilde{\omega})} \|f\|_{L^2(\sigma_1)}.
\]
Thus, $P_{\widetilde{\sigma}}$ is unbounded. Setting $u^{-1} := d\widetilde{\sigma}/dA = \lambda |g|^2 + (1 - |z|)^4$ and $v := d\widetilde{\omega}/dA = \lambda |f|^2 + (1 - |z|)^4$ gives strictly positive densities in $L^1(\D, dA)$ with $u \le (1 - |z|)^{-4}$ locally integrable on $\D$. By Corollary~\ref{cor:L2-weights}, $P_B : L^2(u\,dA) \to L^2(v\,dA)$ is unbounded.
\end{proof}

\begin{proposition}\label{prop:one-sided}
There exist strictly positive area densities $d\sigma = u^{-1}\,dA$ and $d\omega = v\,dA$, \bedit{with $u,v$ locally integrable on $\D$, such that the following assertions hold. Let $\mathfrak B$ denote the Borel $\sigma$-algebra of $\D$ and put $\mathfrak B_t:=\{E\in\mathfrak B:\sigma(E)>0,\ E\subseteq\{z\in\D:1-|z|\le t\}\}$ for $0<t\le1$. Then}
\[
\sup_{\bedit{E\in\mathfrak B_1}} \frac{\|P_\sigma \one_E\|_{L^2(\omega)}}{\sqrt{\sigma(E)}} < \infty
\bedit{,}\qquad
\lim_{t \to 0^+} \sup_{\bedit{E\in\mathfrak B_t}} \frac{\|P_\sigma \one_E\|_{L^2(\omega)}}{\sqrt{\sigma(E)}} = 0.
\]
However, $P_\sigma : L^2(\sigma) \to L^2(\omega)$ is unbounded and the dual testing condition fails, meaning that $D_\omega(1) = \infty$.
\end{proposition}

\begin{proof}
For each integer $k \ge 1$, put $b_k := 1 - 2^{-k}$ and define the disc
\[
D_k := \{z \in \D : |z - b_k| < 2^{-k}/16\}.
\]
Since $b_k + 2^{-k}/16 = 1 - \frac{15}{16}2^{-k} < 1$ and $b_k - 2^{-k}/16 \ge \frac{15}{32} > 0$, each $D_k$ lies in $\D$. Since
\[
b_{k+1} - b_k = 2^{-k-1} > \frac{2^{-k} + 2^{-k-1}}{16},
\]
the discs $D_k$ are pairwise disjoint. Define the positive measures
\[
d\sigma := (1 - |z|)^4\,dA + \sum_{k=1}^{\infty} 16^{-k}\,\frac{\one_{D_k}}{A(D_k)}\,dA,
\qquad
d\omega := (1 - |z|)^4\,dA + \sum_{k=1}^{\infty} k^{-3/2}\,\frac{\one_{D_k}}{A(D_k)}\,dA.
\]
Since $\sum_{k=1}^\infty 16^{-k} < \infty$ and $\sum_{k=1}^\infty k^{-3/2} < \infty$, both $\sigma$ and $\omega$ are finite on $\D$. Letting $d\sigma = u^{-1}\,dA$ and $d\omega = v\,dA$, we have $u^{-1} \ge (1 - |z|)^4 > 0$. Consequently, $u \le (1 - |z|)^{-4}$, which is locally bounded and hence locally integrable on $\D$. Moreover, $v \in L^1(\D, dA)$ is strictly positive and integrable on $\D$.

We first show the uniform Borel testing bound and its vanishing limit at the boundary. Let $E \subset \D$ be any Borel set with $m := \sigma(E) > 0$, and put
\[
m_k := 16^{-k}\,\frac{A(E \cap D_k)}{A(D_k)}, \qquad k \ge 1.
\]
Then $0 \le m_k \le 16^{-k}$ and $\sum_{k=1}^{\infty} m_k \le m$. For any $z \in \D$, splitting the integral defining $P_\sigma \one_E(z)$ gives
\[
|P_\sigma \one_E(z)|
\le \int_E |K(z, w)|(1 - |w|)^4\,dA(w)
+ \sum_{k=1}^{\infty} \int_{E \cap D_k} |K(z, w)|\,16^{-k}\,\frac{dA(w)}{A(D_k)}.
\]
For the first term, since $|1 - z\overline{w}| \ge 1 - |w|$, we have $(1 - |w|)^4 |K(z, w)|^2 \le 1$. By the Cauchy--Schwarz inequality and $A(E) \le 1$,
\begin{align*}
\int_E |K(z, w)|(1 - |w|)^4\,dA(w)
&\le \left(\int_E |K(z, w)|^2 (1 - |w|)^4\,dA(w)\right)^{1/2}
\left(\int_E (1 - |w|)^4\,dA(w)\right)^{1/2} \\
&\le \sqrt{A(E)}\,\sqrt{\sigma(E)}
\le \sqrt{m}.
\end{align*}
For the second term, every $w \in D_k$ satisfies $1 - |w| > \frac{15}{16}2^{-k}$, and hence $|K(z, w)| \le (1 - |w|)^{-2} \le (16/15)^2 4^k$. Splitting the sum at $4^k = m^{-1/2}$ and using $4^k m_k \le 4^{-k}$ on the tail, with the first term satisfying $4^{-k_0} < \sqrt{m}$, we obtain
\[
\sum_{k=1}^{\infty} 4^k m_k
= \sum_{4^k \le m^{-1/2}} 4^k m_k + \sum_{4^k > m^{-1/2}} 4^k m_k
\le m^{-1/2} \sum_{4^k \le m^{-1/2}} m_k + \sum_{4^k > m^{-1/2}} 4^{-k}
\le \sqrt{m} + \frac{4}{3}\sqrt{m}.
\]
Hence $|P_\sigma \one_E(z)| \lesssim \sqrt{m}$ for all $z \in \D$. On the other hand, $|K(z, w)| \le (1 - |z|)^{-2}$ gives $|P_\sigma \one_E(z)| \le (1 - |z|)^{-2} m$. Dividing both bounds by $\sqrt{\sigma(E)} = \sqrt{m}$ yields
\[
\frac{|P_\sigma \one_E(z)|}{\sqrt{\sigma(E)}}
\lesssim \min\big\{1,\, (1 - |z|)^{-2}\sqrt{m}\big\}, \qquad z \in \D.
\]
Squaring and integrating against $d\omega$ gives
\[
\frac{\|P_\sigma \one_E\|_{L^2(\omega)}^2}{\sigma(E)}
\lesssim \int_{\D} \min\big\{1,\, (1 - |z|)^{-4} m\big\}\,d\omega(z)
\le \omega(\D) < \infty
\]
for every Borel set $E \subset \D$ with $\sigma(E) > 0$. Moreover, if $E \subset \{1 - |z| \le t\}$, then $m \le \delta(t) := \sigma(\{1 - |z| \le t\})$, and since $\sigma(\D) < \infty$, we have $\lim_{t \to 0^+} \delta(t) = 0$. Therefore,
\[
\sup_{\bedit{E\in\mathfrak B_t}}
\frac{\|P_\sigma \one_E\|_{L^2(\omega)}^2}{\sigma(E)}
\lesssim \int_{\D} \min\big\{1,\, (1 - |z|)^{-4} \delta(t)\big\}\,d\omega(z) \to 0
\qquad (t \to 0^+)
\]
by the dominated convergence theorem.

We now prove that $P_\sigma : L^2(\sigma) \to L^2(\omega)$ is unbounded. Let $j, k \ge 1$, $z \in D_j$, and $w \in D_k$. Since $j, k \ge 1$, we have
\[
1 - b_j b_k
= 2^{-j} + 2^{-k} - 2^{-j-k}
\ge \frac{2^{-j} + 2^{-k}}{2}
\]
and $1 - b_j b_k \asymp 2^{-\min\{j, k\}}$. Using $|b_k| < 1$ and $|z| < 1$, we obtain
\[
|(1 - z\overline{w}) - (1 - b_j b_k)|
= |(b_j - z)b_k + z(b_k - \overline{w})|
\le |z - b_j| + |w - b_k|
< \frac{2^{-j} + 2^{-k}}{16}
\le \frac{1 - b_j b_k}{8}.
\]
Setting $\zeta := (1 - z\overline{w})/(1 - b_j b_k)$, we have $|\zeta - 1| < 1/8 \le 1/2$, so the argument bound $\RePart(\zeta^{-2}) \ge 2/9$ from the proof of Lemma~\ref{lem:mass-recovery} gives
\[
\RePart K(z, w)
= \frac{\RePart(\zeta^{-2})}{(1 - b_j b_k)^2}
\ge \frac{2}{9(1 - b_j b_k)^2}
\asymp 4^{\min\{j, k\}}, \qquad z \in D_j,\; w \in D_k.
\]
Notice also that on $D_k$, $\int_{D_k} (1 - |z|)^4\,dA(z) \lesssim 16^{-k} A(D_k) \ll 16^{-k}$, so $\sigma(D_k) \asymp 16^{-k}$, while $\omega(D_j) \ge j^{-3/2}$. For each integer $N \ge 1$, define the test function
\[
f_N := \sum_{k=1}^{N} 4^k \one_{D_k}.
\]
Since the discs $D_k$ are pairwise disjoint,
\[
\|f_N\|_{L^2(\sigma)}^2
= \sum_{k=1}^{N} 16^k \sigma(D_k)
\asymp \sum_{k=1}^{N} 1
= N.
\]
For every $j \ge N$ and every $z \in D_j$, we have $\min\{j, k\} = k$ for all $1 \le k \le N$, and hence
\[
\RePart(P_\sigma f_N)(z)
= \sum_{k=1}^{N} 4^k \int_{D_k} \RePart K(z, w)\,d\sigma(w)
\gtrsim \sum_{k=1}^{N} 4^k \cdot 4^k \sigma(D_k)
\asymp \sum_{k=1}^{N} 16^k \cdot 16^{-k}
= N.
\]
Squaring and integrating over the disjoint union $\bigcup_{j=N}^{\infty} D_j$ with respect to $d\omega$ gives
\[
\|P_\sigma f_N\|_{L^2(\omega)}^2
\ge \sum_{j=N}^{\infty} \int_{D_j} \big(\RePart(P_\sigma f_N)(z)\big)^2\,d\omega(z)
\gtrsim N^2 \sum_{j=N}^{\infty} j^{-3/2}
\asymp N^2 \cdot N^{-1/2}
= N^{3/2}.
\]
Therefore,
\[
\frac{\|P_\sigma f_N\|_{L^2(\omega)}^2}{\|f_N\|_{L^2(\sigma)}^2}
\gtrsim N^{1/2} \to \infty \qquad (N \to \infty),
\]
proving that $P_\sigma$ is unbounded. Finally, since the uniform Borel bound implies $D_\sigma(1) < \infty$, Theorem~\ref{thm:L2-global} forces $D_\omega(1) = \infty$.
\end{proof}
Finally, let $P_\sigma^+$ denote the positive Bergman integral operator with kernel $|K(z, w)| = |1 - z\overline{w}|^{-2}$.

\begin{example}\label{ex:bounded-complex}
Set $y(z) := 1 - |z|^2$ and define the finite radial measures
\[
d\sigma(z) := \frac{dA(z)}{y(z)\log^{3/2}(e/y(z))},
\qquad
d\omega(z) := y(z)\,dA(z).
\]
Then $P_\sigma : L^2(\sigma) \to L^2(\omega)$ is \bedit{compact}, whereas $P_\sigma^+ : L^2(\sigma) \to L^2(\omega)$ is unbounded.
\end{example}

\begin{proof}
Let $z = r e^{2\pi i x}$ with $r \in (0, 1)$ and $x \in [0, 1)$, and set $y = 1 - r^2$. Since $2r\,dr = |dy|$, the normalized area measure $dA(z) = \pi^{-1} r\,dr\,d\theta$ takes the form
\[
dA = dy\,dx, \qquad (y, x) \in (0, 1) \times [0, 1).
\]
Using the change of variable $u = \log(e/y)$, for every $0 < \delta \le 1$ we have
\[
\int_0^\delta \frac{dy}{y\log^{3/2}(e/y)}
= \int_{\log(e/\delta)}^{\infty} u^{-3/2}\,du
= \frac{2}{\sqrt{\log(e/\delta)}}.
\]
Taking $\delta = 1$ gives $\sigma(\D) = 2 < \infty$, and we also have $\omega(\D) = \int_0^1 y\,dy = 1/2 < \infty$. Thus both $\sigma$ and $\omega$ are finite radial measures on $\D$.

For a finite radial measure $\mu$ on $\D$, set
\[
m_n(\mu) := \int_{\D} |z|^{2n}\,d\mu(z), \qquad n \ge 0.
\]
Let $f \in L^2(\sigma)$. Since $\sigma(\D) < \infty$, the Cauchy--Schwarz inequality gives $f \in L^1(\sigma)$. For each fixed $z \in \D$, the power series
\[
K(z, w) = \sum_{n=0}^{\infty} (n + 1) z^n \overline{w}^n
\]
converges uniformly in $w \in \D$. Since $f \in L^1(\sigma)$, we obtain
\[
P_\sigma f(z)
= \sum_{n=0}^{\infty} (n + 1) z^n \int_{\D} f(w)\overline{w}^n\,d\sigma(w)
= \sum_{n=0}^{\infty} (n + 1)\langle f, w^n \rangle_{L^2(\sigma)}\,z^n.
\]
Setting $y = 1 - r^2$, we compute the moments $m_n(\omega)$ and $m_n(\sigma)$. Then
\begin{align*}
m_n(\omega)
&= \int_0^1 (1 - y)^n y\,dy
= \int_0^1 \big((1 - y)^n - (1 - y)^{n+1}\big)\,dy \\
&= \frac{1}{n + 1} - \frac{1}{n + 2}
= \frac{1}{(n + 1)(n + 2)},
\end{align*}
and
\[
m_n(\sigma) = \int_0^1 \frac{(1 - y)^n}{y\log^{3/2}(e/y)}\,dy > 0.
\]
For every $y \in (0, 1)$, we have $0 < (1 - y)^n \le 1$ and $(1 - y)^n \to 0$ as $n \to \infty$. Since $\int_0^1 y^{-1}\log^{-3/2}(e/y)\,dy = 2 < \infty$, the dominated convergence theorem gives $m_n(\sigma) \to 0$ as $n \to \infty$. Hence
\[
(n + 1)\sqrt{m_n(\sigma) m_n(\omega)}
= \sqrt{\frac{n + 1}{n + 2}\,m_n(\sigma)} \to 0 \qquad (n \to \infty),
\]
and in particular
\[
M_0 := \sup_{n \ge 0} (n + 1)^2 m_n(\sigma) m_n(\omega) < \infty.
\]

For each integer $M \ge 0$, consider the partial sum
\[
L_M f(z) := \sum_{n=0}^{M} (n + 1)\langle f, w^n \rangle_{L^2(\sigma)}\,z^n.
\]
Since $\omega$ is radial, the monomials $\{z^n\}_{n \ge 0}$ are pairwise orthogonal in $L^2(\omega)$ with $\|z^n\|_{L^2(\omega)}^2 = m_n(\omega)$. Similarly, since $\sigma$ is radial and $m_n(\sigma) > 0$, the functions
\[
e_n(w) := \frac{w^n}{\sqrt{m_n(\sigma)}}, \qquad n \ge 0,
\]
form an orthonormal system in $L^2(\sigma)$, and $$|\langle f, w^n \rangle_{L^2(\sigma)}|^2 = m_n(\sigma)\,|\langle f, e_n \rangle_{L^2(\sigma)}|^2.$$  By orthogonality in $L^2(\omega)$ and Bessel's inequality in $L^2(\sigma)$, we obtain
\begin{align*}
\|L_M f\|_{L^2(\omega)}^2
&= \sum_{n=0}^{M} (n + 1)^2 m_n(\omega)\,|\langle f, w^n \rangle_{L^2(\sigma)}|^2 \\
&= \sum_{n=0}^{M} (n + 1)^2 m_n(\sigma) m_n(\omega)\,|\langle f, e_n \rangle_{L^2(\sigma)}|^2 \\
&\le M_0 \sum_{n=0}^{M} |\langle f, e_n \rangle_{L^2(\sigma)}|^2 \\
&\le M_0 \|f\|_{L^2(\sigma)}^2.
\end{align*}
Since $L_M f(z) \to P_\sigma f(z)$ for every $z \in \D$ as $M \to \infty$, Fatou's lemma yields
\[
\|P_\sigma f\|_{L^2(\omega)}^2
\le \liminf_{M \to \infty} \|L_M f\|_{L^2(\omega)}^2
\le M_0 \|f\|_{L^2(\sigma)}^2.
\]
\bedit{Applying the same estimate and Fatou's lemma to $L_N-L_M$ as $N\to\infty$ gives
\[
 \|P_\sigma-L_M\|_{L^2(\sigma)\to L^2(\omega)}^2
 \le \sup_{n>M}(n+1)^2m_n(\sigma)m_n(\omega)\longrightarrow0.
\]
Thus $P_\sigma$ is compact as a norm limit of finite-rank operators.}

We now show that $P_\sigma^+ : L^2(\sigma) \to L^2(\omega)$ is unbounded. For $0 < \delta < 1/2$, set
\[
E_\delta := \{w \in \D : y(w) < \delta\}.
\]
By the integral computed above, we have
\[
\sigma(E_\delta)
= \int_0^\delta \frac{dy}{y\log^{3/2}(e/y)}
= \frac{2}{\sqrt{\log(e/\delta)}}.
\]
For any $r, s \in [0, 1)$, expanding $(1 - r s e^{2\pi i x})^{-1} = \sum_{n=0}^{\infty} (rs)^n e^{2\pi i n x}$ and applying Parseval's identity gives
\[
\int_0^1 \frac{dx}{|1 - r s e^{2\pi i x}|^2}
= \sum_{n=0}^{\infty} (rs)^{2n}
= \frac{1}{1 - r^2 s^2}.
\]

Fix $z \in \D$ with $y(z) \ge \delta$, and set $z = r e^{2\pi i \alpha}$ and $w = s e^{2\pi i \beta}$ with $y = 1 - s^2$. Since the integrand is nonnegative, integrating first in the angle $\beta \in [0, 1)$ and using translation invariance gives
\begin{align*}
P_\sigma^+ \one_{E_\delta}(z)
&= \int_0^\delta \frac{1}{y\log^{3/2}(e/y)}
\left(\int_0^1 \frac{d\beta}{|1 - r s e^{2\pi i (\alpha - \beta)}|^2}\right) dy \\
&= \int_0^\delta \frac{dy}{y\log^{3/2}(e/y)\,(1 - |z|^2(1 - y))}.
\end{align*}
For every $w \in E_\delta$, we have $y(w) < \delta \le y(z)$ and $|z|^2 < 1$, thus
\[
1 - |z|^2 |w|^2
= (1 - |z|^2) + |z|^2(1 - |w|^2)
= y(z) + |z|^2 y(w)
\le 2y(z).
\]
Substituting this bound into the integral above yields
\[
P_\sigma^+ \one_{E_\delta}(z)
\ge \frac{1}{2y(z)} \int_0^\delta \frac{dy}{y\log^{3/2}(e/y)}
= \frac{\sigma(E_\delta)}{2y(z)}, \qquad y(z) \ge \delta.
\]

Finally, squaring and integrating over $\{z \in \D : y(z) \ge \delta\}$ with respect to $d\omega(z) = y(z)\,dA(z)$ gives
\begin{align*}
\|P_\sigma^+ \one_{E_\delta}\|_{L^2(\omega)}^2
&\ge \int_{\{y(z) \ge \delta\}} \frac{\sigma(E_\delta)^2}{4y(z)^2}\,y(z)\,dA(z) \\
&= \frac{\sigma(E_\delta)^2}{4} \int_\delta^1 \frac{dy}{y}
= \frac{\sigma(E_\delta)^2}{4}\log(1/\delta).
\end{align*}
Dividing both sides by $\|\one_{E_\delta}\|_{L^2(\sigma)}^2 = \sigma(E_\delta)$ and inserting $\sigma(E_\delta) = 2/\sqrt{\log(e/\delta)}$, we obtain
\[
\frac{\|P_\sigma^+ \one_{E_\delta}\|_{L^2(\omega)}^2}{\|\one_{E_\delta}\|_{L^2(\sigma)}^2}
\ge \frac{\sigma(E_\delta)}{4}\log(1/\delta)
= \frac{\log(1/\delta)}{2\sqrt{\log(e/\delta)}}
= \frac{\log(1/\delta)}{2\sqrt{1 + \log(1/\delta)}} \to \infty
\]
as $\delta \to 0^+$. Therefore $P_\sigma^+ : L^2(\sigma) \to L^2(\omega)$ is unbounded.
\bedit{In fact, taking $\delta=y(z)<1/2$ in the pointwise lower bound and using positivity gives $P_\sigma^+\one_{\D}(z)\ge 1/(y(z)\sqrt{\log(e/y(z))})$. Even the test on $\D$ fails, since
\[
 \|P_\sigma^+\one_{\D}\|_{L^2(\omega)}^2
 \ge \int_0^{1/2}\frac{dy}{y\log(e/y)}=\infty.
\]}
\end{proof}

\medskip

\noindent\textbf{Data Availability.} Data sharing is not applicable for this article as no datasets were generated or analyzed during the current study.
\medskip

 \noindent\textbf{Funding.}   Not applicable.
 
\medskip

\noindent\textbf{Conflict of interest.} The authors declare no competing interests.

\medskip
 
 \noindent\textbf{Use of Generative-AI tools declaration.} During the preparation of this work, the authors used an artificial-intelligence tool for language editing, LaTeX formatting, the organization and drafting of the exposition. The authors remain fully responsible for all mathematical claims, references, and the final content of the manuscript.

\end{document}